\documentclass[a4ppaper,11pt]{amsart}

\usepackage{fourier}
\usepackage{times}
\usepackage{enumerate}
\usepackage{amsmath}
\usepackage{amsthm}
\usepackage{latexsym}
\usepackage{amssymb}
\usepackage{amsmath}
\usepackage{comment}
\usepackage[all]{xy}
\usepackage{calc}
\usepackage{multicol}
\usepackage{slashed}
\usepackage{bm}

\newtheorem{thm}{Theorem}[section]

\newtheorem{lem}{Lemma}[section]

\newtheorem{rem}{Remark}[section]
\theoremstyle{notation}

\newcommand{\R}{\mathbb{R}}

\numberwithin{equation}{section}
\newcommand{\N}{\mathbb{N}}

\newcommand{\eps}{\epsilon}

\newcommand{\wto}{\rightharpoonup}

\newcommand{\vertiii}[1]{{\left\vert\kern-0.25ex\left\vert\kern-0.25ex\left\vert #1
\right\vert\kern-0.25ex\right\vert\kern-0.25ex\right\vert}}

\usepackage[textwidth=138mm,
textheight=215mm,
left=30mm,
right=30mm,
top=25.4mm,
bottom=25.4mm,
headheight=2.17cm,
headsep=4mm,
footskip=12mm,
heightrounded]{geometry}

\usepackage[colorlinks=true,urlcolor=blue,
citecolor=black,linkcolor=black,linktocpage,pdfpagelabels,
bookmarksnumbered,bookmarksopen]{hyperref}

\makeatletter
\newcommand{\leqnomode}{\tagsleft@true}
\newcommand{\reqnomode}{\tagsleft@false}
\makeatother

\usepackage[textwidth=138mm,
textheight=215mm,
left=30mm,
right=30mm,
top=25.4mm,
bottom=25.4mm,
headheight=2.17cm,
headsep=4mm,
footskip=12mm,
heightrounded]{geometry}

\usepackage[colorlinks=true,urlcolor=blue,
citecolor=black,linkcolor=black,linktocpage,pdfpagelabels,
bookmarksnumbered,bookmarksopen]{hyperref}
\newcounter{const}
\begin{document}

\reqnomode

\address{Tianxiang Gou
\newline \indent School of Mathematics and Statistics, Xi’an Jiaotong University,
\newline \indent 710049, Xi’an, Shaanxi, China.}
\email{tianxiang.gou@xjtu.edu.cn}



\title{%Existence and Asymptotic Behaviors of 
Ground States to Rotating Bose-Einstein Condensates with Repulsive Perturbation in $\R^2$}

\author{Tianxiang Gou}

%\date{\today}	
\thanks{{\it Conflict of interest statement}. The author declares that there is no conflict of interests.}
\thanks{{\it Data availability}. Data sharing not applicable to this article as no datasets were generated or analyzed during the current study.}
\thanks{{\it Use of AI}. The manuscript was completed entirely by the author without any AI assistance.}
\thanks{{\it Acknowledgments}. T. Gou was supported by the National Natural Science Foundation of China (No. 12471113). The author warmly thanks Drs. Dinh-Thi Nguyen and Qingxuan Wang for fruitful discussions with respect to the limit behavior of ground states as $\eps \to +\infty$.}

\begin{abstract}

This paper studies the existence and asymptotic behaviors of ground states to the following rotating Bose-Einstein Condensates with repulsive perturbation
$$
\frac 12 \left(-\Delta + |x|^2 \right) u + \textnormal{i} \, \Omega \big(x^{\bot} \cdot \nabla u\big) +\omega u + \eps |u|^{2\sigma}u=|u|^2 u \quad \mbox{in} \,\,\, \R^2
$$
under the constraint
$$
\int_{\R^2} |u|^2 \,dx=\rho>0,
$$
where $\Omega>0$, $0<\sigma<+\infty$, $\eps>0$ is a parameter and $\omega \in \R$ appearing as Lagrange multiplier is unknown. First, via introducing the minimization problems given by the underlying Gross-Pitaevskii functional subject to the constraint, we classify the existence and non-existence of ground states. Then, through establishing energy estimates, we derive asymptotic behaviors of ground states as $\eps \to 0^+$ and $\eps \to +\infty$ both in the energy spaces and in $L^{\infty}(\R^2)$. When $\eps \to 0^+$, limit profiles of ground states are characterized by solutions to certain nonlinear elliptic equations in terms of the size of the parameters $\rho$, $\Omega$ and $\sigma$. While $\eps \to +\infty$, limit profile of ground states is described by solutions to Thomas-Fermi problem. The study exhibits new pictures for rotating Bose-Einstein Condensates in the framework of Gross-Pitaevskii theory.
\end{abstract}
	
\maketitle
	
\thispagestyle{empty}
	
\section{Introduction}

Bose-Einstein Condensates (BECs) constitute a state of matter in which atoms lose their individual properties and condense into a macroscopic coherent super atom wave as the temperature approaches absolute zero. In such a state, quantum effects can be spectacularly observed on a mesoscopic scale (see e.g. \cite{CW, DM, K}). %When a single quantum wave function is macroscopically occupied, its quantum coherence becomes accessible. 
The flexibility of modern experiments with dilute atomic gases is remarkable, allowing one to access reduced dimensionalities, tune the interactions and mimic external magnetic fields either by rotation or by coupling internal degrees of freedom to optical fields (see e.g. \cite{A, BDZ, DGJO, PS, PS1}). Due to their quantum effects at the macroscopic scale, BECs have become an active subject of research not only in physics but also in mathematics, since the first experimental realization in 1995 (see e.g. \cite{AE, C}).

BECs in rotating traps describe various quantum phenomena, such as the appearance of quantized vortices, the center-of-mass rotation and the effective lower dimensional behavior in strongly elongated traps (see e.g. \cite{ARVK, A, BC, F, DGPS,WGS}). During recent two decades, rotating BECs with repulsive interactions have been studied extensively (see e.g. \cite{CD, CPRY, CPRY1, CR, CRY, DGPS, F, HHL, IM, NG, NG1}). In contrast to the better understood repulsive case, when the forces between the cold atoms in the condensates are attractive, then the system collapses as the number of the cold atoms increases beyond a critical value observed in (see e.g. \cite{BP, BSH, BSTH, HMDBB, KMS}). Theoretical analysis and numerical simulations have revealed more complex phenomena and structures in rotating BECs with attractive interactions (see e.g. \cite{CC, DGPS, F, LCS}). Regarding mathematically rigorous research of attractive BECs in rotating traps, we refer the readers to \cite{ANS, BC, D, DNR, GLY, GS, LNR, LY, NSC} and the references therein.

The aim of the present paper is to detect combined effects of repulsive and attractive interactions in rotating BECs. More precisely, we are going to investigate the existence and asymptotic behaviors of ground states to the following rotating Bose-Einstein Condensates with repulsive perturbation
\begin{align} \label{equ}
\frac 12 \left(-\Delta + |x|^2 \right) u + \textnormal{i} \, \Omega \big(x^{\bot} \cdot \nabla u\big) +\omega u + \eps |u|^{2\sigma}u=|u|^2 u \quad \mbox{in} \,\,\, \R^2
\end{align}
under the constraint
\begin{align} \label{mass}
\int_{\R^2} |u|^2 \,dx=\rho>0,
\end{align}
where $\Omega>0$, $0<\sigma<+\infty$, $\eps>0$ is a parameter and $\omega \in \R$ appearing as Lagrange multiplier is unknown. In this paper, we plan to analyze asymptotic behaviors of ground states to \eqref{equ}-\eqref{mass} as $\eps \to 0^+$ and $\eps \to +\infty$. This is in contrast with the aforementioned study, where asymptotic behaviors of ground states are examined as the coupling constant or the mass approaches certain critical value. It turns out that the repulsive perturbation plays a pivotal role in analysis, which enables limiting profiles of ground states to \eqref{equ}-\eqref{mass} more diverse in terms of the size of the parameters $\rho$, $\Omega$ and $\sigma$. 
%As a conseqeunce, one can not formally view \eqref{equ} as a perturbation of the equation
%$$
%\frac 12 \left(-\Delta + |x|^2 \right) u + \textnormal{i} \, \Omega \big(x^{\bot} \cdot \nabla u\big) +\omega u=|u|^2 u \quad \mbox{in} \,\,\, \R^2.
%$$ 

In what follows, we are set to institute variational backgrounds. The Gross-Pitaevskii functional associated to \eqref{equ}-\eqref{mass} is formulated by
$$
E_{\eps}(u):=\frac 12 \int_{\R^N}  |\nabla u|^2 +|x|^2|u|^2 \,dx -\Omega \int_{\R^2} \overline{u} L_z u \,dx +\frac{\eps}{\sigma+1} \int_{\R^2} |u|^{2\sigma+2} \,dx -\frac{1}{2} \int_{\R^2} |u|^4 \,dx,
$$
where $L_z u:=-\textnormal{i} \big(x^{\bot} \cdot \nabla u\big)$. 
%Let $H^1(\R^2)$ be the usual complex-valued Sobolev space.
Observe that
$$
\frac 12 \int_{\R^N}  |\nabla u|^2 +|x|^2|u|^2 \,dx-\Omega \int_{\R^2} \overline{u} L_z u \,dx=\frac 12 \int_{\R^2}\left|\left(\nabla -\textnormal{i} \Omega x^{\bot}\right) u\right|^2 \,dx +\frac{1-\Omega^2}{2}\int_{\R^2} |x|^2 |u|^2 \,dx.
$$
%Consequently, when $0<\Omega<1$, then the natural energy space $\mathcal{H}^1$  to research solutions to \eqref{equ}-\eqref{mass} is defined by
%$$
%\mathcal{H}^1:=\left\{ u \in H^1(\R^2) : \int_{\R^2} |x|^2 |u|^2 \,dx<+\infty \right\}
%$$
%equipped with the norm
%$$
%\|u\|_{\mathcal{H}^1}:=\|u\|_2 +\|\nabla u\|_2+ \left(\int_{\R^2} |x|^2 |u|^2 \,dx\right)^{\frac 12}.
%$$
Thus, when $0<\Omega<1$, ground states to \eqref{equ}-\eqref{mass} can be equivalently described as minimizers to the minimization problem
\begin{align} \label{min}
e_{\eps}(\rho):=\inf_{u \in S(\rho)} E_{\eps}(u),
\end{align}
where
$$
S(\rho):=\left\{u \in \mathcal{H}^1 : \int_{\R^2} |u|^2 \,dx=\rho\right\}, \quad
\mathcal{H}^1:=\left\{ u \in H^1(\R^2) : \int_{\R^2} |x|^2 |u|^2 \,dx<+\infty \right\}
$$
equipped with the norm
$$
\|u\|_{\mathcal{H}^1}:= \left(\|u\|_2^2 +\|\nabla u\|_2^2+\int_{\R^2} |x|^2 |u|^2 \,dx\right)^{\frac 12}.
$$
However, while $\Omega=1$, then $\mathcal{H}^1$ is no longer the natural energy space to investigate solutions to \eqref{equ}-\eqref{mass}. Let now introduce the corresponding energy space $\mathcal{H}_1$ as
$$
\mathcal{H}_1:=\left\{ u \in L^2(\R^2) : \int_{\R^2} \left|\left(\nabla -\textnormal{i} x^{\bot}\right) u\right|^2 \,dx<+\infty\right\}
$$
equipped with the norm
$$
\|u\|_{\mathcal{H}_1}:=\left(\|u\|_2^2 + \int_{\R^2} \left|\left(\nabla -\textnormal{i} x^{\bot}\right) u\right|^2 \,dx\right)^{\frac 12}.
$$
In this scenario, ground states to \eqref{equ}-\eqref{mass} actually correspond to minimizers to the following minimization problem
\begin{align} \label{minn}
e_{\eps}(\rho):=\inf_{u \in \mathcal{S}(\rho)} E_{\eps}(u),
\end{align}
where
$$
\mathcal{S}(\rho):=\left\{ u \in \mathcal{H}_1 : \int_{\R^2} |u|^2 \,dx=\rho \right\}.
$$
It follows from variational frameworks that ground states to \eqref{equ}-\eqref{mass} are respectively equivalent to minimizers to \eqref{min} and \eqref{minn} for $0<\Omega<1$ and $\Omega=1$. Accordingly, we shall focus on minimizers to \eqref{min} and \eqref{minn} in the remainder of the paper.  

In order to address our main results, we need to introduce some preliminaries and notations. It turns out in \cite{K, W} that the following scalar equation \eqref{equq} admits a unique positive solution in $H^1(\R^2)$ up to translations, which is radially symmetric and strictly decreasing in the radial direction,
\begin{align} \label{equq}
-\Delta u +u=|u|^2 u \quad \mbox{in} \,\, \R^2.
\end{align}
Let $Q \in H^1(\R^2)$ denote the unique positive solution to \eqref{equq}. It then follows that $Q$ satisfies Pohozaev's identity
%$Q \in H^1(\R^2)$ is a solution to \eqref{equq} and satisfies 
\begin{align} \label{idq}
\int_{\R^2}|\nabla Q|^2 \,dx=\frac 12 \int_{\R^2} |Q|^4 \,dx.
\end{align}
The well-known Gagliardo-Nirenberg inequality established in \cite{W} is given by
\begin{align} \label{gn}
\int_{\R^2} |u|^4 \,dx \leq \frac{2}{\|Q\|_2^2} \int_{\R^2} |\nabla u|^2 \,dx \int_{\R^2} |u|^2 \,dx, \quad \forall \,\, u \in H^1(\R^2),
\end{align}
where the equality is achieved if and only if $u=Q$. To discuss the compactness of minimizing sequences to \eqref{min}, it is worth mentioning the useful compactness result (see \cite[Lemma 3.1]{Z}), which states that $\mathcal{H}^1$ is compactly embedded into $L^p(\R^2)$ for any $p \geq 2$. Moreover, the counterpart of Gagliardo-Nirenberg inequality \eqref{gn} in $\mathcal{H}_1$ reads as
\begin{align} \label{mgn}
\int_{\R^2} |u|^4 \,dx \leq \frac{2}{\|Q\|_2^2} \int_{\R^2}\left|\left(\nabla -\textnormal{i} x^{\bot}\right) u\right|^2  \,dx \int_{\R^2} |u|^2 \,dx, \quad \forall \,\, u \in \mathcal{H}_1,
\end{align}
where the optimal constant cannot be achieved (see \cite[Lemma 2.3]{D}). Let us also introduce the following $L^2$-bound of the magnetic Sobolev norm in $\mathcal{H}_1$ as
%$L^2$-bound of the magnetic Sobolev norm 
\begin{align} \label{minequ} 
\frac 12 \int_{\R^2}\left|\left(\nabla -\textnormal{i} x^{\bot}\right) u\right|^2 \,dx \geq \int_{\R^2} |u|^2 \,dx\quad \forall \,\, u \in \mathcal{H}_1,
\end{align}
where the equality holds if $u=\frac{1}{\sqrt{\pi}}e^{-\frac {|x|^2}{2}}$ (see \cite[Remark 2.5]{EL}).
Hereafter, $ X \lesssim Y$ denotes $X \leq  CY $ for some appropriate constant $C>0$ and $X \sim Y$ denotes  $ X \lesssim Y$ and $Y \lesssim X$. 

At the outset, we shall present the existence and non-existence of minimizers to \eqref{min} and \eqref{minn}, whose proofs are based mainly on Gagliardo-Nirenberg inequality \eqref{gn}, the compactness result (see \cite[Lemma 3.1]{Z}) as well as the classical concentration compactness principle in \cite{Li1}.

\begin{thm} \label{existence}
Let $\rho_c:=\frac{\|Q\|_2^2}{2}$. Then the following assertions hold true.
\begin{itemize}
\item [$(\textnormal{1})$] Let $0<\Omega<1$. $(\textnormal{i})$ If $0<\sigma<1$ and $\eps>0$, then there exist minimizers to \eqref{min} for any $0<\rho \leq \rho_c$ and $m_{\eps}(\rho)=-\infty$ for any $\rho >\rho_c$. 
$(\textnormal{ii})$ If $\sigma>1$ and $\eps>0$, then there exist minimizers to \eqref{min} for any $\rho >0$.
$(\textnormal{iii})$ If $\sigma=1$ and $0<\eps<1$, then there exist minimizers to \eqref{min} for any $0<\rho \leq \frac{\rho_c}{1-\eps}$ and $m_{\eps}(\rho)=-\infty$ for any $\rho > \frac{\rho_c}{1-\eps}$. If $\sigma=1$ and $\eps \geq 1$, then there exist minimizers to \eqref{min} for any $\rho>0$.
%\begin{itemize}
%\item [$(\textnormal{i})$]  If $0<\sigma<1$ and $\eps>0$, then there exist minimizers to \eqref{min} for any $0<\rho \leq \rho_c$ and $m_{\eps}(\rho)=-\infty$ for any $\rho >\rho_c$.
%\item [$(\textnormal{ii})$] If $\sigma>1$ and $\eps>0$, then there exist minimizers to \eqref{min} for any $\rho >0$.
%\item [$(\textnormal{iii})$] If $\sigma=1$ and $0<\eps<1$, then there exist minimizers to \eqref{min} for any $0<\rho \leq \frac{\rho_c}{1-\eps}$ and $m_{\eps}(\rho)=-\infty$ for any $\rho > \frac{\rho_c}{1-\eps}$. If $\sigma=1$ and $\eps \geq 1$, then there exist minimizers to \eqref{min} for any $\rho>0$.
%\end{itemize}
\item [$(\textnormal{2})$] Let $\Omega>1$. If $\sigma>0$ and $\eps>0$, then $m_{\eps}(\rho)=-\infty$ for any $\rho>0$.
%\item [$(\textnormal{3})$] Let $\Omega=1$.
\end{itemize}
\end{thm}

To achieve the existence of minimizers when $0<\Omega<1$, we shall demonstrate the compactness of any minimizing sequence to \eqref{min} in $\mathcal{H}^1$. Let $\{u_n\} \subset S(\rho)$ be a minimizing sequence to \eqref{min}. From Gagliardo-Nirenberg inequality \eqref{gn} and H\"older's inequality jointly with Young's inequality, one has that $m_{\eps}(\rho)>-\infty$. It then follows that $\{u_n\}$ is bounded in $\mathcal{H}^1$. By applying the compactness result (see \cite[Lemma 3.1]{Z}), one then gets that there exists $u \in S(\rho)$ such that $u_n \wto u$ in $\mathcal{H}^1$ and $u_n \to u$ in $L^p(\R^2)$ for any $p \geq 1$ as $n \to \infty$. Next, by invoking the fact that $E_{\eps}$ is weakly lower semi-continuous on $\mathcal{H}^1$, one then obtains that $u \in S(\rho)$ is a minimizer to \eqref{min} and $\{u_n\}$ is compact in $\mathcal{H}^1$. To verify the non-existence of minimizers, we introduce
\begin{align*}
u_{\tau}:=\sqrt{\frac{\rho}{2\rho_c}} \tau Q(\tau \cdot) \in S(\rho), \quad \tau>0.
\end{align*}
By invoking \eqref{idq}, one then derives that
\begin{align} \label{non1}
\hspace{-1.75cm}
E_{\eps}(u_{\tau})=\frac{\tau^2\rho}{4\rho_c} \left(1-\frac{\rho}{\rho_c}\right) \int_{\R^2} |\nabla Q|^2 \,dx+\frac{\rho}{4\tau^2\rho_c} \int_{\R^2} |x|^2|Q|^2 \,dx +\frac{\eps \tau^{2\sigma}}{\sigma+1}\left(\frac{\rho}{2\rho_c}\right)^{\sigma+1}\int_{\R^2} |Q|^{2\sigma+2} \,dx. \,
\end{align}
This obviously infers that $E_{\eps}(u_{\tau})=-\infty$ as $\tau \to +\infty$. Then the desired conclusion follows accordingly. 
Later, to validate the non-existence of minimizers to \eqref{equ} when $\Omega>1$, we introduce
$$
w_{\tau, x_0}:=A_{\tau} \frac{\tau}{\|Q\|_2} \varphi(\cdot-x_0) Q(\tau(\cdot-x_0)) e^{\textnormal{i}\Omega x\cdot x^{\bot}_0}, \quad \tau>0.
$$
where $x_0 \in \R^2\backslash \{0\}$ and $A_{\tau} >0$ is a constant such that $w_{\tau, x_0} \in S(\rho)$. 
Indeed, bringing in $w_{\tau, x_0}$ is inspired by \cite{GS}. 
By adopting \eqref{idq}, one can compute that
$$
E_{\eps}(w_{\tau, x_0})=\frac{\tau^2 \rho}{2\|Q\|_2^2} \left(1-\frac{2\rho}{\|Q\|_2^2}\right)\int_{\R^2}|\nabla Q|^2 \,dx+\frac{|x_0|^2 \rho}{2} \left(1-\Omega^2\right) + \frac{\tau^{2\sigma}\rho^{\sigma+1}\eps}{\sigma+1} \int_{\R^2} |Q|^{2\sigma+2} \,dx+o_{\tau}(1),
$$
where $f(\tau)=o_{\tau}(1)$ denotes that $f(\tau) \to 0$ as $\tau \to +\infty$. Noting that $\Omega>1$ and $x_0 \in \R^2\backslash \{0\}$ is arbitrary, one then finds that $m_{\eps}(\rho)=-\infty$ for any $\rho>0$. The conclusion then follows immediately.

%In the sequel, we are going to consider the existence of ground states to \eqref{equ}-\eqref{mass} for $\Omega=1$. 

\begin{thm} \label{cexistence}
Let $\Omega=1$ and $0<\sigma<1$. Then, for any $0<\rho_0<\rho_c$, there exists $\eps_0>0$ such that, for any $0<\eps<\eps_0$, there exist minimizers to \eqref{minn} for any $0<\rho<\rho_0$. Moreover, there exists no minimizers to \eqref{min} for any $\rho \geq \rho_c$ and 
\begin{align} \label{non2}
m_{\eps}(\rho)= \left\{
\begin{aligned}
&0, \,\,\,&\rho=\rho_c, \\
&-\infty, \,\,\,&\rho>\rho_c.
\end{aligned}
\right.
\end{align}
\end{thm}

\begin{rem}
The assumption $0<\eps<\eps_0$ is tailored to preclude vanishing and dichotomy in the application of the concentration compactness principle in \cite{Li1}.
\end{rem}

To verify the existence of minimizers to \eqref{minn} when $\Omega=1$, we shall check the compactness of any minimizing sequence to \eqref{minn} in $\mathcal{H}_1$.  For this purpose, we need to take into account the concentration compactness principle in \cite{Li1}, because the compactness result (see \cite[Lemma 3.1]{Z}) no longer holds true in $\mathcal{H}_1$. Let $\{u_n\} \subset \mathcal{S}(\rho)$ be a minimizing sequence to \eqref{minn} for $0<\rho<\rho_c$. It follows from \eqref{mgn} that $e_{\eps}(\rho) \geq 0$. This then implies that $\{u_n\}$ is bounded in $\mathcal{H}_1$. By utilizing \eqref{minequ} and arguing by contradiction, one can obtain that vanishing does not occur for any $\eps>0$ small enough. Next, by adapting the standard scaling technique, one can derive the associated strict subadditivity inequality for any $\eps>0$ small enough, which then guarantees that dichotomy does not occur either. As a consequence, the compactness of $\{u_n\}$ in $\mathcal{H}_1$ follows immediately. Finally, the non-existence of minimizers and \eqref{non2} can be attained by invoking \eqref{mgn} and \eqref{non1}.  

In the sequel, we are going to investigate asymptotic behaviors of minimizers to \eqref{min}. The current study is motivated by \cite{LW}, where the authors considered the existence and limiting behaviors of ground states to the Hartree equation 
$$
-\Delta u+ |x|^2 u- \mu u+ \eps |u|^{p-2} u=\left(|x|^{-2} \ast |u|^2\right) u \quad \mbox{in} \,\, \R^N
$$
under the constraint
$$
\int_{\R^N} |u|^2 \,dx=\rho>0,
$$
where $N \geq 3$, $2<p<\frac{2N}{N-2}$, $\eps>0$ is a parameter and $\mu \in \R$ appearing as Lagrange multiplier is unknown. Here we are interested in rotating BECs and it turns out that the presence of the rotation does create additional difficulty in analyzing limiting behaviors of ground states to \eqref{equ}-\eqref{mass}.

\begin{thm} \label{blimit1}
Let $0<\Omega<1$, $\sigma>0$ and $0<\rho<\rho_c$. Let $u_{\eps, \rho} \in S(\rho)$ be a minimizer to \eqref{min}. Then there exists a sequence $\{\eps_k\} \subset \R^+$ satisfying $\eps_k \to 0$ as $k \to \infty$ such that
$$
u_{\eps_k, \rho} \to u_{0, \rho} \quad \mbox{in} \,\,\, \mathcal{H}^1 \cap L^{\infty}(\R^2) \,\,\, \mbox{as} \,\,\, k \to \infty,
$$
where $u_{0, \rho} \in \mathcal{H}^1$ is a minimizer to the minimization problem
\begin{align} \label{min0}
m_0(\rho):=\inf_{u \in S(\rho)}E_0(u).
\end{align}
\end{thm}

Let us now sketch the lines to prove Theorem \ref{blimit1}. First, by introducing a minimizer to \eqref{min0}, we can show that $\lim_{\eps \to 0^+} e_{\eps}(\rho)=e_0(\rho)$. It then follows that $\{u_{\eps, \rho}\}$ is bounded in $\mathcal{H}^1$. Thus, we obtain that $\{u_{\eps,\rho}\}$ is a minimizing sequence to \eqref{min0}. By adapting the same spirit as in the proof of Theorem \ref{existence}, we are able to conclude that $\{u_{\eps,\rho}\}$ is compact in $\mathcal{H}^1$, i.e. there exists a sequence $\{\eps_k\} \subset \R^+$ satisfying $\eps_k \to 0$ as $k \to \infty$ such that $u_{\eps_k, \rho} \to u_{0, \rho}$ in $\mathcal{H}^1$ as $k \to \infty$. Next, we shall demonstrate $u_{\eps_k, \rho} \to u_{0, \rho}$ in $L^{\infty}(\R^2)$ as $k \to \infty$. Since $u_{\eps_k, \rho} \in S(\rho)$ is a minimizer to \eqref{min}, then it fulfills the equation
\begin{align} \label{equ1000}
\hspace{-1.5cm}
\frac 12 \left(-\Delta + |x|^2 \right) u_{\eps_k, \rho} + \textnormal{i} \, \Omega \big(x^{\bot} \cdot \nabla u_{\eps_k, \rho}\big) +\omega_{\eps_k, \rho} u_{\eps_k, \rho} + \eps_k |u_{\eps_k, \rho}|^{2\sigma}u_{\eps_k, \rho}=|u_{\eps_k, \rho}|^2 u_{\eps_k, \rho} \quad \mbox{in} \,\,\, \R^2,
\end{align}
where $\omega_{\eps_k, \rho} \in \R$ is Lagrange multiplier. Hence, by utilizing the boundedness of $\{u_{\eps_k, \rho}\}$ in $\mathcal{H}^1$ and the regularity result of solutions to \eqref{equ1000} (see \cite [Theroem 8.8]{GT}), we are able to derive that $\{u_{\eps_k, \rho}\}$ is bounded in $H^2(B(0, R))$ for $R>0$. Since $H^2(B(0,R))$ is compactly embedded into $L^{\infty}(B(0,R))$, then $\{u_{\eps_k, \rho}\}$ is compact in $L^{\infty}(B(0, R))$. Furthermore, by employing De Giorgi-Nash-Moser theory \cite[Theorem 4.1]{HL} and comparison principle, we can achieve that $u_{\eps_k, \rho}$ decay exponentially at infinity uniformly on $k \in \N^+$. Thus, the desired conclusion follows. 

Let $0<\Omega<1$, $\sigma>0$ and $\rho = \rho_c$ or $\sigma>1$ and $\rho>\rho_c$. By Theorem \ref{existence}, we know that there exist minimizers to \eqref{min} for any $\eps>0$. However, by \cite[Theorem 1.1]{GLY}, we find that there exists no minimizers to \eqref{min0} for any $\rho \geq \rho_c$. Consequently, it would be interesting to investigate asymptotic behaviors of minimizers to \eqref{min} at the critical mass $\rho=\rho_c$ and the supercritical mass $\rho>\rho_c$.

\begin{thm}\label{blimit2}
Let $0<\Omega<1$, $\sigma>0$ and $\rho=\rho_c$. Let $u_{\eps, \rho_c} \in S(\rho_c)$ be a minimizer to \eqref{min}. Then there exists a sequence $\{\eps_k\} \subset \R^+$ satisfying $\eps_k \to 0$ as $k \to \infty$ such that
$$
\eps_k^{\frac{1}{2\sigma+2}} u_{\eps_k, \rho_c}\left(\eps_k^{\frac{1}{2\sigma+2}} x +x_{\eps_k, \rho_c}\right)e^{-\textnormal{i}\left(\Omega{\eps_k^{\frac{1}{2\sigma+2}}} \left(x \cdot x_{\eps_k, \rho_c}^{\bot}\right)-\theta_{\eps_k, \rho_c}\right)} \to \frac{Q}{\sqrt{2}} \quad \mbox{in} \,\,\, \mathcal{H}^1 \cap L^{\infty}(\R^2) \,\,\, \mbox{as} \,\,\, k \to \infty,
$$
where $x_{\eps_k, \rho_c} \in \R^2$ is the unique maximum point of $|u_{\eps_k, \rho_c}|$ satisfying $x_{\eps_k, \rho_c} \to 0$ in $\R^2$ as $k \to \infty$ and $\theta_{\eps_k, \rho_c} \in [0, 2\pi)$ is a suitable constant. 
\end{thm}

Roughly speaking, to establish Theorem \ref{blimit2}, the key step consists in obtaining the following energy estimates (see Lemma \ref{energyest1})
\begin{align*} 
e_{\eps}(\rho_c) \sim \eps^{\frac{1}{\sigma+1}}, \quad \int_{\R^2} |u_{\eps, \rho_c}|^{2\sigma+2} \,dx \sim \eps^{-\frac{\sigma}{\sigma+1}},
\end{align*} 
%and
\begin{align*}
\int_{\R^2} |\nabla u_{\eps, \rho_c}|^2 \,dx \sim \eps^{-\frac{1}{\sigma+1}}, \quad \int_{\R^2} |x|^2 |u_{\eps, \rho_c}|^2  \,dx \sim \eps^{\frac{1}{\sigma+1}}, \quad \int_{\R^2} |u_{\eps, \rho_c}|^4 \,dx  \sim \eps^{-\frac{1}{\sigma+1}}.
\end{align*} 
For convenience, we define
$$
v_{\eps, \rho_c}(x):=\eps^{\frac{1}{2\sigma+2}} u_{\eps, \rho_c}\left(\eps^{\frac{1}{2\sigma+2}} x +x_{\eps, \rho_c}\right)e^{-\textnormal{i}\left(\Omega{\eps^{\frac{1}{2\sigma+2}}} \left(x \cdot x_{\eps, \rho_c}^{\bot}\right)-\theta_{\eps, \rho_c}\right)} \in S(\rho_c).
$$
The analysis carried out below is prompted by \cite{GLY}. To begin with, we shall demonstrate that $\{|v_{\eps, \rho_c}|\}$ is compact in $H^1(\R^2)$. Since $u_{\eps, \rho_c} \in S(\rho_c)$ is a minimizer to \eqref{min}, then
\begin{align} \label{equv0001} 
\begin{split}
\hspace{-1cm}
-\frac 12 \Delta v_{\eps, \rho_c}+\textnormal{i}\, \Omega \eps^{\frac{1}{\sigma+1}} \left(x^{\bot} \cdot \nabla v_{\eps, \rho_c} \right) 
& + \frac{\eps^{\frac{1}{\sigma+1}}}{2}\left(\left(1-\Omega^2\right)\big|\eps^{\frac{1}{2\sigma+2}} x+ x_{\eps, \rho_c}\big|^2+\Omega^2 \eps^{\frac{1}{\sigma+1}} |x|^2\right) v_{\eps, \rho_c} \\ 
&+\eps^{\frac{1}{\sigma+1}} \omega_{\eps, \rho_c} v_{\eps, \rho_c}+\eps^{\frac{2}{\sigma+1}} |v_{\eps, \rho_c}|^{2\sigma} v_{\eps, \rho_c}=|v_{\eps, \rho_c}|^2 v_{\eps, \rho_c} \quad \mbox{in} \,\,\, \R^2,
\end{split}
\end{align}
where $\omega_{\eps, \rho_c} \in \R$ is Lagrange multiplier. It follows from the energy estimates that
\begin{align} \label{lm1001}
\liminf_{\eps \to 0^+}\eps^{\frac{1}{\sigma+1}} \omega_{\eps, \rho_c}>0.
\end{align}
Thus, applying \eqref{lm1001} and De Giorgi-Nash-Moser theory \cite[Theorem 4.1]{HL} together with the energy estimates leads to
\begin{align} \label{locesti}
\int_{B(0, 1)} |v_{\eps, \rho_c}|^2 \,dx \gtrsim 1.
\end{align}
This then implies that $\lim_{\eps \to 0^+} |x_{\eps, \rho_c}|=0$. It then follows that $\{|v_{\eps, \rho_c}|\}$ is bounded in $\mathcal{H}^1$. Hence, there exist a sequence $\{\eps_k\} \subset \R^+$ satisfying $\eps_k \to 0$ as $k \to \infty$ and $v_{0, \rho_c} \in S(\rho_c)$ such that $|v_{\eps_k, \rho_c}| \to v_{0, \rho_c}$ in $\mathcal{H}^1$ as $k \to \infty$ and $|v_{\eps_k, \rho_c}| \to v_{0, \rho_c}$ in $L^p(\R^2)$ as $k \to \infty$ for any $p \geq 2$ by \cite[Lemma 3.1]{Z}. Further, by invoking the energy estimates and Gagliardo-Nirenberg inequality \eqref{gn}, we can get that 
$$
\lim_{k \to \infty} \left(\int_{\R^2}\left|\nabla |v_{\eps_k, \rho_c}|\right|^2 \,dx-\int_{\R^2} |v_{\eps_k, \rho_c}|^4 \,dx\right)=0.
$$
It then yields that $\{|v_{\eps_k, \rho_c}|\}$ is compact in $H^1(\R^2)$ and $v_{0, \rho_c} \in S(\rho_c)$ is an optimal solution to Gagliardo-Nirenberg's inequality \eqref{gn}. This readily suggests that $v_{0, \rho_c}=\frac{1}{\sqrt{2}}Q(\cdot+x_0)$ for some $x_0 \in \R^2$. Since the origin is a global maximum point of $|v_{\eps_k, \rho_c}|$, then $x_0=0$. As a consequence, we obtain that $v_{\eps_k, \rho_c} \to \frac{Q}{\sqrt{2}} e^{\textnormal{i} \theta}$ in $H^1(\R^2)$ as $k \to \infty$ for some $\theta \in [0, 2\pi)$. By selecting an appropriate $\theta_{\eps_k, \rho_c}  \in [0, 2\pi)$, we then conclude that $\theta=0$. At this point, arguing as the proof of Theorem \ref{blimit2}, we are able to derive that $v_{\eps_k, \rho_c} \to \frac{Q}{\sqrt{2}}$ in $\mathcal{H}^1 \cap L^{\infty}(\R^2)$ as $k \to \infty$. Finally, noting that the origin is the unique maximum point of $Q$ and adapting $L^p$ estimates of solutions to \eqref{equv0001} (see \cite[Theorem 9.11]{GT}), we find that the origin is the unique maximum point of $|v_{\eps_k, \rho_c}|$. This completes the proof.

\begin{rem}
Under the assumptions of Theorem \ref{blimit2}, one can actually conclude that $\big\{\eps_k^{-\frac{1}{\sigma+1}} x_{\eps_k, \rho_c}\big\}\subset \R^2$ is bounded. If not, then we may assume that $\lim_{k \to \infty}\big|\eps_k^{-\frac{1}{\sigma+1}} x_{\eps_k, \rho_c}\big|=+\infty$. It follows from Faton's lemma and the energy estimates that
\begin{align*}
\int_{B(0, 1)} \liminf_{k \to \infty} \big|x+ \eps_k^{-\frac{1}{2\sigma+2}} x_{\eps_k, \rho_c}\big|^2 \left|v_{\eps_k, \rho_c}\right|^2 \,dx & \leq \liminf_{k \to \infty} \eps_k^{-\frac{1}{\sigma+1}} \int_{B(0,1)} \big|\eps_k^{\frac{1}{2\sigma+2}} x+ x_{\eps_k, \rho_c}\big|^2 \left|v_{\eps_k, \rho_c}\right|^2 \,dx \\
&\leq \liminf_{k \to \infty} \eps_k^{-\frac{1}{\sigma+1}} \int_{\R^2} \big|\eps_k^{\frac{1}{2\sigma+2}} x+ x_{\eps_k, \rho_c}\big|^2 \left|v_{\eps_k, \rho_c}\right|^2 \,dx \\
&=\liminf_{k \to \infty} \eps_k^{-\frac{1}{\sigma+1}} \int_{\R^2} |x|^2\left|u_{\eps_k, \rho_c}\right|^2 \,dx \lesssim 1.
\end{align*}
However, by \eqref{locesti} or the fact that $v_{\eps_k, \rho_c}(x) \to \frac{Q(x)}{\sqrt{2}}$ as $ k \to \infty$ for a.e. $x \in \R^2$, there holds that
$$
\int_{B(0, 1)} \liminf_{k \to \infty} \big|x+ \eps_k^{-\frac{1}{2\sigma+2}} x_{\eps_k, \rho_c}\big|^2 \left|v_{\eps_k, \rho_c}\right|^2 \,dx=+\infty.
$$
We then reach a contradiction. This implies that the desired conclusion holds true.
\end{rem}

\begin{thm}\label{blimit3}
Let $0<\Omega<1$, $\sigma>1$ and $\rho_c<\rho \leq 2 \rho_c$. Let $u_{\eps, \rho} \in S(\rho)$ be a minimizer to \eqref{min}. Then there exists $0<\Omega_0<1$ such that, for any $0<\Omega<\Omega_0$, there exists a sequence $\{\eps_k\} \subset \R^+$ satisfying $\eps_k \to 0$ as $k \to \infty$ such that
$$
\eps_k^{\frac{1}{2\sigma-2}} u_{\eps_k, \rho}\left(\eps_k^{\frac{1}{2\sigma-2}} x +x_{\eps_k, \rho}\right)
%e^{-\textnormal{i}\left(\Omega{\eps_k^{\frac{1}{2\sigma-2}}} \left(x \cdot x_{\eps_k, \rho}^{\bot}\right)-\theta_{\eps_k, \rho}\right)} 
e^{-\textnormal{i} \, \Omega{\eps_k^{\frac{1}{2\sigma-2}}} \left(x \cdot x_{\eps_k, \rho}^{\bot}\right)} 
\to W \quad \mbox{in} \,\,\, \mathcal{H}^1 \cap L^{\infty}(\R^2) \,\,\, \mbox{as} \,\,\, k \to \infty,
$$
where $x_{\eps_k, \rho} \in \R^2$ is a maximum point of $|u_{\eps_k, \rho}|$
%$\theta \in [0, 2\pi)$ is a suitable constant phase 
and $W \in S(\rho)$ is a solution to the equation
\begin{align} \label{equw}
-\frac 12 \Delta v+\omega_{0, \rho} v+ |v|^{2\sigma} v=|v|^2v \quad \mbox{in} \,\,\, \R^2.
\end{align}
%If in addition $\lim_{k \to \infty} |x_{\eps_k, \rho}|=0$, then $x_{\eps_k, \rho} \in \R^2$ is the unique maximum point of $|u_{\eps_k, \rho}|$ and $W$ is the positive radially symmetric solution to \eqref{equw}.
\end{thm}

\begin{rem}
The conditions $0<\Omega<\Omega_0$ and $\rho_c<\rho \leq 2 \rho_c$ are only intended to guarantee that the underlying Lagrange multiplier is positive.
\end{rem}

In an analogous manner, to demonstrate Theorem \ref{blimit3}, the essential step lies in deriving the energy estimates below (see Lemma \ref{energyest2})
$$
e_{\eps}(\rho) \sim - \eps^{-\frac{1}{\sigma-1}}, \quad \int_{\R^2} |\nabla u_{\eps, \rho}|^2 \,dx \sim \eps^{-\frac{1}{\sigma-1}}, \quad \int_{\R^2} |u_{\eps, \rho}|^{4} \,dx \sim  \eps^{-\frac{1}{\sigma-1}},
$$
$$
\int_{\R^2}|x|^2 |u_{\eps, \rho}|^2 \,dx \sim  \eps^{-\frac{1}{\sigma-1}}, \quad \int_{\R^2} |u_{\eps, \rho}|^{2\sigma+2} \,dx \lesssim  \eps^{-\frac{\sigma}{\sigma-1}}.
$$
Since $e_{\eps}(\rho)$ becomes unbounded from below as $\eps \to 0^+$, then the current situation is distinct from the one treated in Theorem \ref{blimit2}. In this situation, Pohozaev's identity comes into play. Let us define
$$
v_{\eps, \rho}(x):=\eps^{\frac{1}{2\sigma-2}} u_{\eps, \rho}\left(\eps^{\frac{1}{2\sigma-2}} x +x_{\eps, \rho}\right)e^{-\textnormal{i}\, \Omega{\eps^{\frac{1}{2\sigma-2}}} \left(x \cdot x_{\eps, \rho}^{\bot}\right)} \in S(\rho).
$$
It then follows that
\begin{align} \label{equve100} 
\begin{split}
\hspace{-1cm}
-\frac 12 \Delta v_{\eps, \rho}+\textnormal{i}\, \Omega \eps^{\frac{1}{\sigma-1}} \left(x^{\bot} \cdot \nabla v_{\eps, \rho} \right) 
& + \frac{\eps^{\frac{1}{\sigma-1}}}{2}\left(\left(1-\Omega^2\right)\left|\eps^{\frac{1}{2\sigma-2}} x+ x_{\eps, \rho}\right|^2+\Omega^2 \eps^{\frac{1}{\sigma-1}} |x|^2\right) v_{\eps, \rho} \\
&+\eps^{\frac{1}{\sigma-1}} \omega_{\eps, \rho} v_{\eps, \rho}+ |v_{\eps, \rho}|^{2\sigma} v_{\eps, \rho}=|v_{\eps, \rho}|^2v_{\eps, \rho} \quad \mbox{in} \,\,\, \R^2.
\end{split}
\end{align}
First, exploiting Pohozaev's identity satisfied by $v_{\eps, \rho}$ and the energy estimates shows that there exists $0<\Omega_0<1$ such that, for any $0<\Omega<\Omega_0$ and $\rho_c<\rho \leq 2 \rho_c$,
\begin{align} \label{lm1000}
\liminf_{\eps \to 0^+} \eps^{\frac{1}{\sigma-1}} \omega_{\eps, \rho}>0.
\end{align}
Thereby, applying \eqref{lm1000} and De Giorgi-Nash-Moser theory \cite[Theorem 4.1]{HL} jointly with the energy estimates, we can conclude that
$$
\int_{B(0, 1)} |v_{\eps, \rho}|^2 \,dx \gtrsim 1.
$$
This implies that $\{\eps^{\frac{1}{2\sigma-2}}x_{\eps, \rho}\} \subset \R^2$ is bounded. It then follows that $\{v_{\eps, \rho}\}$ is bounded in $H^1(\R^2)$. Moreover, utilizing \eqref{lm1000} and De Giorgi-Nash-Moser theory \cite[Theorem 4.1]{HL} along with comparison principle indicates that $v_{\eps, \rho}$ decays exponentially at infinity uniformly on $\eps>0$ small enough. Accordingly, we obtain that $\{v_{\eps, \rho}\}$ is bounded in $\mathcal{H}^1$. It then yields that there exist a sequence $\{\eps_k\} \subset \R^+$ satisfying $\eps_k \to 0$ as $k \to \infty$ and $v_{0, \rho} \in \mathcal{H}^1$ such that $v_{\eps_k, \rho} \to v_{0, \rho_c}$ in $\mathcal{H}^1$ as $k \to \infty$ and  $v_{\eps_k, \rho} \to v_{0, \rho}$ in $L^p(\R^2)$ as $k \to \infty$ for any $p \geq 2$ by \cite[Lemma 3.1]{Z}. As an application of \eqref{equve100} and the energy estimates, we then arrive at
$$
-\frac 12 \Delta v_{0, \rho}+\omega_{0, \rho}  v_{0, \rho}+ | v_{0, \rho}|^{2\sigma} v_{0, \rho}=|v_{0, \rho}|^2 v_{0, \rho}\quad \mbox{in} \,\,\, \R^2.
$$
Since $\omega_{0, \rho}>0$ by \eqref{lm1000}, then $v_{\eps_k, \rho} \to v_{0, \rho_c}$ in $\mathcal{H}^1$ as $k \to \infty$. Next, reasoning as the proof of Theorem \ref{blimit1}, we can conclude that $v_{\eps_k, \rho} \to v_{0, \rho_c}$ in $L^{\infty}(\R^2)$ as $k \to \infty$. 

\begin{rem}
When $0<\rho<\rho_c$, it follows from Theorem \ref{blimit1} that ground states to \eqref{equ}-\eqref{mass} are bounded in $\mathcal{H}^1$ as $\eps \to 0^+$. While $\rho \geq \rho_c$, one concludes from Theorems \ref{blimit2} and \ref{blimit3} that ground states to \eqref{equ}-\eqref{mass} are unbounded and blow up in $\mathcal{H}^1$ as $\eps \to 0^+$. This is reminiscent of dynamical behaviors of ground states to nonlinear Schr\"odinger equations (see \cite{Ca}).
\end{rem}

In the following, we are going to investigate asymptotic behavior of minimizers to \eqref{min} as $\eps \to +\infty$, which corresponds to Thomas-Fermi limit of the minimizers. Let us introduce the so-called Thomas-Fermi minimization problem as
\begin{align} \label{min2}
e_{\infty}(\rho):=\inf_{u \in M(\rho)}E_{\infty}(u),
\end{align}
where 
$$
M(\rho):=\left\{u \in \mathcal{M}(\R^2) \cap L^2(\R^2) : \int_{\R^2}|u|^2 \,dx=\rho \right\},  \quad 
\mathcal{M}(\R^2):= L^2(\R^2, |x|^2 \,dx) \cap L^{2\sigma+2}(\R^2)
$$
and
$$
E_{\infty}(u):=\frac{1-\Omega^2}{2}\int_{\R^2}\left|x\right|^2|u|^2 \,dx +\frac{1}{\sigma+1}\int_{\R^2} |u|^{2\sigma+2} \,dx.
$$
It reveals from Lemma \ref{existencetf} that \eqref{min2} possesses a unique minimizer up to phases, which is non-negative, radially symmetric and decreasing in the radial direction. Indeed, to gain the existence of minimizers, we shall demonstrate that any minimizing sequence to \eqref{min2} is compact in $\mathcal{M}(\R^2)$. In addition, radial symmetry and decreasing property follows directly from the symmetric-decreasing rearrangement arguments in \cite{LL}.  Since $e_{\infty}(\rho)$ is convex on $[0, +\infty)$, then uniqueness follows immediately. Let $u^{TF} \in M(\rho)$ be the nonnegative minimizer to \eqref{min2}. Hence, there exists Lagrange multiplier $\mu^{TF}>0$ such that
$$
\mu^{TF} u^{TF} =(1-\Omega^2) |x|^2 u^{TF} + 2 |u^{TF}|^{2\sigma} u^{TF}\quad \mbox{in} \,\,\, \R^2.
$$
Thereby, we can compute that
\begin{align*}
u^{TF}(x)=\left\{
\begin{aligned}
&\left(\frac{\mu^{TF}-(1-\Omega^2)|x|^2}{2}\right)^{\frac {1}{2\sigma}}, \quad & |x| \leq \sqrt{\frac{\mu^{TF}}{1-\Omega^2}},\\
&0, & |x| >\sqrt{\frac{\mu^{TF}}{1-\Omega^2}}.
\end{aligned}
\right.
\end{align*}

\begin{thm} \label{blimit4}
Let $0<\Omega<1$, $\sigma>0$ and $\rho=\rho_c$ or $\sigma \geq 1$ and $\rho>\rho_c$. Let $u_{\eps, \rho} \in S(\rho)$ be a minimizer to \eqref{min}. Then there exists a sequence $\{\eps_k\} \subset \R^+$ satisfying $\eps_k \to +\infty$ as $k \to \infty$ such that
$$
\eps^{\frac{1}{2\sigma+2}} u_{\eps_k, \rho}\left(\eps_k^{\frac{1}{2\sigma+2}} x\right)e^{\textnormal{i}\theta_{\eps_k, \rho}} \to u^{TF} \quad \mbox{in} \,\,\, L^{2}(\R^2) \cap L^{2\sigma+2}(\R^2)  \,\,\, \mbox{as} \,\,\, k \to \infty,
$$
where $\theta_{\eps_k, \rho} \in [0, 2 \pi)$ is a proper constant.
\end{thm}

Under the present circumstance, one finds that $e_{\eps}(\rho)$ is unbounded from above as $\eps \to +\infty$, which is different from the previous cases as $\eps \to 0^+$. To prove Theorem \ref{blimit4}, one initially needs to establish following energy estimates (see Lemma \ref{energyest3})  
$$
e_{\eps}(\rho) \sim \eps^{\frac{1}{\sigma+1}},  \quad \int_{\R^2} |u_{\eps, \rho}|^{2\sigma+2} \,dx \sim \eps^{-\frac{\sigma}{\sigma+1}}, \quad \int_{\R^2} |x|^2 |u_{\eps, \rho}|^2 \,dx \sim \eps^{\frac{1}{\sigma+1}},
$$
$$
\quad \int_{\R^2} |\nabla u_{\eps, \rho}|^2 \,dx \lesssim \eps^{\frac{1}{\sigma+1}}, \quad \int_{\R^2} |u_{\eps, \rho}|^4 \,dx \lesssim 
\left\{
\begin{aligned}
\eps^{\frac{1-2\sigma}{\sigma+1}}, \quad & 0<\sigma<1,\\
\eps^{-\frac{1}{\sigma+1}}, \quad & \sigma \geq 1.
\end{aligned} 
\right.
$$
Define
$$
v_{\eps, \rho}(x):=\eps^{\frac{1}{2\sigma+2}} u_{\eps, \rho}\left(\eps^{\frac{1}{2\sigma+2}} x\right) \in S(\rho).
$$
First, relying on \eqref{minequ} and the energy estimates, one can conclude that $\lim_{\eps \to +\infty} E_{\infty}(v_{\eps, \rho})=e_{\infty}(\rho)$. This shows that $\{v_{\eps, \rho}\} \subset S(\rho)$ is a minimizing sequence to \eqref{min2}. It then follows from the proof of Lemma \ref{existencetf} that $v_{\eps, \rho}$ is compact in $L^2(\R^2) \cap L^{2\sigma+2}(\R^2)$. Since \eqref{min2} admits a unique minimizers up to phases by Lemma \ref{existencetf}, by choosing a proper constant $\theta_{\eps, \rho} \in [0, 2 \pi)$, we then get the desired conclusion.

%\begin{rem}
%As an application of Theorem \ref{blimit4}, there holds that $\|u_{\eps_k, \rho}\|_{\infty} \sim \eps_k^{-\frac{1}{2\sigma+2}}$ for any $k \in \N^+$ large enough. Indeed, it is equivalent to verify that $\|v_{\eps_k, \rho}\|_{\infty} \sim 1$ for any $k \in \N^+$ large enough. It follows from Theorem \ref{blimit4} that
%$$
%1 \lesssim \int_{\R^2} |v_{\eps_k, \rho}|^{2 \sigma+2} \,dx \leq \|v_{\eps_k, \rho}\|_{\infty}^{2 \sigma} \int_{\R^2}|v_{\eps_k, \rho}|^2 \,dx=\rho \|v_{\eps_k, \rho}\|_{\infty}^{2 \sigma}.
%$$
%This implies that $\|v_{\eps_k, \rho}\|_{\infty}\gtrsim 1$. If $\lim_{k \to \infty}\|v_{\eps_k, \rho}\|_{\infty}=0$, by H\"older's inequality, then $\lim_{k \to \infty}\|v_{\eps_k, \rho}\|_{2\sigma+2}=0$. This is impossible. Thus, the conclusion follows.
%\end{rem}
 
Lastly, we shall turn to consider asymptotic behaviors of minimizers to \eqref{minn} for $\Omega=1$ as $\eps \to 0^+$. The result reads as follows.

\begin{thm} \label{blimit5}
Let $\Omega=1$, $0<\sigma<1$ and $0<\rho<\rho_c$ . Let $u_{\eps, \rho} \in \mathcal{S}(\rho)$ be a minimizer to \eqref{minn}. Then there exists a sequence $\{\eps_k\} \subset \R^+$ satisfying $\eps_k \to 0$ as $k \to \infty$ such that
$$
u_{\eps_k, \rho} \to u_{0, \rho} \quad \mbox{in} \,\,\, \mathcal{H}_1 \quad \mbox{and} \quad |u_{\eps_k, \rho}| \to |u_{0, \rho}| \quad \mbox{in} \,\,\, L^{\infty}(\R^2) \,\,\, \mbox{as} \,\,\, k \to \infty.
$$
Moreover, if $0<\rho<\frac{\rho_c}{2}$, then $u_{\eps_k, \rho}\to u_{0, \rho}$ in $L^{\infty}(\R^2)$ as $k \to \infty$, where $u_{0, \rho} \in \mathcal{S}(\rho)$ is a minimizer to the minimization problem
\begin{align} \label{min01}
e_0(\rho):=\inf_{u \in \mathcal{S}(\rho)}E_0(u).
\end{align}
\end{thm}

\begin{rem}
The hypothesis $0<\rho<\frac{\rho_c}{2}$ is imposed to ensure that $u_{\eps, \rho}$ decays exponentially at infinity in the spirit of \cite[Theorem 1.3]{SS}, by which one has that $u_{\eps, \rho} \in \mathcal{H}^1$.
\end{rem}

In this situation, we need to work in the natural energy space $\mathcal{H}_1$, which causes the analysis conducted here differ from the one carried out in the proof of Theorem \ref{blimit1}. Broadly speaking, by introducing a minimizer to \eqref{min01}, one can show that $\lim_{\eps \to 0^+} e_{\eps}(\rho)=e_0(\rho)$. It then follows that $\{u_{\eps, \rho}\} \subset \mathcal{S}(\rho)$ is a minimizing sequence to \eqref{min01}. Proceeding as the proof of Theorem \ref{cexistence} and relying on the concentration compactness principle in \cite{Li1}, one then has that $\{u_{\eps, \rho}\} $ is compact in $\mathcal{H}_1$. This implies that there exists a sequence $\{\eps_k\} \subset \R^+$ satisfying $\eps_k \to 0$ as $k \to \infty$ such that $u_{\eps_k, \rho} \to u_{0, \rho}$ in $\mathcal{H}_1$ as $k \to \infty$. Since $u_{\eps_k, \rho} \in \mathcal{S}(\rho)$ is a minimizer to \eqref{minn}, then it enjoys the equation
\begin{align} \label{equnn}
-\frac 12 \left(\nabla - \textnormal{i} x^{\bot}\right)^2 u_{\eps_k, \rho} + \omega_{\eps_k, \rho} u_{\eps_k, \rho}+ \eps_k |u_{\eps, \rho}|^{2\sigma} u_{\eps_k, \rho}=|u_{\eps_k, \rho}|^2 u_{\eps_k, \rho} \quad \mbox{in} \,\,\, \R^2,
\end{align}
where $\omega_{\eps_k, \rho} \in \R$ is Lagrange multiplier. Next, by applying the classical diamagnetic inequality (see \cite[Theorem 7.21]{LL}) and the interior estimates of solutions to \eqref{equnn} (see \cite[Theorem 4.1]{LP}), one gets that $\{|u_{\eps_k, \rho}|\}$ is compact in $L^{\infty}(\R^2)$. It remains to verify that  $\{u_{\eps_k, \rho}\}$ is compact in $L^{\infty}(\R^2)$. Noting that $u_{0, \rho} \in \mathcal{S}(\rho)$ fulfills the equation
$$
-\frac 12 \left(\nabla - \textnormal{i} x^{\bot}\right)^2 u_{0, \rho} + \omega_{0, \rho} u_{0, \rho}=|u_{0, \rho}|^2 u_{0, \rho} \quad \mbox{in} \,\,\, \R^2,
$$
and invoking \eqref{mgn} and \eqref{minequ} jointly with the assumption $0<\rho<\frac{\rho_c}{2}$, one then gets that $-1<\omega_{0, \rho}<0$. Since $\lim_{k \to \infty} \omega_{\eps_k, \rho}=\omega_{0, \rho}$, then $-1<\omega_{\eps_k, \rho}<0$ for any $k \in \N^+$ large enough. Therefore, utilizing \cite[Theorem 1.3]{SS} yields that $u_{\eps, \rho}$ decays exponentially at infinity. This immediately gives that $u_{\eps_k, \rho} \in \mathcal{H}^1$. At this point, by arguing as the proof of Theorem \ref{blimit1}, the desired conclusion follows accordingly. 

The paper is organized as follows. In Section \ref{S1}, we shall discuss the existence of ground states to \eqref{equ}-\eqref{mass} and present the proofs of Theorems \ref{existence} and \ref{cexistence}. Section \ref{S2} is devoted to the consieration of asymptotic behaviors of ground states to \eqref{equ}-\eqref{mass} and contains the proofs of Theorems \ref{blimit1}-\ref{blimit5}. 

\section{Existence and Non-existence of ground states} \label{S1}

In this section, we shall discuss the existence and non-existence of minimizers to \eqref{min} and present the proofs of Theorems \ref{existence} and \ref{cexistence}. 

\begin{proof}[Proof of Theorem \ref{existence}] Let us first assume that $0<\Omega < 1$. Let $\eps>0$ and $u \in S(\rho)$ for $\rho>0$. From the well-known diamagnetic inequality (see \cite[Theorem 7.21]{LL}), we find that
\begin{align*}
\int_{\R^2}|\nabla u|^2 \,dx-2\Omega \int_{\R^2} \overline{u} L_z u \,dx&=\int_{\R^2}\left|\left(\nabla -\textnormal{i} \Omega x^{\bot}\right) u\right|^2 \,dx -\Omega^2\int_{\R^2} |x|^2 |u|^2 \,dx \\
&\geq \int_{\R^2}\left|\nabla |u|\right|^2 \,dx-\Omega^2\int_{\R^2}|x|^2 |u|^2 \,dx.
\end{align*}
It then follows that
\begin{align} \label{es1}
\begin{split}
\hspace{-0.5cm} 
E_{\eps}(u) 
%& = \frac 12 \int_{\R^2}\left|\left(\nabla -\textnormal{i} \Omega x^{\bot}\right) u\right|^2 \,dx +\frac{1-\Omega^2}{2} \int_{\R^2}|x|^2 |u|^2 \,dx+\frac{\eps}{\sigma+1} \int_{\R^2} |u|^{2\sigma+2} \,dx -\frac{1}{2} \int_{\R^2} |u|^4 \,dx \\
& \geq \frac{1}{2} \int_{\R^2}\left|\nabla |u|\right|^2 \,dx + \frac{1-\Omega^2}{2} \int_{\R^2}|x|^2 |u|^2 \,dx+\frac{\eps}{\sigma+1} \int_{\R^2} |u|^{2\sigma+2} \,dx -\frac{1}{2} \int_{\R^2} |u|^4 \,dx.
\end{split}
\end{align}
Moreover, from Gagliardo–Nirenberg's inequality \eqref{gn}, we know that, for any $0<\rho \leq \rho_c$, 
$$
\int_{\R^2}\left|\nabla |u|\right|^2 \,dx \geq  \int_{\R^2} |u|^4 \,dx.
$$
Therefore, by \eqref{es1}, we conclude that, for any $0<\rho \leq \rho_c$,
\begin{align} \label{bdd11}
E_{\eps}(u) \geq \frac{1-\Omega^2}{2} \int_{\R^2}|x|^2 |u|^2 \,dx+\frac{\eps}{\sigma+1} \int_{\R^2} |u|^{2\sigma+2} \,dx>0.
\end{align}
As a consequence, we obtain that $m_{\eps}(\rho) \geq 0$ for any $0<\rho \leq \rho_c$. On the other hand, by Young's inequality, we have that, for any $0<\gamma<1$,
\begin{align} \label{young}
2\Omega \left|\int_{\R^2}  \overline{u} L_z u \,dx \right| \leq \frac{\Omega^2}{\gamma} \int_{\R^2} |x|^2|u|^2 \,dx + {\gamma}\int_{\R^2} |\nabla u|^2 \,dx.
\end{align}
% Selecting $0<\gamma<1$ be such that $\Omega^2<\gamma<1$, we then have that
This then indicates that
\begin{align} \label{bdd}
\begin{split}
E_{\eps}(u) & \geq \frac{1-\gamma}{2} \int_{\R^2} |\nabla u|^2 \,dx +\frac 12 \left(1-\frac{{\Omega}^2}{\gamma}\right) \int_{\R^2} |x|^2|u|^2 \,dx\\
& \quad +\frac{\eps}{\sigma+1} \int_{\R^2} |u|^{2\sigma+2} \,dx -\frac{1}{2} \int_{\R^2} |u|^4 \,dx.
\end{split}
\end{align}
When $0<\sigma<1$, by Gagliardo-Nirenberg's inequality obtained independently in \cite{G, N} and Young's inequality, we get that, for any $0<\gamma<1$,
\begin{align} \label{bdd1}
\begin{split}
\int_{\R^2} |u|^4 \,dx &\leq C_{\sigma} \left(\int_{\R^2} |\nabla u|^2 \,dx\right)^{1-\sigma} \int_{\R^2} |u|^{2\sigma+2} \,dx\\
& \leq \frac{1-\gamma}{2} \int_{\R^2} |\nabla u|^2 \,dx + C_{\sigma, \gamma} \left(\int_{\R^2} |u|^{2\sigma+2} \,dx\right)^{\frac{1}{\sigma}},
\end{split}
\end{align}
where $C_{\sigma}>0$ and $C_{\sigma, \gamma}>0$. While $\sigma > 1$, by H\"older's inequality and Young's inequality, we obtain that
\begin{align} \label{bdd2}
\begin{split}
\int_{\R^2} |u|^4 \,dx &\leq \left(\int_{\R^2} |u|^2 \,dx\right)^{1-\frac{1}{\sigma}} \left(\int_{\R^2} |u|^{2\sigma+2} \,dx\right)^{\frac{1}{\sigma}} \\
&\leq \frac{2\eps}{\sigma+1} \int_{\R^2} |u|^{2\sigma+2} \,dx+\frac{\sigma}{\sigma-1}\left(\frac{\sigma+1}{2\eps \sigma}\right)^{\frac{1}{\sigma-1}} \int_{\R^2} |u|^2 \,dx.
\end{split}
\end{align}

Let $\{u_n\} \subset S(\rho)$ be a minimizing sequence to \eqref{min}. First, we consider the case $0<\sigma<1$ and $0<\rho \leq \rho_c$. Thanks to $m_{\eps}(\rho) \geq 0$, by using \eqref{bdd11}, \eqref{bdd} and \eqref{bdd1}, we then obtain that $\{u_n\}$ is bounded in $\mathcal{H}^1$. Accordingly, we may assume that there exists $u \in \mathcal{H}^1$ such that $u_n \wto u$ in $\mathcal{H}^1$ as $n \to \infty$. Furthermore, by the compactness result (\cite[Lemma 3.1]{Z}), we know that $u_n \to u$ in $L^p(\R^2)$ for any $p \geq 2$. In view of \eqref{young}, we find that
\begin{align*}
\frac{1-\gamma}{2} \int_{\R^2} |\nabla u|^2 \,dx +\frac 12 \left(1-\frac{{\Omega}^2}{\gamma}\right) \int_{\R^2} |x|^2|u|^2 \,dx 
&\leq \frac 12 \int_{\R^N}  |\nabla u|^2 +|x|^2|u|^2 \,dx -\Omega \int_{\R^2} \overline{u} L_z u \,dx \\
& \leq  \frac{1+\gamma}{2} \int_{\R^2} |\nabla u|^2 \,dx +\frac 12 \left(1+\frac{{\Omega}^2}{\gamma}\right) \int_{\R^2} |x|^2|u|^2 \,dx.
\end{align*}
Selecting $\Omega^2<\gamma<1$, we then have that the quadratic part of $E_{\eps}$ together with $L^2$-norm forms an equivalent norm on $\mathcal{H}^1$. Hence, we can conclude that $E_{\eps}$ is weakly lower semi-continuous on $\mathcal{H}^1$ and 
$$
E_{\eps}(u) \leq \liminf_{n \to \infty} E_{\eps}(u_n)=m_{\eps}(\rho).
$$
On the other hand, since $u \in S(\rho)$, then $E_{\eps}(u) \geq m_{\eps}(\rho)$. Consequently, we have that $E_{\eps}(u)=m_{\eps}(\rho)$. This in turn implies that $\{u_n\}$ is compact in $\mathcal{H}^1$. In particular, we have the existence of minimizers to \eqref{min}.

Next, we shall treat the case $\sigma>1$ and $\rho>0$. It follows from \eqref{bdd} and \eqref{bdd2} that $m_{\eps}(\rho)>-\infty$ and $\{u_n\}$ is bounded in $\mathcal{H}^1$. Now, arguing as previously, we are able to obtain the desired conclusion. 

In the following, we shall handle the non-existence of minimizer to \eqref{min} for $0<\sigma<1$ and $\rho>\rho_c$. Define
\begin{align*} % \label{defut}
u_{\tau}:=\sqrt{\frac{\rho}{2\rho_c}} \tau Q(\tau \cdot) \in S(\rho), \quad \tau>0.
\end{align*}
Since $u_{\tau}$ is radially symmetric, then $L_z u_{\tau}=0$. Therefore, by employing \eqref{idq}, it is simple to calculate that
\begin{align} \label{ubdd}
\begin{split}
E_{\eps}(u_{\tau})&=\frac{\tau^2\rho}{4\rho_c} \left(1-\frac{\rho}{\rho_c}\right) \int_{\R^2} |\nabla Q|^2 \,dx+\frac{\rho}{4\tau^2\rho_c} \int_{\R^2} |x|^2|Q|^2 \,dx\\
& \quad +\frac{\eps \tau^{2\sigma}}{\sigma+1}\left(\frac{\rho}{2\rho_c}\right)^{\sigma+1}\int_{\R^2} |Q|^{2\sigma+2} \,dx.
\end{split}
\end{align}
Due to $0<\sigma<1$, we then have that $E(u_{\tau}) \to -\infty$ as $\tau \to +\infty$ for any $\rho>\rho_c$. As a result, we infer that $m_{\eps}(\rho)=-\infty$ and there exists no minimizers to \eqref{min} for $\rho>\rho_c$. 

Finally, we shall turn to deal with the case $\sigma=1$. Let $0<\eps<1$. As an application of \eqref{idq} and \eqref{ubdd}, we conclude that
\begin{align} \label{massc}
E(u_{\tau})=\frac{\tau^2\rho}{4\rho_c} \left(1-\frac{(1-\eps)\rho}{\rho_c}\right) \int_{\R^2} |\nabla Q|^2 \,dx+\frac{\rho}{4\tau^2\rho_c} \int_{\R^2} |x|^2|Q|^2 \,dx.
\end{align}
If $\rho>\frac{\rho_c}{1-\eps}$, then $E(u_{\tau}) \to -\infty$ as $\tau \to +\infty$. This then indicates that $m_{\eps}(\rho)=-\infty$ and there exists no minimizers to \eqref{min} for any $\rho>\frac{\rho_c}{1-\eps}$. 
%Observe that 
%\begin{align} \label{es2}
%\begin{split}
%E_{\eps}(u)&=\frac{1-\Omega}{2} \int_{\R^2} |\nabla u|^2 \,dx + \frac{\Omega}{2} \int_{\R^2}\left|\left(\nabla -\textnormal{i} x^{\bot}\right) u\right|^2 \,dx\\
%& \quad +\frac{1-\Omega}{2} \int_{\R^2}|x|^2 |u|^2 \,dx-\frac{1-\eps}{2} \int_{\R^2}|u|^4\,dx.
%\end{split}
%\end{align}
If $0<\rho \leq \frac{\rho_c}{1-\eps}$, by Gagliardo-Nirenberg's inequality \eqref{gn}, then
$$
\int_{\R^2} |u|^4 \,dx \leq \frac{\rho}{\rho_c}\int_{\R^2}\left|\nabla |u|\right|^2 \,dx \leq \frac{1}{1-\eps}\int_{\R^2}\left|\nabla |u|\right|^2 \,dx.
$$
It then follows from \eqref{es1} that
\begin{align*}
E_{\eps}(u) \geq \frac{1}{2} \int_{\R^2}\left|\nabla |u|\right|^2 \,dx + \frac{1-\Omega^2}{2} \int_{\R^2}|x|^2 |u|^2 \,dx-\frac{1-\eps}{2} \int_{\R^2} |u|^{4} \,dx \geq \frac{1-\Omega^2}{2} \int_{\R^2}|x|^2 |u|^2 \,dx.
\end{align*}
Hence, we get that $m_{\eps}(\rho) \geq 0$ for any $0<\rho \leq \frac{\rho_c}{1-\eps}$. At this point, reasoning as before, we can establish the existence of minimizers to \eqref{min} for $0<\rho \leq \frac{\rho_c}{1-\eps}$. 

Next, we shall consider the case $\eps \geq 1$. First, utilizing \eqref{es1}, we derive that $m_{\eps}(\rho) \geq 0$ for any $\rho>0$. Therefore, by adapting similar arguments as previously, we are able to conclude the existence of minimizers to \eqref{min} for any $\rho>0$. This completes the proof of the assertion $(\textnormal{i})$.

We are now in a position to consider the case $\Omega>1$. Let $\varphi \in C^{\infty}_0(\R^2)$ be such that $0 \leq \varphi(x) \leq 1$ for $x \in \R^2$, $\varphi(x)=1$ for $|x| \leq 1$ and $\varphi(x)=0$ for $|x| \geq 2$. Define
$$
w_{\tau, x_0}:=A_{\tau} \frac{\tau}{\|Q\|_2} \varphi(\cdot-x_0) Q(\tau(\cdot-x_0)) e^{\textnormal{i}\Omega x\cdot x^{\bot}_0}:=f_{\tau, x_0}e^{\textnormal{i}\Omega x\cdot x^{\bot}_0}, \quad \tau>0.
$$
where $x_0 \in \R^2\backslash \{0\}$ and $A_{\tau} >0$ is a constant such that $w_{\tau, x_0} \in S(\rho)$.  Observe that
\begin{align} \label{defw}
\frac{\rho}{A_{\tau}^2}=\frac{1}{\|Q\|_2^2} \int_{\R^2} \left|\varphi \left(\frac{\cdot}{\tau}\right)\right|^2|Q|^2  \,dx=1+O(\tau^{-\infty}) \quad \mbox{as} \,\,\, \tau \to +\infty,
\end{align}
where $f(\tau)=O(\tau^{-\infty})$ denotes that $\lim_{\tau \to +\infty} |f(\tau)| \tau^s=0$ for any $s>0$. It is immediate to compute that
$$
\nabla w_{\tau, x_0}=\left(\nabla f_{\tau, x_0} + \textnormal{i} \Omega x^{\bot}_0 f_{\tau, x_0}\right) e^{\textnormal{i}\Omega x\cdot x^{\bot}_0}, \quad
\overline{w}_{\tau, x_0} L_z w_{\tau, x_0}=f_{\tau,x_0} L_z f_{\tau,x_0}+\Omega (x \cdot x_0) |f_{\tau,x_0}|^2.
$$
Since $f$ is real-valued, by the divergence theorem, then 
$$
\int_{\R^2} f_{\tau,x_0} L_z f_{\tau,x_0} \,dx=0.
$$
As a result, invoking \eqref{idq} and \eqref{defw}, we conclude that
\begin{align*}
E_{\eps}(w_{\tau, x_0})&=\frac 12 \int_{\R^2} |\nabla f_{\tau, x_0}|^2 \,dx + \frac {\Omega^2 |x_0|^2}{2} \int_{\R^2} |f_{\tau, x_0}|^2 \,dx + \frac 12 \int_{\R^2} |x|^2|f_{\tau, x_0}|^2 \,dx \\
& \quad -\Omega^2 \int_{\R^2} (x \cdot x_0) |f_{\tau,x_0}|^2 \,dx+\frac{\eps}{\sigma+1} \int_{\R^2} |f_{\tau,x_0}|^{2\sigma+2} \,dx -\frac{1}{2} \int_{\R^2} |f_{\tau,x_0}|^4 \,dx \\
&=\frac{\tau^2 \rho}{2\|Q\|_2^2} \left(1-\frac{2\rho}{\|Q\|_2^2}\right)\int_{\R^2}|\nabla Q|^2 \,dx+\frac{|x_0|^2 \rho}{2} \left(1-\Omega^2\right) \\
& \quad + \frac{\tau^{2\sigma}\rho^{\sigma+1}\eps}{\sigma+1} \int_{\R^2} |Q|^{2\sigma+2} \,dx+o_{\tau}(1),
\end{align*}
where $f(\tau)=o_{\tau}(1)$ denotes that $f(\tau) \to 0$ as $\tau \to +\infty$. Since $\Omega>1$ and $x_0 \in \R^2\backslash \{0\}$ is arbitrary, then $m_{\eps}(\rho)=-\infty$ for any $\rho>0$. This completes the proof.
\end{proof}

\begin{proof} [Proof of Theorem \ref{cexistence}] 
%Since $\mathcal{H}^1 \subset \mathcal{H}_1$ and $Q \in \mathcal{H}_1$, then
%$$
%\inf_{u \in \mathcal{H}^1\backslash \{0\}} \frac{\int_{\R^2} \left|\left(\nabla -\textnormal{i} x^{\bot}\right) u\right|^2 \,dx \int_{\R^2} |u|^2 \,dx}{\int_{\R^2} |u|^4 \,dx}
%$$
%It follows from \cite[Lemma 2.3]{D} that
%\begin{align} \label{mgn}
%\int_{\R^2} |u|^4 \,dx \leq \frac{2}{\|Q\|_2^2} \int_{\R^2}\left|\left(\nabla -\textnormal{i} x^{\bot}\right) u\right|^2  \,dx \int_{\R^2} |u|^2 \,dx, \quad \forall \, u \in \mathcal{H}_1,
%\end{align}
%where the optimal constant cannot be achieved. 
Let $u \in \mathcal{S}(\rho)$ for any $\rho>0$. In view of \eqref{mgn}, we can conclude that
\begin{align} \label{cbdd}
\begin{split}
E_{\eps}(u)&=\frac{1}{2} \int_{\R^2}\left|\left(\nabla -\textnormal{i} x^{\bot}\right) u\right|^2 \,dx+\frac{\eps}{\sigma+1} \int_{\R^2} |u|^{2\sigma+2} \,dx -\frac{1}{2} \int_{\R^2} |u|^4 \,dx  \\
& \geq \frac 12 \left(1-\frac{2 \rho}{\|Q\|_2^2}\right) \int_{\R^2}\left|\left(\nabla -\textnormal{i} x^{\bot}\right) u\right|^2 \,dx+\frac{\eps}{\sigma+1} \int_{\R^2} |u|^{2\sigma+2} \,dx.
\end{split}
\end{align}
This necessarily implies that $m_{\eps}(\rho) \geq 0$ for any $0<\rho \leq \rho_c$. 
%Since $0<\sigma < 1$, by H\"older's inequality, then 
%\begin{align} \label{v1}
%\int_{\R^2} |u|^{2\sigma+2} \,dx \leq \left(\int_{\R^2} |u|^2 \,dx\right)^{1-\sigma} \left(\int_{\R^2} |u|^4 \,dx\right)^{\sigma}.
%\end{align}
%While $\sigma>1$, we have that
%\begin{align} \label{v2}
%\int_{\R^2}  |u|^{2\sigma+2} \,dx \lesssim \left(\int_{\R^2} \left|\left(\nabla -\textnormal{i} x^{\bot}\right) u\right|^2 \,dx\right)^{\sigma-1} \int_{\R^2} |u|^4 \,dx.
%\end{align}
Let $\{u_n\} \subset \mathcal{S}(\rho)$ be a minimizing sequence to \eqref{minn} for $0<\rho<\rho_c$. From \eqref{cbdd}, we know that $\{u_n\}$ is bounded in $\mathcal{H}_1$. We now claim that there exists $\eps_0>0$ such that, for any $0<\eps<\eps_0$,
\begin{align} \label{nv}
\lim_{n \to \infty}\int_{\R^2} |u_n|^4 \,dx >0.
\end{align}
If not, by the assumption that $0<\sigma<1$ and H\"older's inequality, then we get that 
\begin{align*} %\label{v1}
\lim_{n \to \infty }\int_{\R^2} |u_n|^{2\sigma+2} \,dx \leq \lim_{n \to \infty }\left(\int_{\R^2} |u_n|^2 \,dx\right)^{1-\sigma} \left(\int_{\R^2} |u_n|^4 \,dx\right)^{\sigma}=0.
\end{align*}
%by taking into account \eqref{v1}, then we have that
As a consequence, there holds that
\begin{align} \label{v3}
E_{\eps}(u_n)=\frac{1}{2} \int_{\R^2}\left|\left(\nabla -\textnormal{i} x^{\bot}\right) u_n\right|^2 \,dx +o_n(1).
\end{align}
Invoking \eqref{minequ} and \eqref{v3}, we then derive that $m_{\eps}(\rho) \geq \rho$.
Define
$$
\widetilde{u}:=\sqrt{\frac{\rho}{\pi}} e^{-\frac {|x|^2}{2}} \in  \mathcal{S}(\rho).
$$
It is obvious that
\begin{align} \label{notv}
m_{\eps}(\rho) \leq E_{\eps}(\widetilde{u})= \rho+\frac{\eps}{\sigma+1} \int_{\R^2} |\widetilde{u}|^{2\sigma+2} \,dx -\frac{1}{2} \int_{\R^2} |\widetilde{u}|^4 \,dx.
\end{align}
Consequently, by \eqref{notv}, there exists $\eps_0>0$ such that $ m_{\eps}(\rho) <\rho$ for any $0<\eps<\eps_0$. We then reach a contradiction. This shows that \eqref{nv} holds true and vanishing does not occur.

Next, we are going to demonstrate that dichotomy does not occur. For this, we need to establish the corresponding strict subadditivity inequality.  Let $0<\widetilde{\rho}<\rho$ and $\{v_n\} \subset \mathcal{S}(\widetilde{\rho})$ be a minimizing sequence to \eqref{minn}. Define
$$
w_n:=\sqrt{\frac{\rho}{\widetilde{\rho}}} v_n \in \mathcal{S}(\rho).
$$
It is simple to calculate that
\begin{align} \label{add} \nonumber
E_{\eps}(w_n)&=\frac{\rho}{\widetilde{\rho}}\left(\frac{1}{2} \int_{\R^2}\left|\left(\nabla -\textnormal{i} x^{\bot}\right) v_n\right|^2 \,dx+\frac{\eps}{\sigma+1} \left(\frac{\rho}{\widetilde{\rho}}\right)^{\sigma} \int_{\R^2} |v_n|^{2\sigma+2} \,dx -\frac{\rho}{2\widetilde{\rho}}\int_{\R^2} |v_n|^4 \,dx\right) \\
&=\frac{\rho}{\widetilde{\rho}} \left(E_{\eps}(v_n) +\frac{\eps}{\sigma+1} \left(\left(\frac{\rho}{\widetilde{\rho}}\right)^{\sigma}-1\right)\int_{\R^2} |v_n|^{2\sigma+2} \,dx -\frac 12 \left(\frac{\rho}{\widetilde{\rho}}-1\right) \int_{\R^2} |v_n|^4 \,dx\right).
\end{align}
Let $0<\rho_0<\rho_c$ and $0<\rho < \rho_0$. Since $\lim_{n \to \infty} E_{\eps}(v_n)=m_{\eps}$ and $m_{\eps}(\widetilde{\rho})<\widetilde{\rho}$ for any $0<\eps<\eps_0$, by taking into account \eqref{cbdd}, then we get that
\begin{align} \label{minequ1}
\lim_{n \to \infty}\int_{\R^2}\left|\left(\nabla -\textnormal{i} x^{\bot}\right) v_n\right|^2 \,dx \leq \frac{2 \widetilde{\rho} \rho_c}{\rho_c-\widetilde{\rho}} < \frac{2 \rho_0 \rho_c}{\rho_c-\rho_0}.
\end{align}
Hence, by using \cite[Lemma 2.3]{D} and \eqref{minequ1}, we have that
\begin{align} \label{notd}
\int_{\R^2} |v_n|^{2\sigma+2} \,dx \leq C_{\sigma} \left(\int_{\R^2}\left|\left(\nabla -\textnormal{i} x^{\bot}\right) v_n\right|^2 \,dx\right)^{\sigma} \int_{\R^2} |v_n|^2 \,dx \leq C_{\sigma, \rho_0, \rho_c},
\end{align}
where $C_{\sigma, \rho_0, \rho_c}>0$ is a constant depending only on $\sigma$, $\rho_0$ and $\rho_c$. Since $0<\sigma<1$, by applying \eqref{notd} and taking $\eps_0>0$ smaller if necessary, we then get that, for any $0<\eps<\eps_0$,
$$
\lim_{n \to \infty}\left(\frac{\eps}{\sigma+1} \left(\left(\frac{\rho}{\widetilde{\rho}}\right)^{\sigma}-1\right)\int_{\R^2} |v_n|^{2\sigma+2} \,dx -\frac 12 \left(\frac{\rho}{\widetilde{\rho}}-1\right) \int_{\R^2} |v_n|^4 \,dx\right)<0,
$$
where we also exploiting the fact that vanishing does not occur, i.e.
$$
\lim_{n \to \infty}\int_{\R^2} |v_n|^4 \,dx>0.
$$
As a consequence, by \eqref{add}, there holds that, for any $0<\eps<\eps_0$,
$$
m_{\eps}(\rho) < \frac{\rho}{\widetilde{\rho}} m_{\eps}(\widetilde{\rho}).
$$
Hence, by applying \cite[Lemma II.1]{Li1}, we can conclude that
$$
m_{\eps}(\rho)<m_{\eps}(\widetilde{\rho}) + m_{\eps}(\rho-\widetilde{\rho}).
$$
Thanks to the well-known concentration compactness principle in \cite{Li1}, we then obtain the compactness of the minimizing sequence $\{u_n\}$ in $\mathcal{H}_1$ for any $0<\eps<\eps_0$. This in turn leads to the existence of minimizers to \eqref{minn}. 

If $\rho=\rho_c$, by utilizing \eqref{ubdd} and taking $\eps_0>0$ smaller if necessary, then we have that $m_{\eps}(\rho_c) \leq 0$ for any $0<\eps<\eps_0$. On the other hand, we find that $m_{\eps}(\rho_c) \geq 0$ by \eqref{cbdd}. Hence, we know that $m_{\eps}(\rho_c) = 0$ for any $0<\eps<\eps_0$. Moreover, by applying \eqref{cbdd}, we can conclude that there exists no minimizers to \eqref{minn} for $\rho=\rho_c$. While $\rho>\rho_c$, by employing \eqref{ubdd} again, then we get that $m_{\eps}(\rho)=-\infty$. This completes the proof.

%If $\sigma=1$ and $0<\eps<1$, by employing the concentration compactness principle, we can similarly show that there exist minimizers to \eqref{min} for any $0<\rho<\frac{\rho_c}{1-\eps}$. When $\rho=\frac{\rho_c}{1-\eps}$, by \eqref{mgn}, we find that $m_{\eps}(\rho) \geq 0$. On the other hand, by \eqref{massc}, we obtain that $m_{\eps}(\rho) \leq 0$. This clearly infers that $m_{\eps}(\rho) = 0$ and there exists no minimizers to \eqref{min}. While $\rho>\frac{\rho_c}{1-\eps}$, by \eqref{massc}, we conclude that $m_{\eps}(\rho)=-\infty$ and there exists no minimizers to \eqref{min}. 
%Let us now consider the case $\sigma=1$ and $\eps \geq 1$. Let $x=(x_1, x_2) \in \R^2$ and $z=x_1 + \textnormal{i}x_2 \in \mathbb{C}$. Define
%$$
%\mathcal{L}:= \left\{ u(z)=f(z) e^{-\frac{|z|^2}{2}} : f \,\, \mbox{is holomorphic}\right\} \cap L^2(\R^2).
%$$
\end{proof}

\section{Asymptotic Behaviors of Ground States} \label{S2}

The principal aim of this section is to investigate asymptotic behaviors of ground states to \eqref{equ}-\eqref{mass} and present the proofs of Theorems \ref{blimit1}-\ref{blimit5}.

\begin{proof}[Proof of Theorem \ref{blimit1}]
First, by invoking \cite[Theorem 1.1]{GLY}, we know that $m_0(\rho)$ defined by \eqref{min0} is achieved for any $0<\rho<\rho_c$. Let $v_{0, \rho} \in S(\rho)$ be a minimizer to \eqref{min0} for $0<\rho<\rho_c$. Since $E_0(u) \leq E_{\eps}(u)$ for any $u \in S(\rho)$, then $e_{0}(\rho) \leq e_{\eps}(\rho)$. Therefore, we conclude that
$$
e_{0}(\rho) \leq e_{\eps}(\rho) \leq E_{\eps}(v_{0, \rho})=e_{0}(\rho) +\frac{\eps}{\sigma+1} \int_{\R^2} |v_{0,\rho}|^{2\sigma+2} \,dx.
$$
It then follows that
\begin{align} \label{limit100}
\lim_{\eps \to 0^+}e_{\eps}(\rho) = e_{0}(\rho).
\end{align}
Taking into account Gagliardo-Nirenberg's inequality \eqref{gn} and \eqref{es1}, we have that
$$
e_{\eps}(\rho)=E_{\eps}(u_{\eps, \rho}) \geq \frac{1}{2} \left(1-\frac{\rho}{\rho_c}\right) \int_{\R^2}\left|\nabla |u_{\eps, \rho}|\right|^2 \,dx + \frac{1-\Omega^2}{2} \int_{\R^2}|x|^2 |u_{\eps, \rho}|^2 \,dx.
$$
Consequently, by \eqref{limit100}, we know that there exists $\eps_0>0$ such that $\{|u_{\eps, \rho}|\}$ is bounded in $\mathcal{H}^1$ for any $0<\eps<\eps_0$. Moreover, by \eqref{bdd11} and \eqref{limit100}, we then conclude that $\{u_{\eps, \rho}\}$ is bounded in $L^{2\sigma+2}(\R^2)$ for any $0<\eps<\eps_0$.
Observe that
$$
e_{\eps}(\rho)=E_{\eps}(u_{\eps, \rho})=E_{0}(u_{\eps, \rho}) +\frac{\eps}{\sigma+1} \int_{\R^2} |u_{\eps, \rho}|^{2\sigma+2} \,dx.
$$
Accordingly, by applying \eqref{limit100}, we then obtain that
\begin{align} \label{limit1}
\lim_{\eps \to 0^+}E_{0}(u_{\eps, \rho})=e_{0}(\rho).
\end{align}
It then follows from Gagliardo-Nirenberg's inequality \eqref{gn} that $\{u_{\eps, \rho}\}$ is bounded in $\mathcal{H}^1$. Reasoning as the proof of Theorem \ref{existence}, by exploiting the compactness result (see \cite[Lemma 3.1]{Z}) and weakly lower semi-continuity of $E_0$ on $\mathcal{H}^1$, we then derive that $\{u_{\eps, \rho}\}$ is compact in $\mathcal{H}^1$. Hence, there exist $u_{0, \rho} \in S(\rho)$ and a sequence $\{\eps_k\} \subset \R^+$ satisfying $\eps_k \to 0$ as $k \to \infty$ such that $u_{\eps_k, \rho} \to u_{0, \rho}$ in $\mathcal{H}^1$ as $k \to \infty$. Furthermore, by utilizing \eqref{limit1}, there holds that $E_{0}(u_{0, \rho})=e_0(\rho)$. This shows that $u_{0, \rho}$ is a minimizer to \eqref{min0}.

Next, we shall demonstrate that $u_{\eps_k, \rho} \to u_{0, \rho}$ in $L^{\infty}(\R^2)$ as $k \to \infty$ up to a subsequence. Since $u_{\eps, \rho} \in S(\rho)$ is a minimizer to \eqref{min}, then there exists $\omega_{\eps, \rho} \in \R$ such that
\begin{align} \label{equ11}
\frac 12 \left(-\Delta + |x|^2 \right) u_{\eps, \rho} + \textnormal{i} \, \Omega \big(x^{\bot} \cdot \nabla u_{\eps, \rho}\big) +\omega_{\eps, \rho} u_{\eps, \rho} + \eps |u_{\eps, \rho}|^{2\sigma}u_{\eps, \rho}=|u_{\eps, \rho}|^2 u_{\eps, \rho} \quad \mbox{in} \,\,\, \R^2,
\end{align}
where
\begin{align} \label{defom}
\begin{split}
\omega_{\eps, \rho}&=\int_{\R^2}|u_{\eps, \rho}|^4 \,dx-\frac 12 \int_{\R^2} |\nabla u_{\eps, \rho}|^2 + |x|^2 |u_{\eps, \rho}|^2 \,dx+\Omega \int_{\R^2} \overline{u}_{\eps, \rho} L_z u_{\eps, \rho} \,dx-\eps \int_{\R^2} |u_{\eps, \rho}|^{2\sigma+2} \,dx  \\
&=-E_{\eps}(u_{\eps, \rho}) + \frac 12 \int_{\R^2}|u_{\eps, \rho}|^4 \,dx-\frac{\eps \sigma}{1+\sigma}\int_{\R^2} |u_{\eps, \rho}|^{2\sigma+2} \,dx.
\end{split}
\end{align}
%Hence, by applying the fact that $u_{\eps_k, \rho} \to u_{0, \rho}$ in $\mathcal{H}^1$ as $k \to \infty$, we have that
%\begin{align*}
%\lim_{k \to \infty} \omega_{\eps_k, \rho}&=-E_{0}(u_{0, \rho}) + \frac 12 \int_{\R^2}|u_{0, \rho}|^4 \,dx \\
%&=-\frac 12 \int_{\R^2}\left|\left(\nabla -\textnormal{i} \Omega x^{\bot}\right) u_{0, \rho}\right|^2 \,dx -\frac{1-\Omega^2}{2}\int_{\R^2} |x|^2 |u_{0, \rho}|^2 \,dx + \int_{\R^2}|u_{0, \rho}|^4 \,dx.
%\end{align*}
Hereafter, $\Re z$ and $\Im z$ respectively denote the real part and imaginary part of a number $z  \in \mathbb{C}$. Define $U_{\eps, \rho}:=|u_{\eps, \rho}|^2$. Observe that
$$
\Delta U_{\eps, \rho}=2|\nabla u_{\eps, \rho}|^2 + 2 \Re \left(\Delta u_{\eps, \rho} \overline{u}_{\eps, \rho}\right).
$$
In view of \eqref{equ11}, we then obtain that
$$
-\frac 14 \Delta U_{\eps, \rho} + \frac{|x|^2}{2}  U_{\eps, \rho} +\frac 12 |\nabla u_{\eps, \rho}|^2 -\Omega \Im \left(\left(x^{\bot} \cdot \nabla u_{\eps, \rho}\right) \overline{u}_{\eps, \rho} \right) + \omega_{\eps, \rho} U_{\eps, \rho}+ \eps U_{\eps, \rho}^{\sigma+1}=U_{\eps, \rho}^2 \quad \mbox{in} \,\,\, \R^2.
$$
It follows from Young's inequality that
$$
\Omega \left|\Im \left(\left(x^{\bot} \cdot \nabla u_{\eps, \rho}\right) \overline{u}_{\eps, \rho} \right)\right| \leq  \frac 12 |\nabla u_{\eps, \rho}|^2 + \frac{\Omega^2|x|^2}{2} |u_{\eps, \rho}|^2.
$$
As a consequence, we get that
\begin{align} \label{equU}
-\frac 14\Delta  U_{\eps, \rho} +\left(\frac{(1-\Omega^2)|x|^2}{2}+\omega_{\eps, \rho}\right) U_{\eps, \rho} \leq U_{\eps, \rho}^2 \quad \mbox{in} \,\,\, \R^2.
\end{align}
Since $\{u_{\eps, \rho}\}$ is bounded in $\mathcal{H}^1$, by \eqref{defom}, then $\{\omega_{\eps, \rho}\}$ is bounded in $\R$. Therefore, we are able to derive that there exists $R>1$ such that
$$
\frac{(1-\Omega^2)|x|^2}{2}+\omega_{\eps, \rho} \geq \frac{1-\Omega^2}{4}, \quad  \forall \,\, x \in \R^2\backslash B(0, R).
$$
From \eqref{equU}, we then have that
\begin{align} \label{equdu}
-\Delta  U_{\eps, \rho} +(1-\Omega^2)U_{\eps, \rho} \leq 4U_{\eps, \rho}^2 \quad \mbox{in} \,\,\, \R^2\backslash B(0, R).
\end{align}
Invoking De Giorgi-Nash-Moser theory \cite[Theorem 4.1]{HL}, we then get that
\begin{align*} %\label{ud100}
\sup_{B(x, 1/2)} U_{\eps, \rho} \lesssim 
%\|U_{\eps, \rho}\|_{L^2(\R^2\backslash B(0, R))} + \|U_{\eps, \rho}\|_{L^4(\R^2\backslash B(0, R))}^2,
\left(\int_{\R^2\backslash B(0, R)} |U_{\eps, \rho}|^2 \,dx \right)^{\frac 12} +\left(\int_{\R^2\backslash B(0, R)} |U_{\eps, \rho}|^4 \,dx \right)^{\frac 12}, 
\quad \forall \,\, x \in \R^2\backslash B(0, 2R).
\end{align*}
Since $u_{\eps_k, \rho} \to u_{0, \rho}$ in $\mathcal{H}^1$ as $k \to \infty$, by selecting $R>0$ larger if necessary, then we are able to conclude that 
$$
U_{\eps_k, \rho}(x)  \leq \frac {1-\Omega^2}{8}\quad \forall \,\, x \in \R^2\backslash B(0, 2R).
$$ 
Accordingly, by \eqref{equdu}, we know that
$$
-\Delta  U_{\eps_k, \rho} +\frac {1-\Omega^2}{2} U_{\eps_k, \rho} \leq 0 \quad \mbox{in} \,\,\, \R^2\backslash B(0, 2R).
$$
At this point, applying comparison principle, we then have that $U_{\eps_k, \rho}$ decays exponentially at infinity, i.e. there exist $C>0$ and $\alpha>0$ such that
\begin{align} \label{expd1}
U_{\eps_k, \rho}(x) \leq C e^{-\alpha |x|}, \quad \forall \,\, x \in \R^2\backslash B(0, 2R). 
\end{align}
On the other hand, we rewrite \eqref{equ11} as
\begin{align} \label{reg}
-\Delta u_{\eps, \rho}=G_{\eps, \rho}(x) \quad \mbox{in} \,\,\, \R^2,
\end{align}
where
$$
G_{\eps, \rho}(x):=2|u_{\eps, \rho}|^2 u_{\eps, \rho}-|x|^2 u_{\eps, \rho} -2\textnormal{i} \, \Omega \left(x^{\bot} \cdot \nabla u_{\eps, \rho}\right) -2\omega_{\eps, \rho} u_{\eps, \rho} -2 \eps |u_{\eps, \rho}|^{2\sigma}u_{\eps, \rho}.
$$
We observe that $\{G_{\eps, \rho}\}$ is bounded in $L_{loc}^2(\R^2)$ by the fact that $\{u_{\eps, \rho}\}$ is bounded in $\mathcal{H}^1$. Hence, by utilizing the regularity result of solutions to \eqref{reg} (see \cite[Theroem 8.8]{GT}), we derive that
\begin{align} \label{linf}
\|u_{\eps, \rho}\|_{H^2(B(0, 2R))} \lesssim \|u_{\eps, \rho}\|_{H^1(B(0, 2R+1))} + \|G_{\eps, \rho}\|_{L^2(B(0, 2R+1))}  \lesssim 1.
\end{align}
Since  $u_{\eps_k, \rho} \to u_{0, \rho}$ in $\mathcal{H}^1$ as $k \to \infty$, then $u_{\eps_k, \rho}(x) \to u_{0, \rho}(x)$ as $k \to \infty$ for a.e. $x \in \R^2$. On the other hand, we note that $H^2(B(0, 2R))$ is compactly embedded into $L^{\infty}(B(0, 2R))$. Therefore, by invoking \eqref{linf}, we obtain that $u_{\eps_k, \rho} \to u_{0, \rho}$ in $L^{\infty}(B(0, 2R))$ as $k \to \infty$ up to a subsequence. Moreover, arguing as the proof of \eqref{expd1}, one can also verify that $u_{0, \rho}$ decays exponentially at infinity. Consequently, by utilizing \eqref{expd1}, we get that $u_{\eps_k, \rho} \to u_{0, \rho}$ in $L^{\infty}(\R^2)$ as $k \to \infty$. This completes the proof.
\end{proof}

In what follows, we are going to discuss asymptotic behavior of ground states to \eqref{equ}-\eqref{mass} for $\rho=\rho_c$ as $\eps \to 0^+$. To this end, we need to first establish the forthcoming energy estimates.

\begin{lem} \label{energyest1}
Let $0<\Omega<1$, $\sigma>0$ and $\rho=\rho_c$. Let $u_{\eps, \rho} \in S(\rho_c)$ be a minimizer to \eqref{min}. Then there hold that, for any $\eps>0$,
\begin{align} \label{e111}
e_{\eps}(\rho_c) \sim \eps^{\frac{1}{\sigma+1}}, \quad \int_{\R^2} |u_{\eps, \rho_c}|^{2\sigma+2} \,dx \sim \eps^{-\frac{\sigma}{\sigma+1}}.
\end{align} 
Moreover, there holds that, for any $\eps>0$ small enough,
\begin{align*} %\label{e113}
\quad 
\int_{\R^2} |\nabla u_{\eps, \rho_c}|^2 \,dx \sim \eps^{-\frac{1}{\sigma+1}}, \quad \int_{\R^2} |x|^2 |u_{\eps, \rho_c}|^2  \,dx \sim \eps^{\frac{1}{\sigma+1}}, \quad \int_{\R^2} |u_{\eps, \rho_c}|^4 \,dx  \sim \eps^{-\frac{1}{\sigma+1}}.
\end{align*} 
\end{lem}
\begin{proof}
%Define 
%$$
%w_{\tau}:=\frac{\tau}{\sqrt{2}} Q(\tau \cdot) \in S(\rho_c), \quad \tau>0.
%$$ 
Due to $\rho=\rho_c$, by using \eqref{ubdd}, we have that
\begin{align*}
E_{\eps}(u_{\tau})= \frac{1}{4\tau^2} \int_{\R^2} |x|^2 |Q|^2 \,dx +\frac{\eps \tau^{2\sigma}}{2^{\sigma+1}(\sigma+1)} \int_{\R^2} |Q|^{2\sigma+2}\,dx. 
\end{align*}
Selecting $\tau=\eps^{-\frac{1}{2\sigma+2}}$, we then get that
\begin{align} \label{less1}
\hspace{-1cm} 
e_{\eps}(\rho_c) \leq E_{\eps}(u_{\tau})=\left(\frac{1}{4} \int_{\R^2} |x|^2 |Q|^2 \,dx + \frac{1}{2^{\sigma+1}(\sigma+1)} \int_{\R^2} |Q|^{2\sigma+2}\,dx\right)\eps^{\frac{1}{\sigma+1}}:=C_1 \eps^{\frac{1}{\sigma+1}}.
\end{align}
On the other hand, by applying \eqref{bdd11}, we obtain that, for any $u \in S(\rho_c)$,
\begin{align*}
E_{\eps}(u) &\geq \frac{1-\Omega^2}{2} \int_{\R^N} |x|^2|u|^2 \,dx+\frac{\eps}{\sigma+1} \int_{\R^2} |u|^{2\sigma+2} \,dx  \\
&=\frac{1-\Omega^2}{2} \left(\gamma \rho_c-\int_{\R^N} \left(\gamma-|x|^2\right) |u|^2 \,dx\right)+\frac{\eps}{\sigma+1} \int_{\R^2} |u|^{2\sigma+2} \,dx \\
& \geq \frac{1-\Omega^2}{2} \left(\gamma \rho_c-\int_{\R^N} \left(\gamma-|x|^2\right)_+ |u|^2 \,dx \right)+\frac{\eps}{\sigma+1} \int_{\R^2} |u|^{2\sigma+2} \,dx,
\end{align*}
where $f_+(x):=\max \left\{f(x), 0\right\}$. It follows from Young's inequality that
$$
\int_{\R^N} \left(\gamma-|x|^2\right)_+ |u|^2 \,dx \leq \frac{\sigma \eps^{-\frac{1}{\sigma}}}{\sigma+1}\int_{\R^2}\left(\gamma-|x|^2\right)_+^{1+\frac{1}{\sigma}} \,dx + \frac{\eps}{\sigma+1} \int_{\R^2} |u|^{2\sigma+2} \,dx.
$$
Thus, we get that
\begin{align*}
E_{\eps}(u) &\geq \frac{1-\Omega^2}{2}\left(\gamma \rho_c-\frac{\sigma \eps^{-\frac{1}{\sigma}}}{\sigma+1}\int_{\R^2}\left(\gamma-|x|^2\right)_+^{1+\frac{1}{\sigma}} \,dx\right)+\frac{(1+\Omega^2)\eps}{2(\sigma+1)} \int_{\R^2} |u|^{2\sigma+2} \,dx\\
&>\frac{1-\Omega^2}{2}\left(\gamma \rho_c-\frac{\sigma \eps^{-\frac{1}{\sigma}}}{\sigma+1}\int_{B(0, \sqrt{\gamma})}\left(\gamma-|x|^2\right)^{1+\frac{1}{\sigma}} \,dx\right)\\
&=\frac{1-\Omega^2}{2}\left(\gamma \rho_c-\frac{\sigma^2 \eps^{-\frac{1}{\sigma}}\pi}{(\sigma+1)(2\sigma+1)}\gamma^{2+\frac{1}{\sigma}}\right),
\end{align*}
where we used the fact that
$$
\int_{B(0, \sqrt{\gamma})}\left(\gamma-|x|^2\right)^{1+\frac{1}{\sigma}} \,dx=\frac{\sigma \pi}{2\sigma+1} \gamma^{2+\frac{1}{\sigma}}.
$$
Taking 
$$
\gamma=\left(\frac{(\sigma+1)(2\sigma+1)\rho_c}{2\pi \sigma^2}\right)^{\frac{\sigma}{\sigma+1}}\eps^{\frac{1}{\sigma+1}},
$$ 
we then obtain that 
\begin{align} \label{more11} 
E_{\eps}(u) \geq \frac {1-\Omega^2}{4} \left(\frac{(\sigma+1)(2\sigma+1)}{2\pi \sigma^2}\right)^{\frac{\sigma}{\sigma+1}} \rho_c^{\frac{2\sigma+1}{\sigma+1}}\eps^{\frac{1}{\sigma+1}}.
\end{align}
This clearly shows that 
\begin{align} \label{more1}
e(\rho_c) \geq C_2\eps^{\frac{1}{\sigma+1}},
\end{align}
where
$$
C_2:= \frac {1-\Omega^2}{4} \left(\frac{(\sigma+1)(2\sigma+1)}{2\pi \sigma^2}\right)^{\frac{\sigma}{\sigma+1}} \rho_c^{\frac{2\sigma+1}{\sigma+1}}\eps^{\frac{1}{\sigma+1}}.
$$
%This together with \eqref{less1} leads to $e(\rho_c) \sim \eps^{\frac{1}{\sigma+1}}$.
Therefore, we derive that $e_{\eps}(\rho_c) \sim \eps^{\frac{1}{\sigma+1}}$ for any $\eps>0$. Next, by invoking \eqref{bdd11} and \eqref{less1}, we find that
\begin{align} \label{less2}
\eps^{\frac{1}{\sigma+1}} \gtrsim e_{\eps}(\rho_c)=E_{\eps}(u_{\eps, \rho_c})>\frac{\eps}{\sigma+1} \int_{\R^2} |u_{\eps, \rho_c}|^{2\sigma+2} \,dx.
\end{align}
It then follows that
\begin{align} \label{less13}
\int_{\R^2} |u_{\eps, \rho_c}|^{2\sigma+2} \,dx \lesssim \eps^{-\frac{\sigma}{\sigma+1}}.
\end{align}
Furthermore, it is simple to check that, for any $\theta>1$,
$$
e_{\theta \eps}(\rho_c) \leq E_{\theta \eps}(u_{\eps, \rho_c})= E_{\theta \eps}(u_{\eps, \rho_c})+\frac{\eps (\theta-1)}{\sigma+1}\int_{\R^2} |u_{\eps, \rho_c}|^{2\sigma+2} \,dx=e_{\eps}(\rho_c)+\frac{\eps (\theta-1)}{\sigma+1}\int_{\R^2} |u_{\eps, \rho_c}|^{2\sigma+2} \,dx.
$$
Consequently, by utilizing \eqref{less1} and \eqref{more1}, we are able to conclude that
$$
\int_{\R^2} |u_{\eps, \rho_c}|^{2\sigma+2} \,dx \geq \frac{(\sigma+1)(e_{\theta \eps}(\rho_c)-e_{\eps}(\rho_c))}{\eps (\theta-1)} \geq \frac{(\sigma+1) \left(C_2 \theta^{\frac{1}{\sigma+1}}-C_1\right)}{\theta-1} \eps^{-\frac{\sigma}{\sigma+1}}.
$$
At this point, choosing $\theta>1$ be large enough such that $C_2\theta^{\frac{1}{\sigma+1}}>C_1$, we then have that
\begin{align} \label{bddl}
\int_{\R^2} |u_{\eps, \rho_c}|^{2\sigma+2} \,dx \gtrsim \eps^{-\frac{\sigma}{\sigma+1}}.
\end{align}
Exploiting \eqref{bdd11} and \eqref{less1}, we know that
$$
\eps^{\frac{1}{\sigma+1}} \gtrsim e_{\eps}(\rho_c)=E_{\eps}(u_{\eps, \rho_c})>\frac{1-\Omega^2}{2} \int_{\R^2}|x|^2 |u_{\eps, \rho_c}|^2 \,dx.
$$
This then implies that
\begin{align} \label{less11}
\int_{\R^2} |x|^2 |u_{\eps, \rho_c}|^2  \,dx \lesssim \eps^{\frac{1}{\sigma+1}}.
\end{align}
Hence, we get the second estimate. 

In the sequel, we are going to establish the rest estimates. According to \cite[Lemma 4.1]{Z1}, we know that
\begin{align} \label{ineqz1}
\int_{\R^2} |u_{\eps, \rho_c}|^2 \,dx \leq \left(\int_{\R^2} |\nabla |u_{\eps, \rho_c}||^2 \,dx\right)^{\frac 12}\left(\int_{\R^2} |x|^2 |u_{\eps, \rho_c}|^2  \,dx\right)^{\frac 12}.
\end{align}
Therefore, by employing \eqref{less11}, we obtain that
\begin{align} \label{less12}
\int_{\R^2} |\nabla u_{\eps, \rho_c}|^2 \,dx \geq \int_{\R^2} |\nabla |u_{\eps, \rho_c}||^2 \,dx \gtrsim \eps^{-\frac{1}{\sigma+1}}.
\end{align}
Combining \eqref{es1} and \eqref{less1}, we get that
\begin{align} \label{less130}
\eps^{\frac{1}{\sigma+1}} \gtrsim e_{\eps}(\rho_c)=E_{\eps}(u_{\eps, \rho_c})>\frac{1}{2} \int_{\R^2}\left|\nabla |u_{\eps, \rho_c}|\right|^2 \,dx -\frac{1}{2} \int_{\R^2} |u_{\eps, \rho_c}|^4 \,dx.
\end{align}
This along with \eqref{less12} infers that, for any $\eps>0$ small enough,
\begin{align} \label{less16}
\int_{\R^2} |u_{\eps, \rho_c}|^4 \,dx \gtrsim \eps^{-\frac{1}{\sigma+1}}-\eps^{\frac{1}{\sigma+1}} \gtrsim \eps^{-\frac{1}{\sigma+1}}.
\end{align}
Let us now define
$$
\widetilde{u}_{\eps, \rho_c}:=\eps^{\frac{1}{2\sigma+2}} u_{\eps, \rho_c}(\eps^{\frac{1}{2\sigma+2}} \cdot) \in S(\rho_c).
$$ 
In view of Gagliardo-Nirenberg's inequality \eqref{gn}, \eqref{less13} and \eqref{less130}, we can compute that
\begin{align} \label{less14} \nonumber
0\leq \frac 12 \int_{\R^2} |\nabla |\widetilde{u}_{\eps, \rho_c}||^2 \,dx -\frac 12 \int_{\R^2} |\widetilde{u}_{\eps, \rho_c}|^4 \,dx
&=\eps^{\frac{1}{\sigma+1}} \left(\frac 12 \int_{\R^2} |\nabla |u_{\eps, \rho_c}||^2 \,dx -\frac 12 \int_{\R^2} |u_{\eps, \rho_c}|^4 \,dx\right) \\
&< \eps^{\frac{1}{\sigma+1}} E_{\eps}(u_{\eps, \rho_c})=\eps^{\frac{1}{\sigma+1}} e_{\eps}(\rho_c)=o_{\eps}(1)
\end{align}
and
\begin{align}\label{limit21}
\int_{\R^2} |\widetilde{u}_{\eps, \rho_c}|^{2\sigma+2} \,dx=\eps^{\frac{\sigma}{\sigma+1}}\int_{\R^2} |u_{\eps, \rho_c}|^{2\sigma+2} \,dx \lesssim 1,
\end{align}
where $f(\eps)=o_{\eps}(1)$ denotes that $f(\eps) \to 0$ as $\eps \to 0^+$. It follows from \eqref{less14} that
\begin{align} \label{limit20}
\lim_{\eps \to 0^+} \left(\int_{\R^2} |\nabla |\widetilde{u}_{\eps, \rho_c}||^2 \,dx -\int_{\R^2} |\widetilde{u}_{\eps, \rho_c}|^4 \,dx \right)=0.
\end{align}
We now claim that $\{\|\nabla |\widetilde{u}_{\eps, \rho_c}|\|_2\}$ is bounded in $\R$. If not, then there exists a sequence $\{\eps_k\} \subset \R^+$ satisfying $\eps_k \to 0$ such that $\|\nabla |\widetilde{u}_{\eps_k, \rho_c}|\|_2 \to +\infty$ as $k \to \infty$. Define $\tau_k:=\|\nabla |\widetilde{u}_{\eps_k, \rho_c}|\|_2$ and 
$$
\widehat{u}_{\eps_k, \rho}:=\tau_k^{-1} \widetilde{u}_{\eps_k, \rho_c}(\tau_k^{-1} \cdot) \in S(\rho_c).
$$ Immediately, we can calculate that $\|\nabla |\widehat{u}_{\eps_k, \rho}|\|_2=1$ and $\lim_{k \to \infty}\|\widehat{u}_{\eps_k, \rho}\|_{2\sigma+2}=0$ by \eqref{limit21}. Moreover, we can conclude that $\lim_{k \to \infty}\|\widehat{u}_{\eps_k, \rho}\|_4=1$ by \eqref{limit20}. This is absurd when $\sigma=1$. However, while $\sigma \neq 1$, by using \eqref{bdd1} and \eqref{bdd2}, we know that $\lim_{k \to \infty}\|\widehat{u}_{\eps_k, \rho}\|_4=0$. This is impossible. Thus, we have that $\{\|\nabla |\widetilde{u}_{\eps, \rho_c}|\|_2\}$ is bounded in $\R$, i.e.
\begin{align} \label{less18}
\int_{\R^2} |\nabla |u_{\eps, \rho_c}||^2 \,dx =\eps^{-\frac{1}{\sigma+1}} \int_{\R^2} |\nabla |\widetilde{u}_{\eps, \rho_c}||^2 \,dx \lesssim \eps^{-\frac{1}{\sigma+1}}.
\end{align}
It then follows from Gagliardo-Nirenberg's inequality \eqref{gn} that
\begin{align} \label{less15}
\int_{\R^2} |u_{\eps, \rho_c}|^4 \,dx \lesssim \eps^{-\frac{1}{\sigma+1}}.
\end{align}
Combining \eqref{less1}, \eqref{less13}, \eqref{less11} and \eqref{less15}, we then know that, for any $\eps>0$ small enough,
\begin{align} \label{less17} \nonumber
\int_{\R^2} |\nabla u_{\eps, \rho_c}|^2 \,dx & \leq 2E_{\eps}(u_{\eps, \rho_c}) + \int_{\R^2} |x|^2 |u_{\eps, \rho_c}|^2 \,dx + \frac{2 \eps}{\sigma +1} \int_{\R^2} |u_{\eps, \rho_c}|^{2\sigma+2} \,dx + \int_{\R^2} |u_{\eps, \rho_c}|^4 \,dx \\
&\lesssim \eps^{\frac{1}{\sigma+1}}+ \eps^{-\frac{1}{\sigma+1}} \lesssim \eps^{-\frac{1}{\sigma+1}}.
\end{align}
Finally, applying \eqref{ineqz1} and \eqref{less17}, we find that, for any $\eps>0$ small enough,
$$
\int_{\R^2} |x|^2 |u_{\eps, \rho_c}|^2  \,dx \gtrsim \eps^{\frac{1}{\sigma+1}}.
$$
This completes the proof.
\end{proof}

Replying on the energy estimates established in Lemma \ref{energyest1}, we are now going to present the proof of Theorem \ref{blimit2}.

\begin{proof} [Proof of Theorem \ref{blimit2}]
%Thanks to Giorgi-Nash-Moser theory \cite[Theorem 4.1]{HL}, we have that $u_{\eps, \rho_c} \in L^{\infty}(\R^2)$. It follows from the regularity of solutions (see \cite[Theorem 8.8]{GT}) that $u_{\eps, \rho_c} \in C^2(\R^2)$. 
Define
\begin{align} \label{defv1}
v_{\eps, \rho_c}(x):=\eps^{\frac{1}{2\sigma+2}} u_{\eps, \rho_c}\left(\eps^{\frac{1}{2\sigma+2}} x +x_{\eps, \rho_c}\right)e^{-\textnormal{i}\left(\Omega{\eps^{\frac{1}{2\sigma+2}}} \left(x \cdot x_{\eps, \rho_c}^{\bot}\right)-\theta_{\eps, \rho_c}\right)}:=\widetilde{v}_{\eps, \rho_c}(x)e^{\textnormal{i} \theta_{\eps, \rho_c}},
\end{align}
where $\theta_{\eps, \rho_c} \in [0, 2 \pi)$ is a proper constant such that
\begin{align} \label{phase}
\left\|v_{\eps, \rho_c}-\frac{Q}{\sqrt{2}}\right\|_2=\inf_{\theta \in [0, 2 \pi)} \left\|\widetilde{v}_{\eps, \rho_c}e^{\textnormal{i} \theta}-\frac{Q}{\sqrt{2}}\right\|_2:=\inf_{\theta \in [0, 2 \pi)} J_{\eps, \rho_c}(\theta).
\end{align}
Since $J_{\eps, \rho_c}$ is continuous on $[0, 2 \pi)$, then there exists a minimizer $\theta_{\eps, \rho_c} \in [0, 2 \pi)$ to the minimization problem defined by \eqref{phase}. For convenience, we shall write $v_{\eps, \rho_c}=R_{\eps, \rho_c}+\textnormal{i} I_{\eps, \rho_c}$, where $R_{\eps, \rho_c}$ and $I_{\eps, \rho_c}$ respectively denote the real part and imaginary part of $v_{\eps, \rho_c}$. Due to $J'_{\eps, \rho_c}(\theta_{\eps, \rho_c})=0$, we then know that
\begin{align} \label{phase0}
\int_{\R^2} Q I_{\eps, \rho_c} \,dx=0.
\end{align}
From \eqref{defv1}, we can write
$$
u_{\eps, \rho_c}(x)=\eps^{-\frac{1}{2\sigma+2}} v_{\eps, \rho_c}\left(\eps^{-\frac{1}{2\sigma+2}} \left(x- x_{\eps, \rho_c}\right)\right)e^{\textnormal{i}\left({\Omega} x \cdot x_{\eps, \rho_c}^{\bot}-\theta_{\eps, \rho_c}\right)}.
$$
It is not difficult to calculate that
\begin{align}\label{del} \nonumber
\Delta u_{\eps, \rho_c}(x)=&\Bigg(\eps^{-\frac{3}{2\sigma+2}} \Delta v_{\eps, \rho_c}\left(\eps^{-\frac{1}{2\sigma+2}} \left(x- x_{\eps, \rho_c}\right)\right) + 2\textnormal{i} \, \Omega \eps^{-\frac{1}{\sigma+1}} \left(x_{\eps, \rho_c}^{\bot} \cdot \nabla v_{\eps, \rho_c}\left(\eps^{-\frac{1}{2\sigma+2}} \left(x- x_{\eps, \rho_c}\right)\right) \right)   \\
& \quad -\Omega^2\eps^{-\frac{1}{2\sigma+2}} {|x_{\eps, \rho_c}|^2 } v_{\eps, \rho_c}\left(\eps^{-\frac{1}{2\sigma+2}} \left(x- x_{\eps, \rho_c}\right)\right)\Bigg)e^{\textnormal{i}\left({\Omega} x \cdot x_{\eps, \rho_c}^{\bot}-\theta_{\eps, \rho_c}\right)}
\end{align}
and
\begin{align} \label{rotation}
\begin{split}
\textnormal{i} \, \Omega \left(x^{\bot} \cdot \nabla u_{\eps, \rho_c}\right)
=&\Bigg(\textnormal{i} \, \Omega \eps^{-\frac{1}{\sigma+1}} \left(x^{\bot} \cdot \nabla v_{\eps, \rho_c}\left(\eps^{-\frac{1}{2\sigma+2}} \left(x- x_{\eps, \rho_c}\right)\right) \right) \\
& \quad -{\Omega^2} \eps^{-\frac{1}{2\sigma+2}}\left(x \cdot x_{\eps, \rho_c}\right)v_{\eps, \rho_c}\left(\eps^{-\frac{1}{2\sigma+2}} \left(x- x_{\eps, \rho_c}\right)\right) \Bigg)e^{\textnormal{i}\left({\Omega} x \cdot x_{\eps, \rho_c}^{\bot}-\theta_{\eps, \rho_c}\right)}.
\end{split}
\end{align}
Noticing that $u_{\eps, \rho_c} \in S(\rho_c)$ is a minimizer to \eqref{min}, we then know that there exists $\omega_{\eps, \rho_c} \in \R$ such that it fulfills the equation
\begin{align*}
\frac 12 \left(-\Delta + |x|^2 \right) u_{\eps, \rho_c} + \textnormal{i} \, \Omega \big(x^{\bot} \cdot \nabla u_{\eps, \rho_c}\big) +\omega_{\eps, \rho_c} u_{\eps, \rho_c} + \eps |u_{\eps, \rho_c}|^{2\sigma}u_{\eps, \rho_c}=|u_{\eps, \rho_c}|^2 u_{\eps, \rho_c} \quad \mbox{in} \,\,\, \R^2,
\end{align*}
where
\begin{align*} %\label{defom11} 
\omega_{\eps, \rho_c}&=\int_{\R^2}|u_{\eps, \rho_c}|^4 \,dx-\frac 12 \int_{\R^2} |\nabla u_{\eps, \rho_c}|^2 + |x|^2 |u_{\eps, \rho_c}|^2 \,dx+\Omega \int_{\R^2} \overline{u}_{\eps, \rho_c} L_z u_{\eps, \rho_c} \,dx-\eps \int_{\R^2} |u_{\eps, \rho_c}|^{2\sigma+2} \,dx  \\
&=-E_{\eps}(u_{\eps, \rho_c}) + \frac 12 \int_{\R^2}|u_{\eps, \rho_c}|^4 \,dx-\frac{\eps \sigma}{1+\sigma}\int_{\R^2} |u_{\eps, \rho_c}|^{2\sigma+2} \,dx.
\end{align*}
Therefore, by applying \eqref{del} and \eqref{rotation}, we conclude that $v_{\eps, \rho_c} \in S(\rho_c)$ solves the equation
\begin{align}  \label{equvv}
\hspace{-0.5cm}
-\frac 12 \Delta v_{\eps, \rho_c}+\textnormal{i}\, \Omega \eps^{\frac{1}{\sigma+1}} \left(x^{\bot} \cdot \nabla v_{\eps, \rho_c} \right) 
& + \frac{\eps^{\frac{1}{\sigma+1}}}{2}\left(\left(1-\Omega^2\right)\big|\eps^{\frac{1}{2\sigma+2}} x+ x_{\eps, \rho_c}\big|^2+\Omega^2 \eps^{\frac{1}{\sigma+1}} |x|^2\right) v_{\eps, \rho_c} 
%\eps^{\frac{1}{\sigma+1}}\left(\frac {1}{2} |\eps^{\frac{1}{2\sigma+2}} x+ x_{\eps, \rho_c}|^2-\frac{\Omega^2}{2}  |x_{\eps, \rho_c}|^2-\eps^{\frac{1}{2\sigma+2}}\Omega^2 \left(x, x_{\eps, \rho_c}\right)\right) v 
\\  \nonumber
&+\eps^{\frac{1}{\sigma+1}} \omega_{\eps, \rho_c} v_{\eps, \rho_c}+\eps^{\frac{2}{\sigma+1}} |v_{\eps, \rho_c}|^{2\sigma} v_{\eps, \rho_c}=|v_{\eps, \rho_c}|^2v_{\eps, \rho_c} \quad \mbox{in} \,\,\, \R^2. \,\,\,
\end{align}
Moreover, by using \eqref{less1}, \eqref{less13} and \eqref{less16}, we get that
\begin{align} \label{defw0} \nonumber
\omega_{0, \rho_c} :=\liminf_{\eps \to 0^+}\eps^{\frac{1}{\sigma+1}} \omega_{\eps, \rho_c}
&= \liminf_{\eps \to 0^+}\eps^{\frac{1}{\sigma+1}} \left(-E_{\eps}(u_{\eps, \rho_c}) + \frac 12 \int_{\R^2}|u_{\eps, \rho_c}|^4 \,dx-\frac{\eps \sigma}{\sigma+1}\int_{\R^2} |u_{\eps, \rho_c}|^{2\sigma+2} \,dx\right) \\
& = \frac 12 \liminf_{\eps \to 0^+}\eps^{\frac{1}{\sigma+1}} \int_{\R^2}|u_{\eps, \rho_c}|^4 \,dx>0.
%&=\lim_{\eps \to 0^+}\frac {\eps^{\frac{1}{\sigma+1}}}{2} \int_{\R^2}|u_{\eps, \rho_c}|^4 \,dx:=\omega_{0, \rho_c}>0.
\end{align}
Define $V_{\eps, \rho_c}:=|v_{\eps, \rho_c}|^2$. We compute that
$$
\Delta V_{\eps, \rho_c}=2|\nabla v_{\eps, \rho_c}|^2 + 2 \Re \left(\Delta v_{\eps, \rho_c} \overline{v}_{\eps, \rho_c}\right).
$$
Therefore, by invoking \eqref{equvv}, we obtain that
\begin{align} \label{equVV}
\begin{split}
&-\frac 14 \Delta V_{\eps, \rho_c} + \frac 12 |\nabla v_{\eps, \rho_c}|^2-\Omega \eps^{\frac{1}{\sigma+1}} \Im \left(\left(x^{\bot} \cdot \nabla v_{\eps, \rho_c}\right) \overline{v}_{\eps, \rho_c} \right) \\ 
& \quad +\frac{\eps^{\frac{1}{\sigma+1}}}{2}\left(\left(1-\Omega^2\right)\big|\eps^{\frac{1}{2\sigma+2}} x+ x_{\eps, \rho_c}\big|^2+\Omega^2 \eps^{\frac{1}{\sigma+1}} |x|^2\right) V_{\eps, \rho_c} \\
& \quad +\eps^{\frac{1}{\sigma+1}} \omega_{\eps, \rho_c} V_{\eps, \rho_c}+\eps^{\frac{2}{\sigma+1}} V_{\eps, \rho_c}^{\sigma+1}=V_{\eps, \rho_c}^2 \quad \mbox{in} \,\,\, \R^2.
\end{split}
\end{align}
Observe that
$$
\Omega \eps^{\frac{1}{\sigma+1}} \left|\Im \left(\left(x^{\bot} \cdot \nabla v_{\eps, \rho_c}\right) \overline{v}_{\eps, \rho_c} \right) \right| \leq \frac 12 |\nabla v_{\eps, \rho_c}|^2+\frac{\Omega^2\eps^{\frac{2}{\sigma+1}}}{2} |x|^2 V_{\eps, \rho_c}.
$$
It then follows from \eqref{equVV} that
\begin{align} \label{equV}
-\frac 14 \Delta V_{\eps, \rho_c}+\eps^{\frac{1}{\sigma+1}} \omega_{\eps, \rho_c} V_{\eps, \rho_c} \leq V_{\eps, \rho_c}^2 \quad \mbox{in} \,\,\, \R^2.
\end{align}
Since $V_{\eps, \rho_c}(0)=\max_{x \in \R^2} V_{\eps, \rho_c}(x)$, then $-\Delta V_{\eps, \rho_c}(0) \geq 0$. As a consequence, by utilizing \eqref{equV}, we have that $V_{\eps, \rho_c}(0) \geq \eps^{\frac{1}{\sigma+1}} {\omega_{\eps, \rho_c}}$. Thanks to \eqref{defw0}, we then get that $V_{\eps, \rho_c}(0) > \frac{\omega_{0, \rho_c}}{2}$ for any $\eps>0$ small enough. Hence, by taking into account De Giorgi-Nash-Moser theory \cite[Theorem 4.1]{HL}, we find that, for any $\eps>0$ small enough,
\begin{align} \label{loc1}
\left(\int_{B(0, 1)}V_{\eps, \rho_c}^2 \,dx\right)^{\frac 12}+\left(\int_{B(0, 1)}V_{\eps, \rho_c}^4 \,dx\right)^{\frac 12} \gtrsim \max_{x \in B(0, \frac 12)} V_{\eps, \rho_c}(x)= V_{\eps, \rho_c}(0) \geq \frac{\omega_{0, \rho_c}}{2}.
\end{align}
On the other hand, by adopting \eqref{less18}, \eqref{less17}, \eqref{defv1} and the following Gagliardo-Nirenberg's inequality
$$
\int_{\R^2}|v_{\eps, \rho_c}|^8 \,dx \leq \left(\int_{\R^2}|\nabla v_{\eps, \rho_c}|^2 \,dx\right)^{3}\int_{\R^2}|v_{\eps, \rho_c}|^2 \,dx,
$$
we get that
\begin{align} \label{loc2}
\begin{split}
V_{\eps, \rho_c}(0)=\max_{x \in B(0, \frac 12)} V_{\eps, \rho_c}(x) &\lesssim \left(\int_{B(0, 1)}V_{\eps, \rho_c}^2 \,dx\right)^{\frac 12}+\left(\int_{B(0, 1)}V_{\eps, \rho_c}^4 \,dx\right)^{\frac 12} \\
& \leq \left(\int_{\R^2}|v_{\eps, \rho_c}|^4 \,dx\right)^{\frac 12}+\left(\int_{\R^2}|v_{\eps, \rho_c}|^8 \,dx\right)^{\frac 12} \lesssim 1.
\end{split}
\end{align}
Combining \eqref{loc1} and \eqref{loc2}, we then obtain that 
\begin{align} \label{loc3}
\int_{B(0, 1)} |v_{\eps, \rho_c}|^2 \,dx \geq \frac{1}{V_{\eps, \rho_c}(0)}\int_{B(0, 1)} V_{\eps, \rho_c}^2 \,dx +\frac{1}{V^3_{\eps, \rho_c}(0)}\int_{B(0, 1)} V_{\eps, \rho_c}^4 \,dx \gtrsim 1.
\end{align}

We now claim that $x_{\eps, \rho_c} \to 0$ in $\R^2$ as $\eps \to 0^+$. If not, then we may assume that there exists a sequence $\{\eps_k\} \subset \R^+$ satisfying $\eps_k \to 0$ as $k \to \infty$ such that $\lim_{k \to \infty} |x_{\eps_k, \rho_c}|>0$. Thus, by using Fatou's lemma and \eqref{loc3}, we conclude that
$$
\liminf_{k \to \infty} \int_{\R^2} \big|\eps_k^{\frac{1}{2\sigma+2}} x+ x_{\eps_k, \rho_c}\big|^2 \left|v_{\eps_k, \rho_c}\right|^2 \,dx \geq \int_{B(0, 1)} \liminf_{k \to \infty} \big|\eps_k^{\frac{1}{2\sigma+2}} x+ x_{\eps_k, \rho_c}\big|^2 \left|v_{\eps_k, \rho_c}\right|^2 \,dx >0.
$$
However, by applying \eqref{less11}, we find that
$$
\lim_{k \to \infty} \int_{\R^2} \big|\eps_k^{\frac{1}{2\sigma+2}} x+ x_{\eps_k, \rho_c}\big|^2 \left|v_{\eps_k, \rho_c}\right|^2 \,dx =\lim_{k \to \infty} \int_{\R^2} \left|x\right|^2 \left|u_{\eps_k, \rho_c}\right|^2 \,dx=0.
$$
We then reach a contradiction. This in turn implies that $x_{\eps, \rho_c} \to 0$ in $\R^2$ as $\eps \to 0^+$. It then follows from \eqref{less11}, \eqref{less18} and \eqref{defv1} that $\{|v_{\eps, \rho_c}|\} \subset S(\rho_c)$ is bounded in $\mathcal{H}^1$. Hence, by the compactness result (see \cite[Lemma 3.1]{Z}), there exist a sequence $\{\eps_k\} \subset \R^+$ satisfying $\eps_k \to 0$ as $k \to \infty$ and $v_{0, \rho_c} \in S(\rho_c)$ such that $|v_{\eps_k, \rho_c}| \wto v_{0, \rho_c}$ in $\mathcal{H}^1$ 
%and $v_{\eps, \rho_c} \to v_{0, \rho_c}$ in $L^2(\R^2)$ 
as $k \to \infty$. Moreover, taking into account \eqref{es1} and \eqref{defv1}, we know that
\begin{align*}
e_{\eps_k}(\rho_c)=E_{\eps}(u_{\eps_k, \rho_c}) & \geq \frac{\eps_k^{-\frac{1}{\sigma+1}}}{2} \left(\int_{\R^2}\left|\nabla |v_{\eps_k, \rho_c}|\right|^2 \,dx-\int_{\R^2} |v_{\eps_k, \rho_c}|^4 \,dx\right) \\
& \quad +\frac{1-\Omega^2}{2} \int_{\R^2}|x|^2 |u_{\eps_k, \rho_c}|^2 \,dx+\frac{\eps_k}{\sigma+1} \int_{\R^2} |u_{\eps_k, \rho_c}|^{2\sigma+2} \,dx \\
& > \frac{\eps_k^{-\frac{1}{\sigma+1}}}{2} \left(\int_{\R^2}\left|\nabla |v_{\eps_k, \rho_c}|\right|^2 \,dx-\int_{\R^2} |v_{\eps_k, \rho_c}|^4 \,dx\right).
\end{align*}
As a result, invoking \eqref{less1}, we have that
\begin{align} \label{lb1}
\lim_{k \to \infty} \left(\int_{\R^2}\left|\nabla |v_{\eps_k, \rho_c}|\right|^2 \,dx-\int_{\R^2} |v_{\eps_k, \rho_c}|^4 \,dx\right)=0.
\end{align}
%which readily means that $\{v_{\eps, \rho_c}\}$ is compact in $H^1(\R^2)$. 
Thereby, according to Br\'ezis-Lieb's lemma (see \cite[Lemma 1.32]{Wi}), Gagliardo-Nirenberg's inequality \eqref{gn} and \eqref{lb1}, we know that
\begin{align} \label{bl}
\begin{split}
0&=\int_{\R^2}\left|\nabla |v_{0, \rho_c}|\right|^2 \,dx-\int_{\R^2} |v_{0, \rho_c}|^4 \,dx \\
& \quad +\lim_{k \to \infty} \left( \int_{\R^2}\left|\nabla |v_{\eps_k, \rho_c}|-\nabla |v_{0, \rho_c}|\right|^2 \,dx-\int_{\R^2} ||v_{\eps_k, \rho_c}|-v_{0, \rho_c}|^4 \,dx\right) \\
& \geq \int_{\R^2}\left|\nabla |v_{0, \rho_c}|\right|^2 \,dx-\int_{\R^2} |v_{0, \rho_c}|^4 \,dx\\
& \quad +\lim_{k \to \infty}\left(\rho_c\left(\int_{\R^2} ||v_{\eps_k, \rho_c}|-|v_{0, \rho_c}||^2\,dx\right)^{-1}-1\right)\int_{\R^2} ||v_{\eps_k, \rho_c}|-v_{0, \rho_c}|^4 \,dx.
\end{split}
\end{align}
Furthermore, we note that
\begin{align*}
\lim_{k \to \infty}\int_{\R^2} ||v_{\eps_k, \rho_c}|-|v_{0, \rho_c}||^2\,dx& \leq \lim_{k \to \infty} \left(\int_{\R^2} ||v_{\eps_k, \rho_c}|-|v_{0, \rho_c}||^2\,dx + \int_{\R^2} |v_{0, \rho_c}|^2\,dx\right)\\
&=\lim_{k \to \infty} \int_{\R^2} |v_{\eps_k, \rho_c}|^2\,dx=\rho_c.
\end{align*}
Consequently, by applying \eqref{bl}, we conclude that
\begin{align} \label{q}
\int_{\R^2}\left|\nabla |v_{0, \rho_c}|\right|^2 \,dx=\int_{\R^2} |v_{0, \rho_c}|^4 \,dx=\frac{2\|v_{0, \rho_c}\|_2^2} {\|Q\|_2^2}\int_{\R^2}\left|\nabla |v_{0, \rho_c}|\right|^2 \,dx.
\end{align}
It then follows from \eqref{lb1} and the profile decomposition theory in \cite{HK} that $\{|v_{\eps_k, \rho_c}|\} \subset S(\rho_c)$ is compact in $H^1(\R^2)$.
%$$
%\rho_c=\inf_{u \in H^1(\R^2)\backslash \{0\}} \frac{\int_{\R^2} |\nabla |u||^2 \,dx \int_{\R^2} |u|^2 \,dx}{\int_{\R^2}|u|^4 \,dx}.
%$$
At this point, utilizing \eqref{q}, we then know that there exists $x_0 \in \R^2$ such that $|v_{\eps_k, \rho_c}| \to \frac{1}{\sqrt{2}}Q(\cdot +x_0)$ in $H^1(\R^2)$ as $k \to \infty$ up to a subsequence. Thanks to $|v_{\eps_k, \rho_c}|(0)=\max_{x\in \R^2} |v_{\eps_k, \rho_c}|(x)$, we then get that $x_0=0$. This in turn implies that $|v_{\eps_k, \rho_c}| \to \frac{Q}{\sqrt{2}}$ in $H^1(\R^2)$ as $k \to \infty$. Hence, there exists $\theta \in [0, 2 \pi)$ such that $v_{\eps_k, \rho_c} \to \frac{Q}{\sqrt{2}} e^{\textnormal{i}\theta}$ in $H^1(\R^2)$ as $k \to \infty$ up to a subsequence. It then follows from \eqref{phase0} that
$$
0=\lim_{k \to \infty} \int_{\R^2} I_{\eps_k, \rho_c} Q \,dx=\frac {\sin \theta}{\sqrt{2}} \int_{\R^2} |Q|^2 \,dx.
$$
This clearly infers that $\theta=0$ or $\theta=\pi$. If $\theta=\pi$, then $v_{\eps_k, \rho_c} \to -\frac{Q}{\sqrt{2}}$ in $H^1(\R^2)$ as $k \to \infty$. Selecting $\theta_k \in [0, 2\pi)$ such that $|\theta_k-\theta_{\eps_k, \rho_c}|=\pi$, we then have that
\begin{align*}
\sqrt{2} \|Q\|_2=\lim_{k \to \infty}\left\|v_{\eps_k, \rho_c}-\frac{Q}{\sqrt{2}}\right\|_2 
&\leq \lim_{k \to \infty}\left\|\widetilde{v}_{\eps_k, \rho_c} e^{\textnormal{i} \theta_{\eps_k, \rho_c}} e^{\textnormal{i} \left(\theta_k-\theta_{\eps_k, \rho_c}\right)}-\frac{Q}{\sqrt{2}}\right\|_2\\
&=\lim_{k \to \infty}\left\|-v_{\eps_k, \rho_c}-\frac{Q}{\sqrt{2}}\right\|_2=0.
\end{align*}
This is impossible. Thus, we obtain that $\theta=0$. As a consequence, we derive that $v_{\eps_k, \rho_c} \to \frac{Q}{\sqrt{2}}$ in $H^1(\R^2)$ as $k \to \infty$.

Next, we shall prove that $v_{\eps_k, \rho_c} \to \frac{Q}{\sqrt{2}}$ in $\mathcal{H}^1 \cap L^{\infty}(\R^2)$ as $k \to \infty$ up to a subsequence. For this, we rewrite \eqref{equvv} satisfied by $v_{\eps, \rho_c}$ as
\begin{align} \label{equUU}
-\Delta v_{\eps, \rho_c}=F_{\eps, \rho_c}(x),
\end{align}
where
\begin{align*}
F_{\eps, \rho_c}(x)&:=2|v_{\eps, \rho}|^2 v_{\eps, \rho_c}-2\textnormal{i} \, \Omega \eps^{\frac{1}{\sigma+1}}\left(x^{\bot} \cdot \nabla v_{\eps, \rho_c}\right) -2\omega_{\eps, \rho_c}  \eps^{\frac{1}{\sigma+1}} u_{\eps, \rho_c} -2 \eps^{\frac{2}{\sigma+1}} |v_{\eps, \rho_c}|^{2\sigma}v_{\eps, \rho_c} \\
& \quad -\eps^{\frac{1}{\sigma+1}}\left(\left(1-\Omega^2\right)\left|\eps^{\frac{1}{2\sigma+2}} x+ x_{\eps, \rho_c}\right|^2+\Omega^2 \eps^{\frac{1}{\sigma+1}} |x|^2\right) v_{\eps, \rho_c}.
\end{align*}
Since $\{v_{\eps, \rho_c}\}$ is bounded in $\mathcal{H}^1$, then $\{F_{\eps, \rho_c}\}$ is bounded in $L^2_{loc}(\R^2)$. Hence, taking advantage of the regularity result of solutions to \eqref{equUU} (see \cite[Theorem 8.8]{GT}), we find that, for any $R>0$,
\begin{align} \label{reg}
\|v_{\eps, \rho_c}\|_{H^2(B(0, R))} \lesssim \|v_{\eps, \rho_c}\|_{H^1(B(0, R+1))} + \|F_{\eps, \rho_c}\|_{L^2(B(0, R+1))} \lesssim 1.
\end{align}
Noting that $H^2(B(0, R))$ is compactly embedded into $L^{\infty}(B(0, R))$, then we obtain that $v_{\eps_k, \rho_c} \to \frac{Q}{\sqrt{2}}$ in $L^{\infty}(B(0, R))$ as $k \to \infty$ up to a subsequence. Moreover, according to \eqref{equV} and De Giorgi-Nash-Moser theory \cite[Lemma 4.1]{HL} jointly with comparison principle, we can derive that $V_{\eps_k, \rho_c}$ decays exponentially at infinity, i.e. there exist $C>0$ and $\beta>0$ such that
$$
V_{\eps_k, \rho_c}(x) \leq C e^{-\beta |x|}, \quad \forall \,\, x \in \R^2\backslash B(0, R).
$$
Since $Q \in H^1(\R^2)$ decays exponentially at infinity, we then obtain that $v_{\eps_k, \rho_c} \to \frac{1}{\sqrt{2}} Q$ in $L^{\infty}(\R^2)$ as $k \to \infty$. As a consequence, by dominated convergence theorem, we know that
$$
\lim_{k \to \infty}\int_{\R^2} |x|^2 |v_{\eps_k, \rho_c}|^2 \,dx=\int_{\R^2} |x|^2 |Q|^2 \,dx.
$$
Therefore, we know that $v_{\eps_k, \rho_c} \to \frac{Q}{\sqrt{2}}$ in $\mathcal{H}^1$ as $k \to \infty$. 

Finally, we are ready to demonstrate that $x_{\eps_k, \rho_c} \in \R^2$ is the unique maximum point of $|u_{\eps_k, \rho_c}|$. It follows from \eqref{reg} that $|\nabla v_{\eps, \rho}|$ is bounded in $L^p_{loc}(\R^2)$ for any $p \geq 2$. By $L^p$ estimates of solutions to \eqref{equUU} (see \cite[Theorem 9.11]{GT}), we then get $\{v_{\eps_k, \rho_c}\}$ is bounded in $W^{2, p}_{loc}(\R^2)$. Thus, by Sobolev's embedding theorem, we have that $\{v_{\eps_k, \rho_c}\}$ is bounded in $C^{1, \gamma}_{loc}(\R^2)$ for any $0<\gamma<1$. Further, by Schauder's estimate \cite[Theorem 6.2]{GT}, we get that $\{v_{\eps_k, \rho_c}\}$ is bounded in $C^{2, \gamma}_{loc}(\R^2)$. Thus, we conclude that $|v_{\eps_k, \rho_c}| \to \frac{Q}{\sqrt{2}}$ in $C_{loc}^2(\R^2)$ as $k \to \infty$. Since $Q$ has a unique maximum point at the origin, then we have that $|v_{\eps_k, \rho_c}|$ has a unique maximum point. It then infers that $x_{\eps_k, \rho_c} \in \R^2$ is the unique maximum point of $|u_{\eps_k, \rho_c}|$. 
This completes the proof.
\end{proof}

Next, we shall investigate asymptotic behavior of ground states to \eqref{equ}-\eqref{mass} for $\sigma>1$ and $\rho>\rho_c$. To begin with, we need to obtain the following energy estimates.

\begin{lem} \label{energyest2}
Let $0<\Omega<1$, $\sigma>1$ and $\rho>\rho_c$. Let $u_{\eps, \rho} \in S(\rho)$ be a minimizer to \eqref{min}. Then there hold that, for any $\eps>0$ small enough,
\begin{align*}
e_{\eps}(\rho) \sim - \eps^{-\frac{1}{\sigma-1}}, \quad \int_{\R^2} |\nabla u_{\eps, \rho}|^2 \,dx \sim \eps^{-\frac{1}{\sigma-1}}, \quad \int_{\R^2} |u_{\eps, \rho}|^{4} \,dx \sim  \eps^{-\frac{1}{\sigma-1}},
\end{align*}
$$
\int_{\R^2}|x|^2 |u_{\eps, \rho}|^2 \,dx \sim  \eps^{-\frac{1}{\sigma-1}}, \quad \int_{\R^2} |u_{\eps, \rho}|^{2\sigma+2} \,dx \lesssim  \eps^{-\frac{\sigma}{\sigma-1}}.
$$
\end{lem}
\begin{proof}
%Define
%\begin{align} \label{defut}
%w_{\tau}:=\sqrt{\frac{\rho}{2\rho_c}}\tau Q(\tau \cdot) \in S(\rho), \quad \tau>0.
%\end{align}
%It follows from \eqref{ubdd} that
%\begin{align} \label{eut}
%\begin{split}
%E_{\eps}(u_{\tau})&=\frac{\rho \tau^2}{4\rho_c} \left(1-\frac{\rho}{\rho_c} \right) \int_{\R^2} |\nabla Q|^2 \,dx+\frac{\rho}{4 \rho_c\tau^2} \int_{\R^2} |x|^2|Q|^2 \,dx \\
%& \quad + \frac{\eps \tau^{2\sigma}}{\sigma+1}\left(\frac{\rho}{2\rho_c}\right)^{\sigma+1} \int_{\R^2} |Q|^{2\sigma+2} \,dx.
%\end{split}
%\end{align}
By applying \eqref{ubdd} and taking $\tau=\eta \eps^{-\frac{1}{2\sigma-2}}$ and $\eta>0$ small enough such that 
$$
\frac 12 \left(\frac{\rho}{\rho_c}-1\right) \int_{\R^2} |\nabla Q|^2 \,dx>\frac{\eta^{2\sigma-2}}{\sigma+1}\left(\frac{\rho}{2\rho_c}\right)^{\sigma} \int_{\R^2} |Q|^{2\sigma+2} \,dx,
$$
we then have that
\begin{align*}
E_{\eps}(u_{\tau})&=-\frac{\rho \eta^2 \eps^{-\frac{1}{\sigma-1}}}{2\rho_c} \left(\frac 12 \left(\frac{\rho}{\rho_c}-1\right) \int_{\R^2} |\nabla Q|^2 \,dx-\frac{\eta^{2\sigma-2}}{\sigma+1}\left(\frac{\rho}{2\rho_c}\right)^{\sigma} \int_{\R^2} |Q|^{2\sigma+2} \,dx\right)\\
& \quad +\frac{\rho \eps^{\frac{1}{\sigma-1}}}{4 \rho_c\eta^2} \int_{\R^2} |x|^2|Q|^2 \,dx.
\end{align*}
Thereby, we get that $e_{\eps}(\rho) \lesssim - \eps^{-\frac{1}{\sigma-1}}$ for any $\eps>0$ small enough. On the other hand, by using \eqref{es1} and \eqref{bdd2}, we find that, for any $\eps>0$,
$$
e_{\eps}(\rho)=E_{\eps}(u_{\eps, \rho}) \geq \frac{\eps}{\sigma+1} \int_{\R^2} |u_{\eps, \rho}|^{2\sigma+2} \,dx -\frac{1}{2} \int_{\R^2} |u_{\eps, \rho}|^4 \,dx \geq - \frac{\sigma \rho}{2(\sigma-1)}\left(\frac{\sigma+1}{2 \sigma}\right)^{\frac{1}{\sigma-1}} \eps^{-\frac{1}{\sigma-1}}.
$$
It then follows that $e_{\eps}(\rho) \gtrsim - \eps^{-\frac{1}{\sigma-1}}$ for any $\eps>0$. Hence, we have that $e_{\eps}(\rho) \sim - \eps^{-\frac{1}{\sigma-1}}$ for any $\eps>0$ small enough. 

In what follows, we shall always assume that $\eps>0$ small enough for convenience. First, invoking \eqref{es1}, we obtain that
$$
-\frac{1}{2} \int_{\R^2} |u_{\eps, \rho}|^4 \,dx \leq E_{\eps}(u_{\eps, \rho})=e_{\eps}(\rho) \lesssim - \eps^{-\frac{1}{\sigma-1}}.
$$
This readily implies that
$$
\int_{\R^2} |u_{\eps, \rho}|^4 \,dx \gtrsim \eps^{-\frac{1}{\sigma-1}}.
$$
By Gagliardo–Nirenberg's inequality \eqref{gn} and the assumption that $\rho>\rho_c$, we then get that
$$
\int_{\R^2} |\nabla u_{\eps, \rho}|^2 \,dx \geq \int_{\R^2} |u_{\eps, \rho}|^4 \,dx \gtrsim \eps^{-\frac{1}{\sigma-1}}.
$$
Since $u_{\eps, \rho} \in S(\rho)$ is a minimizer to \eqref{min}, then it fulfills the equation
\begin{align} \label{equu}
\hspace{-0.5cm} 
\frac 12 \left(-\Delta + |x|^2 \right) u_{\eps, \rho} + \textnormal{i} \, \Omega \left(x^{\bot} \cdot \nabla u_{\eps, \rho}\right) +\omega_{\eps, \rho} u_{\eps, \rho} + \eps |u_{\eps, \rho}|^{2\sigma}u_{\eps, \rho}=|u_{\eps, \rho}|^2 u_{\eps, \rho} \quad \mbox{in} \,\,\, \R^2,
\end{align}
where
\begin{align} \label{defom11} \nonumber
\omega_{\eps, \rho}&=\int_{\R^2}|u_{\eps, \rho}|^4 \,dx-\frac 12 \int_{\R^2} |\nabla u_{\eps, \rho}|^2 + |x|^2 |u_{\eps, \rho}|^2 \,dx+\Omega \int_{\R^2} \overline{u}_{\eps, \rho} L_z u_{\eps, \rho} \,dx-\eps \int_{\R^2} |u_{\eps, \rho}|^{2\sigma+2} \,dx  \\
&=-E_{\eps}(u_{\eps, \rho}) + \frac 12 \int_{\R^2}|u_{\eps, \rho}|^4 \,dx-\frac{\eps \sigma}{\sigma+1}\int_{\R^2} |u_{\eps, \rho}|^{2\sigma+2} \,dx.
\end{align}
It is not difficult to check that  $u_{\eps, \rho} \in S(\rho)$ satisfies Pohozaev's identity
\begin{align} \label{ph111}
\int_{\R^2} |\nabla u_{\eps, \rho}|^2 \,dx-\int_{\R^2} |x|^2 |u_{\eps, \rho}|^2 \,dx+ \frac{2\eps \sigma}{\sigma+1}\int_{\R^2} |u_{\eps, \rho}|^{2\sigma+2} \,dx=\int_{\R^2} |u_{\eps, \rho}|^4 \,dx.
\end{align}
Therefore, we are able to conclude that
\begin{align} \label{est1110}
E_{\eps}(u_{\eps, \rho})=\int_{\R^2} |x|^2 |u_{\eps, \rho}|^2 \,dx-\frac{\eps (\sigma-1)}{\sigma+1}\int_{\R^2} |u_{\eps, \rho}|^{2\sigma+2} \,dx-\Omega \int_{\R^2} \overline{u}_{\eps, \rho} L_z u_{\eps, \rho} \,dx.
\end{align}
Furthermore, by H\"older's inequality and Young's inequality, we have that
\begin{align} \label{rineq}
\begin{split}
\left|\int_{\R^2} \overline{u}_{\eps, \rho} L_z u_{\eps, \rho} \,dx\right| 
& \leq \left(\int_{\R^2} |\nabla u_{\eps, \rho}|^2\,dx\right)^{\frac 12} \left(\int_{\R^2}  |x|^2|u_{\eps, \rho}|^2 \,dx\right)^{\frac 12} \\
& \leq  \frac 12 \int_{\R^2} |\nabla u_{\eps, \rho}|^2 \,dx +\frac 12 \int_{\R^2} |x|^2 |u_{\eps, \rho}|^2 \,dx.
\end{split}
\end{align}
Hence, utilizing \eqref{est1110} and \eqref{rineq} together with the fact that $e_{\eps}(\rho) \sim - \eps^{-\frac{1}{\sigma-1}}$, we know that
\begin{align} \label{est111}
\int_{\R^2} |u_{\eps, \rho}|^{2\sigma+2} \,dx \leq C_{\rho, \sigma} \left( \eps^{-1} \int_{\R^2} |\nabla u_{\eps, \rho}|^2 \,dx +\eps^{-1} \int_{\R^2} |x|^2 |u_{\eps, \rho}|^2 \,dx +  \eps^{-\frac{\sigma}{\sigma-1}}\right),
\end{align}
where $C_{\rho, \sigma}>0$ is a constant depending only on $\rho$ and $\sigma$.
Moreover, since $E_{\eps}(u_{\eps, \rho}) \leq 0$, by \eqref{bdd}, then 
\begin{align} \label{est112}
\int_{\R^2} |\nabla u_{\eps, \rho}|^2 \,dx +\int_{\R^2} |x|^2|u_{\eps, \rho}|^2 \,dx \leq C_{\gamma, \Omega} \int_{\R^2} |u_{\eps, \rho}|^4 \,dx,
\end{align}
where 
$$
C_{\gamma, \Omega}:=\frac{1}{\min \left\{1-\gamma, 1-\frac{{\Omega}^2}{\gamma} \right\}}>0.
$$
Accordingly, employing \eqref{bdd2}, \eqref{est111} and \eqref{est112} along with Young's inequality, we derive that
\begin{align*}
 \int_{\R^2} |\nabla u_{\eps, \rho}|^2 \,dx +\int_{\R^2}|x|^2 |u_{\eps, \rho}|^2 \,dx & \leq C_{\gamma, \Omega} \int_{\R^2} |u_{\eps, \rho}|^4 \,dx \leq C_{\gamma, \Omega} \left(\int_{\R^2} |u_{\eps, \rho}|^{2\sigma+2} \,dx\right)^{\frac{1}{\sigma}} {\rho^{1-\frac{1}{\sigma}}} \\
& \lesssim \left(\eps^{-1} \int_{\R^2} |\nabla u_{\eps, \rho}|^2 \,dx +\eps^{-1}\int_{\R^2} |x|^2 |u_{\eps, \rho}|^2 \,dx +\eps^{-\frac{\sigma}{\sigma-1}}\right)^{\frac{1}{\sigma}} \\
&\lesssim\left(\eps^{-\frac{1}{\sigma}}\left(\int_{\R^2} |\nabla u_{\eps, \rho}|^2 \,dx+\int_{\R^2} |x|^2 |u_{\eps, \rho}|^2 \,dx\right)^{\frac{1}{\sigma}} +\eps^{-\frac{1}{\sigma-1}}\right) \\
& \leq \frac 12 \left(\int_{\R^2} |\nabla u_{\eps, \rho}|^2 \,dx +\int_{\R^2}|x|^2 |u_{\eps, \rho}|^2 \,dx\right) +C_{\rho, \gamma, \sigma, \Omega} \eps^{-\frac{1}{\sigma-1}},
\end{align*}
where $C_{\rho, \sigma, \gamma, \Omega}>0$ is a constant depending only on $\rho, \sigma, \gamma$ and $\Omega$. As a consequence, we obtain that
\begin{align} \label{less21}
\int_{\R^2} |\nabla u_{\eps, \rho}|^2 \,dx +\int_{\R^2}|x|^2 |u_{\eps, \rho}|^2 \,dx \lesssim \eps^{-\frac{1}{\sigma-1}}.
\end{align}
In view of \cite[Lemma 4.1]{Z1}, we know that
\begin{align*} 
\int_{\R^2} |u_{\eps, \rho}|^2 \,dx \leq \left(\int_{\R^2} |\nabla u_{\eps, \rho}|^2 \,dx\right)^{\frac 12}\left(\int_{\R^2} |x|^2 |u_{\eps, \rho}|^2  \,dx\right)^{\frac 12}.
\end{align*}
It then follows from \eqref{less21} that
$$
\int_{\R^2} |x|^2 |u_{\eps, \rho}|^2  \,dx \gtrsim \eps^{-\frac{1}{\sigma-1}}.
$$
Finally, utilizing Gagliardo–Nirenberg's inequality \eqref{gn}, \eqref{est111} and \eqref{less21}, we conclude that
$$
\int_{\R^2}|u_{\eps, \rho}|^4 \,dx \lesssim \eps^{-\frac{1}{\sigma-1}}, \quad \int_{\R^2} |u_{\eps, \rho}|^{2\sigma+2} \,dx \lesssim \eps^{-\frac{\sigma}{\sigma-1}}.
$$
This completes the proof.
%Since $e_{\eps}(\rho) \leq C \eps^{-\frac{1}{\sigma-1}}$, then
%$$
%\int_{\R^2}|\nabla u_{\eps, \rho}|^2 \,dx \leq C \eps^{-\frac{1}{\sigma-1}}.
%$$
\end{proof}

In the following, as an application of the energy estimates obtained in Lemma \ref{energyest2}, we are ready to present the proof of Theorem \ref{blimit3}.

\begin{proof} [Proof of Theorem \ref{blimit3}]
Define
\begin{align} \label{defv11}
v_{\eps, \rho}(x):=\eps^{\frac{1}{2\sigma-2}} u_{\eps, \rho}\left(\eps^{\frac{1}{2\sigma-2}} x +x_{\eps, \rho}\right)
%e^{-\textnormal{i}\left(\Omega{\eps^{\frac{1}{2\sigma-2}}} \left(x \cdot x_{\eps, \rho}^{\bot} \right)-\theta_{\eps, \rho}\right)}
e^{-\textnormal{i}\, \Omega{\eps^{\frac{1}{2\sigma-2}}} \left(x \cdot x_{\eps, \rho}^{\bot}\right)}.
%:=\widetilde{v}_{\eps, \rho}(x)e^{\textnormal{i} \theta_{\eps, \rho}},
\end{align}
First, we note that $u_{\eps, \rho} \in S(\rho)$ enjoys the equation
\begin{align} \label{equu1}
\hspace{-0.5cm} 
\frac 12 \left(-\Delta + |x|^2 \right) u_{\eps, \rho} + \textnormal{i} \, \Omega \left(x^{\bot} \cdot \nabla u_{\eps, \rho}\right) +\omega_{\eps, \rho} u_{\eps, \rho} + \eps |u_{\eps, \rho}|^{2\sigma}u_{\eps, \rho}=|u_{\eps, \rho}|^2 u_{\eps, \rho} \quad \mbox{in} \,\,\, \R^2,
\end{align}
where
\begin{align} \label{defom1110} \nonumber
\omega_{\eps, \rho}&=\int_{\R^2}|u_{\eps, \rho}|^4 \,dx-\frac 12 \int_{\R^2} |\nabla u_{\eps, \rho}|^2 + |x|^2 |u_{\eps, \rho}|^2 \,dx+\Omega \int_{\R^2} \overline{u}_{\eps, \rho} L_z u_{\eps, \rho} \,dx-\eps \int_{\R^2} |u_{\eps, \rho}|^{2\sigma+2} \,dx  \\
&=-E_{\eps}(u_{\eps, \rho}) + \frac 12 \int_{\R^2}|u_{\eps, \rho}|^4 \,dx-\frac{\eps \sigma}{\sigma+1}\int_{\R^2} |u_{\eps, \rho}|^{2\sigma+2} \,dx.
\end{align}
It then follows that $v_{\eps, \rho} \in S(\rho)$ solves the equation
\begin{align} \label{equve} \nonumber
-\frac 12 \Delta v_{\eps, \rho}+\textnormal{i}\, \Omega \eps^{\frac{1}{\sigma-1}} \left(x^{\bot} \cdot \nabla v_{\eps, \rho} \right) 
& + \frac{\eps^{\frac{1}{\sigma-1}}}{2}\left(\left(1-\Omega^2\right)\left|\eps^{\frac{1}{2\sigma-2}} x+ x_{\eps, \rho}\right|^2+\Omega^2 \eps^{\frac{1}{\sigma-1}} |x|^2\right) v_{\eps, \rho} 
%\eps^{\frac{1}{\sigma+1}}\left(\frac {1}{2} |\eps^{\frac{1}{2\sigma+2}} x+ x_{\eps, \rho_c}|^2-\frac{\Omega^2}{2}  |x_{\eps, \rho_c}|^2-\eps^{\frac{1}{2\sigma+2}}\Omega^2 \left(x, x_{\eps, \rho_c}\right)\right) v 
\\
&+\eps^{\frac{1}{\sigma-1}} \omega_{\eps, \rho} v_{\eps, \rho}+ |v_{\eps, \rho}|^{2\sigma} v_{\eps, \rho}=|v_{\eps, \rho}|^2v_{\eps, \rho} \quad \mbox{in} \,\,\, \R^2.
\end{align}
%where $\omega_{\eps, \rho} \in \R$ is defined by \eqref{defom11}.
%\begin{align*}
%\omega_{\eps, \rho}&=\int_{\R^2}|u_{\eps, \rho}|^4 \,dx-\frac 12 \int_{\R^2} |\nabla u_{\eps, \rho}|^2 + |x|^2 |u_{\eps, \rho}|^2 \,dx+\Omega \int_{\R^2} \overline{u}_{\eps, \rho} L_z u_{\eps, \rho} \,dx-\eps \int_{\R^2} |u_{\eps, \rho}|^{2\sigma+2} \,dx \\
%&=-E_{\eps}(u_{\eps, \rho}) + \frac 12 \int_{\R^2}|u_{\eps, \rho}|^4 \,dx-\frac{\eps \sigma}{\sigma+1}\int_{\R^2} |u_{\eps, \rho}|^{2\sigma+2} \,dx.
%\end{align*}
In addition, we observe that $u_{\eps, \rho} \in S(\rho)$ satisfies Pohozaev's identity 
\begin{align} \label{ph1110}
\int_{\R^2} |\nabla u_{\eps, \rho}|^2 \,dx-\int_{\R^2} |x|^2 |u_{\eps, \rho}|^2 \,dx+ \frac{2\eps \sigma}{\sigma+1}\int_{\R^2} |u_{\eps, \rho}|^{2\sigma+2} \,dx=\int_{\R^2} |u_{\eps, \rho}|^4 \,dx.
\end{align}
%\begin{align} \label{id11}
%\int_{\R^2} |\nabla u_{\eps, \rho}|^2\,dx+\frac{2 \eps \sigma}{\sigma+1}\int_{\R^2} |u_{\eps, \rho}|^{2\sigma+2} \,dx=\int_{\R^2} |x|^2|u_{\eps, \rho}|^2 \,dx + \int_{\R^2} |u_{\eps, \rho}|^4\,dx.
%\end{align}
%Thus, 
This then implies that
%\begin{align} \label{id12}
%E_{\eps}(u_{\eps, \rho})=\int_{\R^2}  |x|^2|u_{\eps, \rho}|^2 \,dx-\frac{\eps (\sigma-1)}{\sigma+1}\int_{\R^2} |u_{\eps, \rho}|^{2\sigma+2} \,dx -\Omega \int_{\R^2} \overline{u}_{\eps, \rho} L_z u_{\eps, \rho} \,dx.
%\end{align}
%It then follows from \eqref{ph111} and \eqref{id12} that
%\begin{align} \label{id13}
%\begin{split}
%\int_{\R^2}  |x|^2|u_{\eps, \rho}|^2 \,dx&=\frac{2\sigma}{\sigma+1}E_{\eps}(u_{\eps, \rho})-\frac{\sigma-1}{\sigma+1}\int_{\R^2} |\nabla u_{\eps, \rho}|^2\,dx\\
%&\quad +\frac{\sigma-1}{\sigma+1}\int_{\R^2} |u_{\eps, \rho}|^4\,dx+\frac{2 \Omega\sigma }{\sigma+1} \int_{\R^2} \overline{u}_{\eps, \rho} L_z u_{\eps, \rho} \,dx.
%\end{split}
%\end{align}
%Moreover, by \eqref{ph111}, we know that
\begin{align} \label{id14}
\begin{split}
\hspace{-1cm} 
\frac{\eps \sigma} {\sigma+1}\int_{\R^2} |u_{\eps, \rho}|^{2\sigma+2} \,dx&= E_{\eps}(u_{\eps, \rho})-\int_{\R^2} |\nabla u_{\eps, \rho}|^2\,dx +\int_{\R^2} |u_{\eps, \rho}|^4\,dx+ \Omega \int_{\R^2} \overline{u}_{\eps, \rho} L_z u_{\eps, \rho} \,dx.
\end{split} 
\end{align}
Consequently, by \eqref{defom1110} and \eqref{id14}, we find that
\begin{align} \label{less22}
\begin{split}
\omega_{\eps, \rho}=-2 E_{\eps}(u_{\eps, \rho})+\int_{\R^2} |\nabla u_{\eps, \rho}|^2\,dx-\frac 12 \int_{\R^2} |u_{\eps, \rho}|^4\,dx-\Omega\int_{\R^2} \overline{u}_{\eps, \rho} L_z u_{\eps, \rho} \,dx.
%\omega_{\eps, \rho}&=-\frac{2\sigma+1}{\sigma+1}E_{\eps}(u_{\eps, \rho})+\frac{\sigma}{\sigma+1}\int_{\R^2} |\nabla u_{\eps, \rho}|^2\,dx \\
%& \quad -\frac{\sigma-1}{2(\sigma+1)}\int_{\R^2} |u_{\eps, \rho}|^4\,dx-\frac{\Omega \sigma}{\sigma+1} \int_{\R^2} \overline{u}_{\eps, \rho} L_z u_{\eps, \rho} \,dx.
\end{split}
\end{align}
By exploiting Gagliardo–Nirenberg's inequality \eqref{gn} and the assumption that $\rho_c<\rho \leq 2 \rho_c$, we know that
\begin{align} \label{less23}
%\int_{\R^2} |u_{\eps, \rho}|^4\,dx<\int_{\R^2} |\nabla u_{\eps, \rho}|^2\,dx
\int_{\R^2} |\nabla u_{\eps, \rho}|^2\,dx-\frac 12 \int_{\R^2} |u_{\eps, \rho}|^4\,dx \geq \frac{2\rho_c-\rho}{2\rho} \int_{\R^2} |u_{\eps, \rho}|^4\,dx \geq 0.
%\int_{\R^2} |\nabla u_{\eps, \rho}|^2\,dx-\frac{\sigma-1}{2\sigma}\int_{\R^2} |u_{\eps, \rho}|^4\,dx \geq \frac{\rho_c}{\rho}\left(1-\frac{(\sigma-1) \rho}{2\sigma \rho_c}\right)\int_{\R^2} |u_{\eps, \rho}|^4\,dx.
\end{align}
Moreover, by applying H\"older's inequality and \eqref{less21}, we get that
\begin{align} \label{less24}
\left|\int_{\R^2} \overline{u}_{\eps, \rho} L_z u_{\eps, \rho} \,dx\right| \leq \left(\int_{\R^2} |\nabla u_{\eps, \rho}|^2\,dx\right)^{\frac 12} \left(\int_{\R^2}  |x|^2|u_{\eps, \rho}|^2 \,dx\right)^{\frac 12} \lesssim \eps^{-\frac{1}{\sigma-1}}.
\end{align}
As a result, coming back to \eqref{less22} and taking into account \eqref{less23}-\eqref{less24} together with the fact that $e_{\eps}(\rho) \lesssim - \eps^{-\frac{1}{\sigma-1}}$ for any $\eps>0$ small enough, we are able to conclude that there exists $0<\Omega_0<1$ such that,
%$\eps^{\frac{1}{\sigma-1}}\omega_{\eps, \rho} \gtrsim 1$ 
for any $0<\Omega<\Omega_0$,
\begin{align} \label{lm}
\widehat{\omega}_{0, \rho}:=\liminf_{\eps \to 0^+} \eps^{\frac{1}{\sigma-1}}\omega_{\eps, \rho}>0.
\end{align} 
Define $V_{\eps, \rho}:=|v_{\eps, \rho}|^2$. Observe that
$$
\Delta V_{\eps, \rho}=2|\nabla v_{\eps, \rho}|^2 + 2 \Re \left(\Delta v_{\eps, \rho} \overline{v}_{\eps, \rho}\right).
$$
Therefore, according to \eqref{equve}, we obtain that
\begin{align*}
&-\frac 14 \Delta V_{\eps, \rho} + \frac 12 |\nabla v_{\eps, \rho}|^2-\Omega \eps^{\frac{1}{\sigma-1}} \Im \left(\left(x^{\bot} \cdot \nabla v_{\eps, \rho}\right) \overline{v}_{\eps, \rho} \right) \\
& \quad +\frac{\eps^{\frac{1}{\sigma-1}}}{2}\left(\left(1-\Omega^2\right)\left|\eps^{\frac{1}{2\sigma-2}} x+ x_{\eps, \rho}\right|^2+\Omega^2 \eps^{\frac{1}{\sigma-1}} |x|^2\right) V_{\eps, \rho} \\
& \quad +\eps^{\frac{1}{\sigma-1}} \omega_{\eps, \rho_c} V_{\eps, \rho}+V_{\eps, \rho}^{\sigma+1}=V_{\eps, \rho}^2 \quad \mbox{in} \,\,\, \R^2.
\end{align*}
Since
$$
\Omega \eps^{\frac{1}{\sigma-1}} \left|\Im \left(\left(x^{\bot} \cdot \nabla v_{\eps, \rho_c}\right) \overline{v}_{\eps, \rho_c} \right) \right| \leq \frac 12 |\nabla v_{\eps, \rho_c}|^2+\frac{\Omega^2\eps^{\frac{2}{\sigma-1}}}{2} |x|^2 V_{\eps, \rho_c},
$$
by \eqref{lm}, then we derive that, for any $\eps>0$ small enough,
\begin{align} \label{equv}
-\frac 12 \Delta V_{\eps, \rho} +\widehat{\omega}_{0, \rho} V_{\eps, \rho} \leq 2V_{\eps, \rho}^2 \quad \mbox{in} \,\,\, \R^2.
\end{align}
Due to $V_{\eps, \rho}(0)=\max_{x \in \R^2} V_{\eps, \rho}(x)$, we then infer that $-\Delta V_{\eps, \rho}(0) \geq 0$. Consequently, by \eqref{equv}, we have that $V_{\eps, \rho} (0) \geq \frac{\widehat{\omega}_{0, \rho}}{2}$ for any $\eps>0$ small enough. At this point, applying De Giorgi-Nash-Moser theory \cite[Theorem 4.1]{HL} and arguing as the proof of \eqref{loc3}, we can get that
\begin{align} \label{loc4}
\int_{B(0, 1)} |v_{\eps, \rho}|^2 \,dx \gtrsim 1.
\end{align}

To establish the desired conclusion, we first claim that $\{\eps^{\frac{1}{2\sigma-2}} x_{\eps, \rho}\} \subset \R^2$ is bounded. If not, then we may assume that there exists a sequence $\{\eps_k\} \subset \R^+$ satisfying $\eps_k \to 0$ as $k \to \infty$ such that $\lim_{k \to \infty} \eps_k^{\frac{1}{2\sigma-2}} |x_{\eps_k, \rho}| =+\infty$. In view of Fatou's lemma and \eqref{loc4}, we then conclude that
$$
\liminf_{k \to \infty} \eps_k^{\frac{1}{\sigma-1}} \int_{\R^2} \big|\eps_k^{\frac{1}{2\sigma-2}} x+ x_{\eps_k, \rho}\big|^2 \big|v_{\eps_k, \rho}\big|^2 \,dx \geq \int_{B(0,1)} \liminf_{k \to \infty} \big|\eps_k^{\frac{1}{\sigma-1}} x+ \eps_k^{\frac{1}{2\sigma-2}} x_{\eps_k, \rho}\big|^2 \big|v_{\eps_k, \rho}\big|^2 \,dx=+\infty.
$$
However, by \eqref{less21} and \eqref{defv11}, we find that
$$
\lim_{k \to \infty}\eps_k^{\frac{1}{\sigma-1}}\int_{\R^2} \big|\eps_k^{\frac{1}{2\sigma-2}} x+ x_{\eps_k, \rho}\big|^2 \big|v_{\eps_k, \rho}\big|^2 \,dx =\lim_{k \to \infty}\eps_k^{\frac{1}{\sigma-1}} \int_{\R^2} \left|x\right|^2 \left|u_{\eps_k, \rho}\right|^2 \,dx \lesssim 1.
$$
We then reach a contradiction. This in turn shows that $\{\eps^{\frac{1}{2\sigma-2}} x_{\eps, \rho}\} \subset \R^2$ is bounded. It follows from \eqref{defv11} that
\begin{align*} 
\nabla v_{\eps, \rho}(x)=\eps^{\frac{1}{\sigma-1}} \left(\nabla u_{\eps, \rho}\left(\eps^{\frac{1}{2\sigma-2}} x +x_{\eps, \rho}\right)-\textnormal{i}\, \Omega x_{\eps, \rho}^{\bot}u_{\eps, \rho}\left(\eps^{\frac{1}{2\sigma-2}} x +x_{\eps, \rho}\right)\right) 
%e^{-\textnormal{i}\left(\Omega{\eps^{\frac{1}{2\sigma-2}}} x \cdot x_{\eps, \rho}^{\bot}-\theta_{\eps, \rho}\right)}
e^{-\textnormal{i} \,\Omega{\eps^{\frac{1}{2\sigma-2}}} \left(x \cdot x_{\eps, \rho}^{\bot}\right)}.
\end{align*}
Therefore, by adopting \eqref{less21} and the claim, we obtain that
$$
\int_{\R^2} |\nabla v_{\eps, \rho}|^2 \,dx \leq 2 \eps^{\frac{1}{\sigma-1}} \int_{\R^2} |\nabla u_{\eps, \rho}|^2 \,dx+2\Omega^2 \big|\eps^{\frac{1}{2\sigma-2}} x_{\eps, \rho}\big|^2 \int_{\R^2} |u_{\eps, \rho}|^2 \,dx \lesssim 1.
$$
It then follows that $\{v_{\eps, \rho}\}$ is bounded in $H^1(\R^2)$.
%Next, reasoning as in the proof of Theorem \ref{limit2} and invoking \cite[Theorem 8.8]{GT}, we can derive that $\|v_{\eps, \rho}\|_{H^2(B(0, R))} \lesssim 1$.
Furthermore, by utilizing \eqref{equv} and De Giorgi-Nash-Moser theory \cite[Lemma 4.1]{HL} along with comparison principle, we can obtain that $V_{\eps, \rho}$ decays exponentially at infinity, i.e. there exist $C>0$ and $\gamma>0$ such that
\begin{align} \label{de11}
|V_{\eps, \rho}(x)| \leq C e^{-\gamma |x|}, \quad \forall \,\, x \in \R^2\backslash B(0, R).
\end{align}
This then implies that $\{v_{\eps, \rho}\}$ is bounded in $\mathcal{H}^1$. Hence, there exist a sequence $\{\eps_k\} \subset \R^+$ satisfying $\eps_k \to 0$ as $k \to \infty$ and $v_{0, \rho} \in \mathcal{H}^1$ such that $v_{\eps_k, \rho} \wto v_{0, \rho}$ in $\mathcal{H}^1$ as $k \to \infty$. Meanwhile, by the compactness result (see \cite[Lemma 3.1]{Z}), we have that $v_{\eps_k, \rho} \to v_{0, \rho}$ in $L^p(\R^2)$ as $k \to \infty$ for any $p \geq 2$. Moreover, by H\"older's inequality and \eqref{less21}, we get that, for any $\varphi \in \mathcal{H}^1$,
\begin{align*}
\lim_{k \to \infty}\eps_k^{\frac{1}{\sigma-1}} \left|\int_{\R^2}\left(x^{\bot} \cdot \nabla v_{\eps_k, \rho} \right) \varphi \,dx \right| \leq \lim_{k \to \infty} \eps_k^{\frac{1}{\sigma-1}} \left(\int_{\R^2}|\nabla  v_{\eps_k, \rho}|^2 \,dx\right)^{\frac 12}\left(\int_{\R^2} |x|^2 |\varphi|^2 \,dx\right)^{\frac 12} =0.
\end{align*}
%and
%\begin{align*}
%\lim_{k \to \infty}\eps_k^{\frac{1}{\sigma-1}} \left|\int_{\R^2} \big|\eps_k^{\frac{1}{2\sigma-2}} x+ x_{\eps_k, \rho}\big|^2 v_{\eps_k, \rho} \varphi \,dx \right|  \leq \lim_{k \to \infty}\eps_k^{\frac{1}{\sigma-1}}&\left(\int_{\R^2} \big|\eps_k^{\frac{1}{2\sigma-2}} x+ x_{\eps_k, \rho}\big|^2 \big|v_{\eps_k, \rho}\big|^2 \,dx\right)^{\frac 12} \\
%&\quad \times \left(\int_{\R^2} \big|\eps_k^{\frac{1}{2\sigma-2}} x+ x_{\eps_k, \rho}\big|^2 \big|\varphi\big|^2 \,dx\right)^{\frac 12} 
%\end{align*}
Since $\{\eps_k^{\frac{1}{2\sigma-2}} x_{\eps_k, \rho}\} \subset \R^2$ is bounded, without restriction, then we may assume that 
$$
\widetilde{\omega}_{0, \rho}:=\lim_{k \to \infty} \big|\eps_k^{\frac{1}{2\sigma-2}} x_{\eps_k, \rho}\big|^2 \geq 0.
$$ 
As a consequence, by \eqref{equve} and \eqref{lm}, we obtain that 
\begin{align} \label{equv0}
-\frac 12 \Delta v_{0, \rho}+\left(\frac{1-\Omega^2}{2} \widetilde{\omega}_{0, \rho} + \widehat{\omega}_{0, \rho}\right) v_{0, \rho}+ |v_{0, \rho}|^{2\sigma} v_{0, \rho}=|v_{0, \rho}|^2v_{0, \rho} \quad \mbox{in} \,\,\, \R^2.
\end{align}
Thanks to $\widehat{\omega}_{0, \rho}>0$ by \eqref{lm}, then we derive that $v_{\eps_k, \rho} \to v_{0, \rho}$ in ${H}^1(\R^2)$ as $k \to \infty$. Moreover, by \eqref{equv0}, we find that $v_{0, \rho}$ decays exponentially at infinity. As a result, by exploiting \eqref{de11}, we conclude that $v_{\eps_k, \rho} \to v_{0, \rho}$ in $\mathcal{H}^1$ as $k \to \infty$. Next, in order to prove that $v_{\eps_k, \rho} \to v_{0, \rho}$ in $L^{\infty}(\R^2)$ as $k \to \infty$ up to a subsequence, we shall rewrite \eqref{equve} as
\begin{align} \label{equvvV}
-\Delta v_{\eps, \rho_c}=H_{\eps, \rho}(x),
\end{align}
where
\begin{align*}
H_{\eps, \rho}(x)&:=2|v_{\eps, \rho}|^2 v_{\eps, \rho}-2\textnormal{i} \, \Omega \eps^{\frac{1}{\sigma-1}}\left(x^{\bot} \cdot \nabla v_{\eps, \rho}\right) -2\omega_{\eps, \rho}  \eps^{\frac{1}{\sigma-1}} u_{\eps, \rho} -2 \eps^{\frac{2}{\sigma-1}} |v_{\eps, \rho}|^{2\sigma}v_{\eps, \rho} \\
& \quad -\eps^{\frac{1}{\sigma-1}}\left(\left(1-\Omega^2\right)\left|\eps^{\frac{1}{2\sigma-2}} x+ x_{\eps, \rho}\right|^2+\Omega^2 \eps^{\frac{1}{\sigma-1}} |x|^2\right) v_{\eps, \rho}.
\end{align*}
Now, arguing as in the proof of Theorem \ref{blimit2} and taking into account the regularity of solutions to \eqref{equvvV} (see \cite[Theorem 8.8]{GT}) together with \eqref{de11}, we then have that $v_{\eps_k, \rho} \to v_{0, \rho}$ in $L^{\infty}(\R^2)$ as $k \to \infty$ up to a subsequence. This completes the proof.
\end{proof}

Next, we are going to study asymptotic behaviors of ground states to \eqref{equ}-\eqref{mass} as $\eps \to +\infty$, which corresponds to Thomas-Fermi limit. For this purpose, we need to establish the forthcoming energy estimates and qualitative properties of minimizers to \eqref{min2}.

\begin{lem} \label{energyest3}
Let $0<\Omega<1$, $\sigma>0$ and $\rho=\rho_c$ or $\sigma \geq 1$ and $\rho>\rho_c$. Let $u_{\eps, \rho} \in S(\rho)$ be a minimizer to \eqref{min}. Then there hold that, for any $\eps>0$ large enough,
$$
e_{\eps}(\rho) \sim \eps^{\frac{1}{\sigma+1}},  \quad \int_{\R^2} |u_{\eps, \rho}|^{2\sigma+2} \,dx \sim \eps^{-\frac{\sigma}{\sigma+1}}, \quad \int_{\R^2} |x|^2 |u_{\eps, \rho}|^2 \,dx \sim \eps^{\frac{1}{\sigma+1}},
$$
$$
\quad \int_{\R^2} |\nabla u_{\eps, \rho}|^2 \,dx \lesssim \eps^{\frac{1}{\sigma+1}}, \quad \int_{\R^2} |u_{\eps, \rho}|^4 \,dx \lesssim 
\left\{
\begin{aligned}
\eps^{\frac{1-2\sigma}{\sigma+1}}, \quad & 0<\sigma<1,\\
\eps^{-\frac{1}{\sigma+1}}, \quad & \sigma \geq 1.
\end{aligned} 
\right.
$$
\end{lem}
\begin{proof}
When $\sigma>0$ and $\rho=\rho_c$, by using \eqref{e111}, we derive that $e_{\eps}(\rho_c) \sim \eps^{\frac{1}{\sigma+1}}$ for any $\eps>0$. Let us now consider the case $\sigma \geq 1$ and $\rho \geq \rho_c$. By applying \eqref{ubdd} and taking $\tau=\eps^{-\frac{1}{2\sigma+2}}$, we obtain that
\begin{align} \label{more12}
\begin{split}
e_{\eps}(\rho) \leq E_{\eps}(u_{\tau}) & \leq \frac{\rho}{4 \rho_c\tau^2} \int_{\R^2} |x|^2|Q|^2 \,dx + \frac{\eps \tau^{2\sigma}}{\sigma+1}\left(\frac{\rho}{2\rho_c}\right)^{\sigma+1} \int_{\R^2} |Q|^{2\sigma+2} \,dx \\
& =\frac{\rho}{2 \rho_c} \left(\frac 12\int_{\R^2} |x|^2|Q|^2 \,dx+\frac{1}{\sigma+1}\left(\frac{\rho}{2\rho_c}\right)^{\sigma} \int_{\R^2} |Q|^{2\sigma+2} \,dx \right) \eps^{\frac{1}{\sigma+1}}.%:=\widehat{C} \eps^{\frac{1}{\sigma+1}}.
\end{split}
\end{align}
On the other hand, by invoking \eqref{es1},
%and arguing as the proof of \eqref{more11}, 
we find that
\begin{align} \label{below1}
\begin{split}
E_{\eps}(u_{\eps, \rho}) &\geq \frac{\eps}{\sigma+1} \int_{\R^2} |u_{\eps, \rho}|^{2\sigma+2} \,dx-\frac 12 \int_{\R^2} |u_{\eps, \rho}|^4 \,dx.
%\frac{1-\Omega^2}{2} \int_{\R^N} |x|^2|u_{\eps, \rho}|^2 \,dx+\frac{\eps}{\sigma+1} \int_{\R^2} |u_{\eps, \rho}|^{2\sigma+2} \,dx-\frac 12 \int_{\R^2} |u_{\eps, \rho}|^4 \,dx \\
%&\geq  \frac {1-\Omega^2}{2} \left(\frac{(\sigma+1)(2\sigma+1)}{2\pi \sigma^2}\right)^{\frac{\sigma}{\sigma+1}} \rho^{\frac{2\sigma+1}{\sigma+1}} \eps^{\frac{1}{\sigma+1}}-\frac 12 \int_{\R^2} |u_{\eps, \rho}|^4 \,dx.
\end{split}
\end{align}
 Combining \eqref{more12} and \eqref{below1}, we then know that
\begin{align} \label{bddl1}
\frac{\eps}{\sigma+1} \int_{\R^2} |u_{\eps, \rho}|^{2\sigma+2} \,dx \lesssim \eps^{\frac{1}{\sigma+1}} + \frac 12 \int_{\R^2} |u_{\eps, \rho}|^4 \,dx.
\end{align}
When $\sigma > 1$, by adopting \eqref{bdd2}, \eqref{bddl1} and Young's inequality, we then conclude that
\begin{align*}
\int_{\R^2} |u_{\eps, \rho}|^4 \,dx \leq \rho^{1-\frac{1}{\sigma}} \left(\int_{\R^2} |u_{\eps, \rho}|^{2\sigma+2} \,dx\right)^{\frac{1}{\sigma}} 
& \lesssim \left(\eps^{-\frac{\sigma}{\sigma+1}} +\eps^{-1} \int_{\R^2} |u_{\eps, \rho}|^4 \,dx\right)^{\frac{1}{\sigma}}\\
&\lesssim \eps^{-\frac{1}{\sigma+1}} +\eps^{-\frac{1}{\sigma}} \left(\int_{\R^2} |u_{\eps, \rho}|^4 \,dx\right)^{\frac{1}{\sigma}} \\
& \leq \frac 12 \int_{\R^2} |u_{\eps, \rho}|^4 \,dx +C_{\sigma, \rho}\left(\eps^{-\frac{1}{\sigma+1}}+\eps^{-\frac{1}{\sigma-1}}\right),
\end{align*}
where $C_{\sigma, \rho}>0$ is a constant depending only on $\sigma$ and $\rho$. This necessarily shows that, for any $\eps>0$ large enough,
\begin{align} \label{limit0}
\int_{\R^2} |u_{\eps, \rho}|^4 \,dx \lesssim \eps^{-\frac{1}{\sigma+1}}.
%\lim_{\eps \to +\infty}\int_{\R^2} |u_{\eps, \rho}|^4 \,dx =0.
\end{align}
While $\sigma=1$, by utilizing \eqref{bddl1}, then we find that \eqref{limit0} holds true as well. Noting \eqref{es1} and arguing as the proof of \eqref{more11}, we can conclude that
\begin{align} \label{below11}
\begin{split}
E_{\eps}(u_{\eps, \rho}) &\geq \frac{1-\Omega^2}{2} \int_{\R^N} |x|^2|u_{\eps, \rho}|^2 \,dx+\frac{\eps}{\sigma+1} \int_{\R^2} |u_{\eps, \rho}|^{2\sigma+2} \,dx-\frac 12 \int_{\R^2} |u_{\eps, \rho}|^4 \,dx \\
&\geq  \frac {1-\Omega^2}{2} \left(\frac{(\sigma+1)(2\sigma+1)}{2\pi \sigma^2}\right)^{\frac{\sigma}{\sigma+1}} \rho^{\frac{2\sigma+1}{\sigma+1}} \eps^{\frac{1}{\sigma+1}}-\frac 12 \int_{\R^2} |u_{\eps, \rho}|^4 \,dx.
\end{split}
\end{align}
As a consequence, by \eqref{limit0} and \eqref{below11}, we obtain that $e_{\eps}(\rho) \gtrsim \eps^{\frac{1}{\sigma+1}}$ for any $\eps>0$ large enough. Thus,  we have that $e_{\eps}(\rho) \sim \eps^{\frac{1}{\sigma+1}}$ for any $\eps>0$ large enough. By \eqref{bddl1} and \eqref{limit0}, we get that, for any $\eps>0$ large enough,
\begin{align} \label{less53}
 \int_{\R^2} |u_{\eps, \rho}|^{2\sigma+2} \,dx \lesssim \eps^{-\frac{\sigma}{\sigma+1}} +\eps^{-1}\int_{\R^2} |u_{\eps, \rho}|^4 \,dx \lesssim \eps^{-\frac{\sigma}{\sigma+1}}.
\end{align} 
Furthermore, arguing as the proof of \eqref{bddl}, we are able to attain that, for any $\eps>0$ large enough,
\begin{align} \label{less52}
\int_{\R^2} |u_{\eps, \rho}|^{2\sigma+2} \,dx \gtrsim \eps^{-\frac{\sigma}{\sigma+1}}.
\end{align}
It follows from \eqref{bdd} that
\begin{align*} % \label{less55}
\frac{1-\gamma}{2} \int_{\R^2} |\nabla u_{\eps, \rho}|^2 \,dx +\frac 12 \left(1-\frac{{\Omega}^2}{\gamma}\right)\int_{\R^2} |x|^2 |u_{\eps, \rho}|^2 \,dx 
\leq E_{\eps}(u_{\eps, \rho}) + \frac 12 \int_{\R^2} |u_{\eps, \rho}|^4 \,dx.
\end{align*}
This together with \eqref{more12} and \eqref{limit0} implies that, for any $\eps>0$ large enough,
\begin{align} \label{less51}
\int_{\R^2} |\nabla u_{\eps, \rho}|^2 \,dx+ \int_{\R^2} |x|^2 |u_{\eps, \rho}|^2 \,dx \lesssim \eps^{\frac{1}{\sigma+1}}.
\end{align}
Since $u_{\eps, \rho} \in S(\rho)$ is a minimizer to \eqref{min}, then it fulfills Pohozaev's identity
\begin{align} \label{ph11}
\int_{\R^2} |\nabla u_{\eps, \rho}|^2\,dx+\frac{2 \eps \sigma}{\sigma+1}\int_{\R^2} |u_{\eps, \rho}|^{2\sigma+2} \,dx=\int_{\R^2} |x|^2|u_{\eps, \rho}|^2 \,dx + \int_{\R^2} |u_{\eps, \rho}|^4\,dx.
\end{align}
Hence, by \eqref{limit0} and \eqref{less52}, we obtain that, for any $\eps>0$ large enough,
\begin{align} \label{less56}
\int_{\R^2} |x|^2|u_{\eps, \rho}|^2 \,dx >\frac{2 \eps \sigma}{\sigma+1}\int_{\R^2} |u_{\eps, \rho}|^{2\sigma+2}\,dx-\int_{\R^2} |u_{\eps, \rho}|^4\,dx \gtrsim  \eps^{\frac{1}{\sigma+1}}.
\end{align}
In the following, we are going to demonstrate that \eqref{less53}-\eqref{less51} and \eqref{less56} hold true as well for $0<\sigma<1$ and $\rho=\rho_c$. By employing \eqref{bdd11} and \eqref{more12}, we have that
\begin{align} \label{less31}
\int_{\R^2} |x|^2|u_{\eps, \rho_c}|^{2} \,dx \lesssim \eps^{\frac{1}{\sigma+1}}, \quad \int_{\R^2} |u_{\eps, \rho_c}|^{2\sigma+2} \,dx \lesssim \eps^{-\frac{\sigma}{\sigma+1}}.
\end{align}
Similarly, arguing as the proof of \eqref{bddl}, we can also get that
\begin{align} \label{less54}
\int_{\R^2} |u_{\eps, \rho_c}|^{2\sigma+2} \,dx \gtrsim \eps^{-\frac{\sigma}{\sigma+1}}.
\end{align}
%In what follows, we shall demonstrate that
%\begin{align} \label{less41}
%\int_{\R^2} |x|^2|u_{\eps, \rho_c}|^{2} \,dx \lesssim \eps^{\frac{1}{\sigma+1}}.
%\end{align}
In order to verify other estimates, we shall define 
$$
\widetilde{u}_{\eps, \rho_c}:=\eps^{-\frac{1}{2\sigma+2}} u_{\eps, \rho_c}(\eps^{-\frac{1}{2\sigma+2}} \cdot) \in S(\rho_c).
$$ 
Taking into account Gagliardo-Nirenberg's inequality \eqref{gn} and \eqref{es1} together with \eqref{more12}, we then find that
\begin{align} \label{less41} \nonumber
0\leq \frac 12 \int_{\R^2} |\nabla |\widetilde{u}_{\eps, \rho_c}||^2 \,dx -\frac 12 \int_{\R^2} |\widetilde{u}_{\eps, \rho_c}|^4 \,dx
&=\eps^{-\frac{1}{\sigma+1}} \left(\frac 12 \int_{\R^2} |\nabla |u_{\eps, \rho_c}||^2 \,dx -\frac 12 \int_{\R^2} |u_{\eps, \rho_c}|^4 \,dx\right) \\
&< \eps^{-\frac{1}{\sigma+1}} E_{\eps}(u_{\eps, \rho_c}) \lesssim 1.
\end{align}
In addition, utilizing \eqref{less31}, we have that
\begin{align}\label{limit41}
\int_{\R^2} |\widetilde{u}_{\eps, \rho_c}|^{2\sigma+2} \,dx=\eps^{-\frac{\sigma}{\sigma+1}}\int_{\R^2} |u_{\eps, \rho_c}|^{2\sigma+2} \,dx \lesssim 1.
\end{align}
%It is simple to conclude that
%$$
%0<\frac{1}{2}\int_{\R^2}\left|x\right|^2|\widetilde{u}_{\eps, \rho_c}|^2 \,dx +\frac{1}{\sigma+1}\int_{\R^2} |\widetilde{u}_{\eps, \rho_c}|^{2\sigma+2} \,dx \lesssim 1.
%$$
Let us claim that $\{\|\nabla |\widetilde{u}_{\eps, \rho_c}|\|_2\}$ is bounded in $\R$. If not, then there exists a sequence $\{\eps_k\} \subset \R^+$ satisfying $\eps_k \to +\infty$ as $k \to \infty$ such that $\{\|\nabla |\widetilde{u}_{\eps_k, \rho_c}|\|_2\} \to + \infty$ as $k \to \infty$. Define $\tau_k:=\|\nabla |\widetilde{u}_{\eps_k, \rho_c}|\|_2$ and 
$$
\widehat{u}_{\eps, \rho_c}:=\tau_k^{-1}\widetilde{u}_{\eps_k, \rho_c}(\tau_k^{-1} \cdot) \in S(\rho_c).
$$ 
It is immediate to see that $\|\nabla |\widehat{u}_{\eps, \rho_c}|\|_2=1$ and $\|\widehat{u}_{\eps, \rho_c}\|_4=1$ by \eqref{less41}. Moreover, we have that $\lim_{k \to \infty} \|\widehat{u}_{\eps, \rho_c}\|_{2\sigma+2}=0$ by \eqref{limit41}. We then reach a contradiction by \eqref{bdd1}. This in turn shows that  $\{\|\nabla |\widetilde{u}_{\eps, \rho_c}|\|_2\}$ is bounded in $\R$, i.e.
\begin{align} \label{less43}
\int_{\R^2} |\nabla |u_{\eps, \rho_c}||^2 \,dx =\eps^{\frac{1}{\sigma+1}} \int_{\R^2} |\nabla |\widetilde{u}_{\eps, \rho_c}||^2 \,dx \lesssim \eps^{\frac{1}{\sigma+1}}.
\end{align}
It then follows from Gagliardo-Nirenberg's inequality \eqref{bdd1}, \eqref{less31} and \eqref{less43} that
%Let $p>2\sigma+2$. It then follows from Gagliardo-Nirenberg's inequality obtained independently in \cite{G, N} that
\begin{align} \label{less61}
\int_{\R^2} |u_{\eps, \rho_c}|^4 \,dx \lesssim \left(\int_{\R^2}  |\nabla |u_{\eps, \rho_c}||^2 \,dx\right)^{1-\sigma} \int_{\R^2} |u_{\eps, \rho_c}|^{2 \sigma+2} \,dx \lesssim \eps^{\frac{1-2\sigma}{\sigma+1}}.
\end{align}
At this point, going back to \eqref{bdd} and utilizing \eqref{more12}, we then conclude that, for any $\eps>0$ large enough,
\begin{align} \label{less57}
\int_{\R^2} |\nabla u_{\eps, \rho_c}|^2 \,dx \leq \frac{1}{1-\gamma}\left(e_{\eps}(\rho_c) + \int_{\R^2} |u_{\eps, \rho_c}|^4\,dx \right)\lesssim \eps^{\frac{1}{\sigma+1}} +\eps^{\frac{1-2\sigma}{\sigma+1}} \lesssim \eps^{\frac{1}{\sigma+1}} .
\end{align}
Finally, taking advantage of \eqref{ph11} and \eqref{less54} jointly with \eqref{less61}, we then obtain that, for any $\eps>0$ large enough,
\begin{align} \label{less58}
\int_{\R^2} |x|^2|u_{\eps, \rho_c}|^2 \,dx >\frac{2 \eps \sigma}{\sigma+1}\int_{\R^2} |u_{\eps, \rho}|^{2\sigma+2}\,dx-\int_{\R^2} |u_{\eps, \rho}|^4\,dx \gtrsim \eps^{\frac{1}{\sigma+1}}-\eps^{\frac{1-2\sigma}{\sigma+1}} \gtrsim \eps^{\frac{1}{\sigma+1}}.
\end{align}
This completes the proof.
\end{proof}

\begin{lem} \label{existencetf}
Let $0<\Omega<1$ and $\sigma>0$. Then there exist a unique minimizer to \eqref{min2} up to phases, which is non-negative, radially symmetric and decreasing in the radial direction.
\end{lem}
\begin{proof} To start with, we shall demonstrate the existence of minimizers to \eqref{min2}. Let $\{u_n\} \subset {M}(\rho)$ be a minimizing sequence to \eqref{min2}. Define $v_n=|u_n|^2$ for simplicity. Then $\{v_n\} \subset \widehat{M}(\rho)$ is a minimizing sequence to the minimization problem
\begin{align} \label{min21}
e_{\infty}(\rho)=\inf_{u \in \widehat{M}(\rho)} \widehat{E}_{\infty}(v),
\end{align}
where 
$$
\widehat{M}(\rho):=\left\{u \in \widehat{\mathcal{M}}(\R^2) \cap L^1(\R^2) : v \geq 0, \int_{\R^2} v \,dx=\rho \right\},  \quad
\widehat{\mathcal{M}}(\R^2):= L^1(\R^2, |x|^2 \,dx) \cap L^{\sigma+1}(\R^2)
$$
and
$$
\widehat{E}_{\infty}(v):=\frac{1-\Omega^2}{2}\int_{\R^2}\left|x\right|^2 v \,dx +\frac{1}{\sigma+1}\int_{\R^2} v^{\sigma+1} \,dx.
$$
Since $e_{\infty}(\rho) \geq 0$, then $\{v_n\}$ is bounded in $L^1(\R^2, |x|^2 \,dx) \cap L^{\sigma+1}(\R^2) \cap L^1(\R^2)$. As a result, we have that, for any $R>0$,
\begin{align} \label{m0}
\int_{\R^2 \backslash B(0, R)} v_n \,dx \leq \frac{1}{R^2} \int_{\R^2 \backslash B(0, R)}  |x|^2 v_n \,dx \leq  \frac{C}{R^2}.
\end{align}
Moreover, by utilizing H\"older's inequality, we get that, for any Lebesgue measurable set $E \subset \R^2$ and $|E|<\delta$,
\begin{align} \label{m00}
\int_{E} v_n \,dx \leq \delta^{\frac{\sigma}{\sigma+1}} \left(\int_{E} v_n^{\sigma+1} \,dx\right)^{\frac{1}{\sigma+1}} \leq C \delta^{\frac{\sigma}{\sigma+1}}.
\end{align}
Therefore, by \cite[Theorem 4.30]{B}, we can conclude there exists a non-negative $v \in L^{\sigma+1}(\R^2) \cap L^1(\R^2)$ such that $v_n \wto v$ in $L^{\sigma+1}(\R^2) \cap L^1(\R^2)$ as $n \to \infty$. Let $\eta_R \in C^{\infty}_0(\R^2, [0,1])$ be a cut-off function such that $\eta_R(x)=1$ for $|x| \leq R$, $\eta_R(x)=0$ for $|x| \geq 2R$ and $0 \leq \eta_R(x) \leq 1$ for $R \leq |x| \leq 2R$. Therefore, by using \eqref{m0}, we get that, for any $R>0$,
\begin{align} \label{m01} 
\begin{split}
\rho=\lim_{n \to \infty} \int_{\R^2} v_n \,dx&=\lim_{n \to \infty}  \int_{\R^2}  v_n \eta_R \,dx +\lim_{n \to \infty}  \int_{\R^2}  v_n (1-\eta_R) \,dx \\
&=\int_{\R^2}  v \eta_R \,dx +\lim_{n \to \infty}  \int_{\R^2} v_n (1-\eta_R) \,dx.
\end{split}
\end{align}
Since $v \in L^1(\R^2)$, by taking the limit as $R \to +\infty$ in \eqref{m01} and applying \eqref{m0} along with dominated convergence theorem, then we obtain that $\|v\|_1=\rho$. 

Let $\{R_n\} \subset \R^+$ be such that $R_n \to +\infty$ as $n \to \infty$. Define $v_n:=v_{n,1} + v_{n, 2}$, where $v_{n,1}:=v_n \chi_{B(0, R_n)}$ and $v_{n,2}:=v_n \chi_{\R^2 \backslash B(0, R_n)}$. Observe that the function $\rho \mapsto e_{\infty}(\rho)$ is continuous on $[0, +\infty)$. Therefore, by employing \eqref{m0}, we get that
\begin{align*}
e_{\infty}(\rho)=\lim_{n \to \infty} \widehat{E}_{\infty}(v_n) &\geq \lim_{n \to \infty} \widehat{E}_{\infty}(v_{n,1})+\lim_{n \to \infty} \widehat{E}_{\infty}(v_{n,2}) \\
&\geq \lim_{n \to \infty} e_{\infty}(\|v_{n,1}\|_1)+\lim_{n \to \infty} e_{\infty}(\|v_{n,2}\|_1)=e_{\infty}(\|v_n\|_1)=e_{\infty}(\rho).
\end{align*}
This then gives that $\lim_{n \to \infty} \widehat{E}_{\infty}(v_{n,2})=0$ and
$$
\lim_{n \to \infty} \int_{\R^2 \backslash B(0, R_n)}  |x|^2 v_n \,dx=0.
$$
Let $\{\delta_n\} \subset \R^+$ be such that $\delta_n \to 0$ as $n \to \infty$. Let $\{E_n\} \subset \R^2$ be Lebesgue measurable sets and $|E_n|<\delta_n$. Define $v_n:=\widetilde{v}_{n,1} +\widetilde{v}_{n,2}$, where $\widetilde{v}_{n,1}:=v_n \chi_{E_n}$ and $\widetilde{v}_{n,2}:=v_n \chi_{\R^2 \backslash E_n}$. Similarly, by applying the continuity of $e_{\infty}$ on $[0, +\infty)$ and \eqref{m00}, we then have that
\begin{align*}
e_{\infty}(\rho)=\lim_{n \to \infty} \widehat{E}_{\infty}(v_n) &\geq \lim_{n \to \infty} \widehat{E}_{\infty}(\widetilde{v}_{n,1})+\lim_{n \to \infty} \widehat{E}_{\infty}(\widetilde{v}_{n,2}) \\
&\geq \lim_{n \to \infty} e_{\infty}(\|\widetilde{v}_{n,1}\|_1)+\lim_{n \to \infty} e_{\infty}(\|\widetilde{v}_{n,2}\|_1)=e_{\infty}(\|v\|_1)=e_{\infty}(\rho).
\end{align*}
This then implies that $\lim_{n \to \infty}\widehat{E}_{\infty}(\widetilde{v}_{n,1})=0$ and
\begin{align} \label{m000}
\lim_{n \to \infty} \int_{E_n}  |x|^2 v_n \,dx=0.
\end{align}
Let $E \subset \R^2$ be a $\mu$-measurable set and $\mu(E)<\delta$, where $\mu=|x|^2 \,dx$. Observe that
\begin{align*}
\int_{E} v_n \, d\mu &= \int_{E \cap B(0, r)}  v_n \,d \mu +\int_{E \cap (\R^2 \backslash B(0,r))}  v_n \,d \mu \leq \int_{B(0, r)}  |x|^2 v_n \,dx +\int_{E \cap (\R^2 \backslash B(0,r))} |x|^2 v_n \,dx. 
\end{align*}
On the other hand, since $\mu(E)<\delta$, then $|E \cap (\R^2 \backslash B(0,r))| < \frac{\delta}{r^2}$. It then follows from \eqref{m000} that, for any $\eps>0$, there exists $\delta>0$ such that, for any $\mu$-measurable set $E \subset \R^2$ and $\mu(E)<\delta$, 
$$
\int_{E} v_n \, d\mu \leq \int_{B(0, r)}  |x|^2 v_n \,dx +\int_{E \cap (\R^2 \backslash B(0,r))} |x|^2 v_n \,d<\eps.
$$
Accordingly, by adapting \cite [Theorem 4.30]{B}, we get that $v_n \wto v$ in $L^1(\R^2, |x|^2\,dx)$ as $n \to \infty$ and $v \in L^1(\R^2, |x|^2\,dx)$. Since $v \in \widehat{M}(\rho)$, by weakly lower semi-continuity of $\widehat{E}$, then 
\begin{align} \label{m02}
\widehat{E}(v) \leq \liminf_{n \to \infty} \widehat{E}(v_n)=e_{\infty}(\rho) \leq \widehat{E}(v).
\end{align}
It then indicates that $v \in \widehat{M}(\rho)$ is a minimizer to \eqref{min21}, which immediately leads to the existence of minimizers to \eqref{min2}. 
%As a consequence, we have established the existence of minimizers to \eqref{min2}. 
Moreover, by exploiting \eqref{m02} and Br\'ezis-Lieb’s lemma \cite[Lemma 1.32]{W}, we can obtain that $v_n \to v$ in $L^{\sigma+1}(\R^2) \cap L^1(\R^2)$ as $n \to \infty$. This then implies that $\{u_n\} \subset M(\rho)$ is compact in $L^{2\sigma+2}(\R^2) \cap L^2(\R^2)$.

Let $u_1 \in M(\rho_1)$ and $u_2 \in M(\rho_2)$ be minimizers to \eqref{min2} with $E_{\infty}(u_1)=e_{\infty}(\rho_1)$ and $E_{\infty}(u_2)=e_{\infty}(\rho_2)$, respectively. It then follows that
$$
e_{\infty}\left(\frac{\rho_1+\rho_2}{2}\right) \leq E_{\infty} \left(\sqrt{\frac{|u_1|^2+|u_2|^2}{2}}\right) \leq \frac{E_{\infty}(u_1)+ E_{\infty}(u_2)}{2}=\frac{e_{\infty}(\rho_1) +e_{\infty}(\rho_2)}{2},
$$
where we used the fact that the function $t \mapsto t^p$ is convex on $[0, +\infty)$ for any $p>1$.
This indicates that $e_{\infty}$ is convex on $[0, +\infty)$. It then shows that \eqref{min2} has a unique minimizer up to phases.

Let $u \in M(\rho)$ be a minimizer to \eqref{min2}. It is clear that $|u| \in M(\rho)$ is also a minimizer to \eqref{min2}. Therefore, without restriction, we may assume that any minimizer to \eqref{min2} is non-negative.  Let $u^*$ denote the symmetric-decreasing rearrangement of $u$. It then follows from \cite[Lemma 2.7]{LW} and \cite[Section 3.3]{LL} that $E_{\infty}(u^*)=e_{\infty}(\rho)$. This then gives rise to
$$
\int_{\R^2} |x|^2 |u^*|^2 \,dx=\int_{\R^2} |x|^2 |u|^2 \,dx.
$$
Consequently, we get that $u=u^*$ is radially symmetric and decreasing in the radial direction. This completes the proof.
%It then follows that
%$$
%\lim_{k \to \infty}\int_{\R^2}|v_{\eps_k, \rho}|^2 \eta \,dx=\int_{\R^2}\widetilde{v}_{\infty, \rho}\eta \,dx.
%$$
\end{proof}

%With the help of Lemmas \ref{energyest3} and \ref{existencetf}, we are now ready to present the proof of Theorem \ref{blimit4}.

\begin{proof} [Proof of Theorem \ref{blimit4}] Define
\begin{align} \label{defvtf}
v_{\eps, \rho}(x):=\eps^{\frac{1}{2\sigma+2}} u_{\eps, \rho}\left(\eps^{\frac{1}{2\sigma+2}} x\right):=\widetilde{v}_{\eps, \rho_c}(x)e^{\textnormal{i} \theta_{\eps, \rho_c}},
\end{align}
where $\theta_{\eps, \rho_c} \in [0, 2 \pi)$ is a proper constant such that 
\begin{align*}
\left\|v_{\eps, \rho}-u^{TF}\right\|_2=\inf_{\theta \in [0, 2 \pi)} \left\|\widetilde{v}_{\eps, \rho}e^{\textnormal{i} \theta}-u^{TF}\right\|_2.
\end{align*}
Let us write $v_{\eps, \rho}=R_{\eps, \rho}+\textnormal{i} I_{\eps, \rho}$, where $R_{\eps, \rho}$ and $I_{\eps, \rho}$ respectively denote the real part and imaginary part of $v_{\eps, \rho}$. Clearly, there holds that
\begin{align} \label{p1000} 
\int_{\R^2} Q I_{\eps, \rho} \,dx=0.
\end{align}
It is simple to calculate that
\begin{align*}
E_{\eps}(u_{\eps, \rho})&=\frac{\eps^{-\frac{1}{\sigma+1}}}{2} \int_{\R^2} |\nabla v_{\eps, \rho}|^2\,dx+\frac{\eps^{\frac{1}{\sigma+1}}}{2}\int_{\R^2}\left|x\right|^2|v_{\eps, \rho}|^2 \,dx -\Omega\int_{\R^2} \overline{v}_{\eps, \rho} L_z v_{\eps, \rho} \,dx\\
& \quad+\frac{\eps^{\frac{1}{\sigma+1}}}{\sigma+1}\int_{\R^2} |v_{\eps, \rho}|^{2\sigma+2} \,dx-\frac{\eps^{-\frac{1}{\sigma+1}}}{2} \int_{\R^2}|v_{\eps, \rho}|^4\,dx=:\eps^{\frac{1}{\sigma+1}} \widetilde{E}_{\eps}(v_{\eps, \rho}),
\end{align*}
where
\begin{align*}
\widetilde{E}_{\eps}(u):=&\frac{\eps^{-\frac{2}{\sigma+1}}}{2} \int_{\R^2} |\nabla u|^2\,dx+\frac{1}{2}\int_{\R^2}\left|x\right|^2|u|^2 \,dx -\eps^{-\frac{1}{\sigma+1}} \Omega\int_{\R^2} \overline u L_z u  \,dx\\
& \quad +\frac{1}{\sigma+1}\int_{\R^2} |u|^{2\sigma+2} \,dx-\frac{\eps^{-\frac{2}{\sigma+1}}}{2} \int_{\R^2}|u|^4\,dx.
\end{align*}
Since $u_{\eps, \rho} \in S(\rho)$ is a minimizer to \eqref{min}, by \eqref{defvtf}, then $v_{\eps, \rho} \in S(\rho)$ is a minimizer to the minimization problem
\begin{align} \label{min1}
\widetilde{e}_{\eps}(\rho):=\inf_{u \in S(\rho)} \widetilde{E}_{\eps}(u).
\end{align}
Observe that
$$
\int_{\R^2}|\nabla u|^2 \,dx-2\Omega \eps^{\frac{1}{\sigma+1}} \int_{\R^2} \overline{u} L_z u \,dx=\int_{\R^2}\big|\big(\nabla -\textnormal{i} \, \eps^{\frac{1}{\sigma+1}} \Omega x^{\bot}\big) u\big|^2 \,dx -\eps^{\frac{2}{\sigma+1}}\Omega^2\int_{\R^2} |x|^2 |u|^2 \,dx.
$$
Therefore, we are able to write $\widetilde{E}_{\eps}$ as
\begin{align} \label{tf2}
\begin{split}
\widetilde{E}_{\eps}(u)&=\frac{\eps^{-\frac{2}{\sigma+1}}}{2}\int_{\R^2}\big|\big(\nabla -\textnormal{i} \, \eps^{\frac{1}{\sigma+1}} \Omega x^{\bot}\big) u\big|^2 \,dx +\frac{1-\Omega^2}{2}\int_{\R^2}\left|x\right|^2|u|^2 \,dx\\
& \quad  +\frac{1}{\sigma+1}\int_{\R^2} |u|^{2\sigma+2} \,dx-\frac{\eps^{-\frac{2}{\sigma+1}}}{2} \int_{\R^2}|u|^4\,dx \\
&>\frac{1-\Omega^2}{2}\int_{\R^2}\left|x\right|^2|u|^2 \,dx+\frac{1}{\sigma+1}\int_{\R^2} |u|^{2\sigma+2} \,dx-\frac{\eps^{-\frac{2}{\sigma+1}}}{2} \int_{\R^2}|u|^4\,dx.
\end{split}
\end{align}
%Since $\rho=\rho_c$, by \eqref{gn} and the well-known diamagnetic inequality (see \cite[Theorem 7.21]{LL}), we derive that
It follows from \eqref{limit0}, \eqref{less61} and \eqref{defvtf} that
\begin{align} \label{tf3}
\lim_{\eps \to +\infty} \eps^{-\frac{2}{\sigma+1}}\int_{\R^2}|v_{\eps, \rho}|^4\,dx=\lim_{\eps \to +\infty}\eps^{-\frac{1}{\sigma+1}}\int_{\R^2}|u_{\eps, \rho}|^4\,dx=0.
\end{align}
%\begin{align*}
%\widetilde{E}_{\eps}(u) & \geq \frac{1-\Omega^2}{2}\int_{\R^2}\left|x\right|^2|u|^2 \,dx +\frac{1}{\sigma+1}\int_{\R^2} |u|^{2\sigma+2} \,dx.
%\end{align*}
At this moment, invoking \eqref{tf2} and \eqref{tf3} along with the fact that $u^{TF} \in M(\rho)$ is a minimizer to \eqref{min2}, we then obtain that
\begin{align} \label{th40}
\lim_{\eps \to +\infty} \widetilde{E}_{\eps}(v_{\eps, \rho}) \geq E_{\infty}(u^{TF}).
\end{align}
On the other hand, since $u^{TF} \in \mathcal{H}^1$ when $0<\sigma<1$, then we find that
\begin{align} \label{tf4}
\lim_{\eps \to +\infty} \widetilde{E}_{\eps}(v_{\eps, \rho}) \leq \lim_{\eps \to +\infty} \widetilde{E}_{\eps}(u^{TF})=E_{\infty}(u^{TF}).
\end{align}
While $\sigma \geq 1$, then $|\nabla u^{TF}| \not \in L^2(\R^2)$, namely $u^{TF} \not\in \mathcal{H}^1$. In this situation, inspired by \cite{LW}, we shall make use of approximation arguments. Let $\eta \in C^{\infty}_0(\R^2)$ be a smooth non-negative function such that $\mbox{supp} \, \eta \subset \overline{B(0, 1)}$. Define $\eta_n:=n^{-1} \eta(n^{-1} \cdot)$ and $u^{TF}_n:=\eta_n * u^{TF}$. It then follows that $u^{TF}_n \in \mathcal{H}^1$ and $u^{TF}_n \to u^{TF}$ in $L^2(\R^2, |x|^2\,dx) \cap L^p(\R^2)$ as $n \to \infty$ for any $2 \leq p \leq 2 \sigma+2$ by dominated convergence theorem. Moreover, by Young's inequality (see \cite[Theorem 4.15]{B}), we have that $\|\nabla u^{TF}_n\|_2=\|(\nabla \eta_n) * u^{TF}\|_2 \leq \|\nabla \eta_n\|_1\|u^{TF}\|_2$. This then infers that $\lim_{n \to \infty}\|\nabla u^{TF}_n\|_2=0$. Notice that the function $ \rho \mapsto \widetilde{e}_{\eps}$ is continuous on $[0, +\infty)$. Hence, we get that
%for any $\eps>0$, there exists $u^{TF}_n \in \mathcal{H}^1$ such that
$$
\widetilde{E}_{\eps}(v_{\eps, \rho})=\widetilde{e}_{\eps}(\rho) =\lim_{n \to \infty} \widetilde{e}_{\eps}\big(\|u^{TF}_n\|_2^2\big) \leq \lim_{n \to \infty} \widetilde{E}_{\eps}(u^{TF}_n)=E_{\infty}(u^{TF})-\frac{\eps^{-\frac{2}{\sigma+1}}}{2} \int_{\R^2}|u_{TF}|^4\,dx<E_{\infty}(u^{TF}).
$$
Therefore, we conclude that \eqref{tf4} remains valid for $\sigma \geq 1$.
%$$
%\lim_{n \to \infty} e_{\infty}\big(\|u^{TF}_n\|_2^2\big) = e_{\infty}(\rho) \leq E_{\infty}(u^{TF}).
%$$
Consequently, by \eqref{th40} and \eqref{tf4}, we arrive at
\begin{align} \label{tm1}
\lim_{\eps \to +\infty} \widetilde{E}_{\eps}(v_{\eps, \rho}) =E_{\infty}(u^{TF}).
\end{align}
Invoking \eqref{tf2}, \eqref{tf3} and \eqref{tm1}, we then get that
$$
\lim_{\eps \to +\infty} \eps^{-\frac{2}{\sigma+1}}\int_{\R^2}\big|\big(\nabla -\textnormal{i} \, \eps^{\frac{1}{\sigma+1}} \Omega x^{\bot}\big) v_{\eps,\rho}\big|^2 \,dx=0.
$$
Therefore,  applying \eqref{tf2} and \eqref{tm1}, we have that $\lim_{\eps \to +\infty} E_{\infty}(v_{\eps, \rho})=e_{\infty}(\rho)$. This clearly means that $\{v_{\eps, \rho}\} \subset M(\rho)$ is a minimizing sequence to \eqref{min2}. Since any minimizing sequence to \eqref{min2} is compact in $L^2(\R^2) \cap L^{2\sigma+2}(\R^2)$ and \eqref{min2} possesses a unique minimizer up to phases by Lemma \ref{existencetf}, then there exist a sequence $\{\eps_k\} \subset \R^+$ satisfying $\eps_k \to +\infty$ as $k \to \infty$ and $\theta \in [0, 2 \pi)$ such that $v_{\eps, \rho_c} \to e^{\textnormal{i}\theta}  u^{TF}$ in $L^2(\R^2) \cap L^{2\sigma+2}(\R^2)$ as $\eps \to +\infty$. Invoking \eqref{p1000} and arguing as the proof of Theorem \ref{blimit2}, we are able to conclude that $\theta=0$. This completes the proof.
%We now claim that
%$$
%\lim_{\eps \to \infty} \eps^{-\frac{1}{\sigma+1}} \int_{\R^2} \overline{v}_{\eps, \rho} L_z v_{\eps, \rho} \,dx=0.
%$$
%If not, then we assume that there exists a sequence $\{\eps_k\} \subset \R$ such that $\eps_k \to \infty$ as $k \to \infty$ such that
%$$
%\lim_{k \to \infty}\eps_k^{-\frac{1}{\sigma+1}} \int_{\R^2} \overline{v}_{\eps_k, \rho} L_z v_{\eps_k, \rho} \,dx<0.
%$$
%Note that
%$$
%\lim_{k \to \infty} \widetilde{E}_{\eps_k}(v_{\eps_k, \rho})>\lim_{\eps_k \to \infty} E_{\infty}(v_{\eps_k, \rho})) \geq E_{\infty}(P). 
%$$
%This is impossible. Let us assume that
%$$
%\lim_{k \to \infty}\eps_k^{-\frac{1}{\sigma+1}} \int_{\R^2} \overline{v}_{\eps_k, \rho} L_z v_{\eps_k, \rho} \,dx>0.
%$$
%Observe that
%$$
%E_{\infty}(P) \leq  \lim_{k \to \infty} E_{\infty}(v_{\eps_k, \rho})) \leq \lim_{k \to \infty} \left(\widetilde{E}_{\eps}(v_{\eps_k, \rho})) + \eps_k^{-\frac{1}{\sigma+1}} \int_{\R^2} \overline{v}_{\eps_k, \rho} L_z v_{\eps_k, \rho} \,dx \right).
%$$
\end{proof}

Finally, we are about to demonstrate asymptotic behavior of ground states to \eqref{equ}-\eqref{mass} for $\Omega=1$ as $\eps \to 0^+$.

\begin{proof} [Proof of Theorem \ref{blimit5}]
First, we shall verify the existence of minimizers to \eqref{min01} for any $0<\rho<\rho_c$. It follows from \eqref{mgn} that $E_0$ is bounded from below. In addition, arguing as the proof of Theorem \ref{cexistence}, we can conclude that vanishing and dichotomy do not occur. At this point, by exploiting the well-known concentration compactness principle in \cite{Li1}, we then attain the compactness of any minimizing sequence to \eqref{min01} in $\mathcal{H}_1$. This readily shows the existence of minimizers to \eqref{min01}. Let $v_{0, \rho} \in \mathcal{S}(\rho)$ be a minimizer to \eqref{min01}. Accordingly, we get that
$$
e_{0}(\rho) \leq e_{\eps}(\rho) \leq E_{\eps}(v_{0, \rho})=e_{0}(\rho) +\frac{\eps}{\sigma+1} \int_{\R^2} |v_{0,\rho}|^{2\sigma+2} \,dx.
$$
It then follows that
\begin{align} \label{limit011} 
\lim_{\eps \to 0^+}e_{\eps}(\rho) = e_{0}(\rho).
\end{align}
%On the other hand, applying \eqref{mgn}, we have that
%$$
%e_{\eps}(\rho)=E_{\eps}(u_{\eps, \rho}) \geq \frac{1}{2} \left(1-\frac{\rho}{\rho_c}\right) \int_{\R^2}\left|\nabla u_{\eps, \rho} \right|^2 \,dx+ \frac{\eps}{\sigma+1} \int_{\R^2} |u_{\eps, \rho}|^{2\sigma+2} \,dx.
%$$
This jointly with \eqref{mgn} implies that $\{u_{\eps, \rho}\}$ is bounded in $\mathcal{H}_1$ for any $\eps>0$ small enough. As a consequence, by applying \cite[Lemma 2.3]{D}, we get that $\{u_{\eps, \rho}\}$ is bounded in $L^{2\sigma+2}(\R^2)$ for any $\eps>0$ small enough. Noting that
$$
e_{\eps}(\rho)=E_{\eps}(u_{\eps, \rho})=E_{0}(u_{\eps, \rho}) +\frac{\eps}{\sigma+1} \int_{\R^2} |u_{\eps, \rho}|^{2\sigma+2} \,dx,
$$
we then conclude from \eqref{limit011} that 
$$
\lim_{\eps \to 0^+} e_{\eps}(\rho)=\lim_{\eps \to 0^+}E_{\eps}(u_{\eps, \rho})=e_{0}(\rho).
$$
Therefore, we obtain that $\{u_{\eps, \rho}\} \subset \mathcal{S}(\rho)$ is a minimizing sequence to \eqref{min01}. 
%As previously, by the concentration compactness principle in \cite{Li1}, 
It then follows that $\{u_{\eps, \rho}\}$ is compact in $\mathcal{H}_1$. Thus, there exists a sequence $\{\eps_k\} \subset \R^+$ satisfying $\eps_k \to 0$ as $k \to \infty$ such that $u_{\eps_k, \rho} \to u_{0, \rho}$ in $\mathcal{H}_1$ as $k \to \infty$, where $u_0 \in \mathcal{S}(\rho)$ is a minimizer to \eqref{min01}.

Next, we are gong to verify that $|u_{\eps_k, \rho}| \to |u_{0, \rho}|$ in $L^{\infty}(\R^2)$ as $k \to \infty$ up to a subsequence. Since $u_{\eps, \rho} \in \mathcal{S}(\rho)$ is a minimizer to \eqref{minn}, then there exists ${\omega}_{\eps, \rho} \in \R$ such that
\begin{align} \label{equvvv}
-\frac 12 \left(\nabla - \textnormal{i} x^{\bot}\right)^2 u_{\eps, \rho} + \omega_{\eps, \rho} u_{\eps, \rho}+ \eps |u_{\eps, \rho}|^{2\sigma} u_{\eps, \rho}=|u_{\eps, \rho}|^2 u_{\eps, \rho} \quad \mbox{in} \,\,\, \R^2,
\end{align}
where
\begin{align} \label{defom111}
{\omega}_{\eps, \rho}:=\int_{\R^2}|u_{\eps, \rho}|^4 \,dx-\frac 12 \int_{\R^2} \left|(\nabla- \textnormal{i} x^{\bot}) u_{\eps, \rho}\right|^2  \,dx-\eps \int_{\R^2} |u_{\eps, \rho}|^{2\sigma+2} \,dx.
\end{align}
Let us rewrite \eqref{equvvv} as 
\begin{align} \label{equvvP}
-\left(\nabla - \textnormal{i} x^{\bot}\right)^2 u_{\eps, \rho}=P_{\eps, \rho}(x)  \quad \mbox{in} \,\,\, \R^2,
\end{align}
where
$$
P_{\eps, \rho}(x):=2|u_{\eps, \rho}|^2 u_{\eps, \rho}-2\eps |u_{\eps, \rho}|^{2\sigma} u_{\eps, \rho}-2{\omega}_{\eps, \rho} u_{\eps, \rho}.
$$
Noting that $\{u_{\eps, \rho}\}$ is bounded in $\mathcal{H}_1$ for any $\eps>0$ small enough, we then get that $\{\omega_{\eps, \rho}\}$ is bounded in $\R$. It follows from the interior estimates of solutions to \eqref{equvvP} (see \cite[Theorem 4.1]{LP}) that
\begin{align} \label{mbdd}
\hspace{-1.5cm}
\sum_{j,k=1}^2\int_{B(0, R)} \left|(\partial_j- \textnormal{i} A_j)(\partial_k- \textnormal{i} A_k) u_{\eps, \rho}\right|^2  \,dx \leq C \left(\int_{B(0, 2R)} |P_{\eps, \rho}|^2 \,dx + \int_{B(0, 2R)} |u_{\eps, \rho}|^2 \,dx\right), \,\,\,
\end{align}
where $A:=x^{\bot}$ and $C>0$ is a constant independent of $R>0$. Thanks to the classical diamagnetic inequality (see \cite[Theorem 7.21]{LL}) and \eqref{mbdd}, we then have that $\|\nabla |u_{\eps, \rho}|\|_{H^1(B(0, R))} \leq C$. This then infers that $\||u_{\eps, \rho}|\|_{H^2(B(0, R))} \leq C$. As a consequence, by Sobolev's embedding theorem, we know that $\||u_{\eps, \rho}|\|_{C^{0, \nu}(B(0, R))} \leq C$ for any $0<\mu<1$, where $C>0$ is a constant independent of $R>0$. Thereby, we have that $\{|u_{\eps, \rho}|\}$ is compact in $L^{\infty}(\R^2)$. Accordingly, we get that $|u_{\eps_k, \rho}| \to |u_{0, \rho}|$ in $L^{\infty}(\R^2)$ as $k \to \infty$ up to a subsequence. 

Finally, we are going to demonstrate that $u_{\eps_k, \rho} \to u_{0, \rho}$ in $L^{\infty}(\R^2)$ as $k \to \infty$ up to a subsequence. Since $u_{0, \rho} \in \mathcal{S}(\rho)$ is a minimizer to \eqref{min01}, then there exists ${\omega}_{0, \rho} \in \R$ such that
\begin{align} \label{equvvv1}
-\frac 12 \left(\nabla - \textnormal{i} x^{\bot}\right)^2 u_{0, \rho} + \omega_{0, \rho} u_{0, \rho}=|u_{0, \rho}|^2 u_{0, \rho} \quad \mbox{in} \,\,\, \R^2,
\end{align}
where
\begin{align} \label{defom0}
{\omega}_{0, \rho}:=\int_{\R^2}|u_{0, \rho}|^4 \,dx-\frac 12 \int_{\R^2} \left|(\nabla- \textnormal{i} x^{\bot}) u_{0, \rho}\right|^2  \,dx.
%=-E_{0}(u_{0, \rho})+\frac 12 \int_{\R^2}|u_{0, \rho}|^4 \,dx.
\end{align}
By exploiting \eqref{minequ} and \eqref{equvvv1}, we know that $\omega_{0, \rho}>-1$. On the other hand, since $0<\rho < \frac{\rho_c}{2}$, by adopting \eqref{mgn} and \eqref{defom0}, then we find that $\omega_{0, \rho} < 0$. Thereby, we conclude that $-1<\omega_{0, \rho} < 0$. Hence, by invoking \cite[Theorem 1.3]{SS}, we get that $u_{0, \rho}$ decays exponentially at infinity. Noting that $u_{\eps_k, \rho} \to u_{0, \rho}$ in $\mathcal{H}_1$ as $k \to \infty$, by \eqref{defom111} and \eqref{defom0}, we then have that $\lim_{k \to \infty} \omega_{\eps_k, \rho} =\omega_{0, \rho}$. This then gives that $-1<\omega_{\eps_k, \rho}<0$ for any $k \in \N^+$ large enough. In addition, by adapting the interior estimates of solutions to \eqref{equvvP} (see \cite[Theorem 4.1]{LP}) and Sobolev's embedding theorem,
%noting that $|u_{\eps_k, \rho}| \to |u_{0, \rho}|$ in $L^{\infty}(\R^2)$ as $k \to \infty$ and $u_{0, \rho}$ decays exponentially at infinity, 
we can obtain that $u_{\eps_k, \rho}$ decays at infinity. In the sequel, we shall always assume that $k \in \N^+$ large enough for simplicity. Therefore, by utilizing \cite[Theorem 1.3]{SS}, we derive that $u_{\eps_k, \rho}$ decays exponentially at infinity. As a consequence, we get that $u_{\eps_k, \rho} \in L^2(\R^2, |x|^2\,dx)$. Let us write the equation satisfied by $u_{\eps_k, \rho}$ as
\begin{align} \label{equuesp}
\hspace{-1.25cm}
-\frac 12 (\Delta + |x|^2) u_{\eps_k, \rho} + \textnormal{i} \left(x^{\bot} \cdot \nabla u_{\eps_k, \rho}\right)+\omega_{\eps_k, \rho} u_{\eps_k, \rho}+ \eps |u_{\eps_k, \rho}|^{2\sigma} u_{\eps_k, \rho}=|u_{\eps_k, \rho}|^2 u_{\eps_k, \rho}  \quad \mbox{in} \,\,\, \R^2.
\end{align}
Observe that
$$
\left|\int_{\R^2}\left(x^{\bot} \cdot \nabla u_{\eps_k, \rho}\right) \overline{u}_{\eps, \rho} \,dx \right| \leq \frac 14 \int_{\R^2} |\nabla u_{\eps, \rho}|^2 \,dx +\int_{\R^2} |x|^2 |u_{\eps, \rho}|^2 \,dx.
$$
Hence, by testing \eqref{equuesp} with $\overline{u}_{\eps, \rho}$, we are able to conclude that $|\nabla u_{\eps_k, \rho}| \in L^2(\R^2)$. It then follows that $u_{\eps_k, \rho} \in \mathcal{H}^1$. Now, arguing as the proof of Theorem \ref{blimit1}, we then have that $u_{\eps_k, \rho} \to u_{0, \rho}$ in $L^{\infty}(B(0, R))$ as $k \to \infty$ up to a subsequence. Moreover, by applying De Giorgi-Nash-Moser theory \cite[Theorem 4.1]{HL}, we can derive that $u_{\eps_k, \rho}$ decays at infinity uniformly on $k$. Therefore, we get that $u_{\eps_k, \rho} \to u_{0, \rho}$ in $L^{\infty}(\R^2)$ as $k \to \infty$. This completes the proof.
\end{proof}


\begin{thebibliography}{99}

%\bibitem{AF} {R.A. Adams, J.J.F. Fournier:}  {\it Sobolev spaces}, 2nd edn. Academic Press, New York (2003).

\bibitem {ARVK}{J.R. Abo-Shaeer, C. Raman, J.M. Vogels, W. Ketterle:} {\it Observation of vortex lattices in Bose–Einstein condensate}, Science 292 (2001) 476.

\bibitem{A} {A. Aftalion:} {\it Vortex patterns in Bose Einstein condensates}. In Perspectives in nonlinear partial differential equations, pp. 1-18, Contemp. Math. 446, American Mathematical Society, Providence, RI, (2007).

\bibitem{AE} {M.H. Anderson, J.R. Ensher, M.R. Matthews, C.E. Wieman, E. A. Cornell:} {\it Observation of Bose-Einstein condensation in a dilute atomic vapor}, Science 269 (1995) 198-201.

\bibitem{ANS} {J. Arbunich, I. Nenciu, C. Sparber:} {\it Stability and instability properties of rotating Bose-Einstein condensates}, Lett. Math. Phys. 109 (2019) 1415-1432.

\bibitem{BC} {W. Bao, Y. Cai:} {\it Ground states of two-component Bose-Einstein condensates with an internal atomic Josephson junction}, East Asia J. Appl. Math. 1 (2011) 49-81.

\bibitem{BP} {G. Baym C. J. Pethick:} {\it Ground-state properties of magnetically trapped Bose-condensed Rubidium gas}, Phys. Rev. Lett. 76 (1996) 6-9.

\bibitem{BDZ} {I. Bloch, J. Dalibard, W. Zwerger:} {\it Many-body physics with ultracold gases}, Rev. Mod. Phys. 80 (2008) 885-964.

\bibitem{BSH} {C.C. Bradley, C.A. Sackett,  R.G. Hulet:} {\it Bose–Einstein condensation of lithium: observation of limited condensate number},  Phys. Rev. Lett. 78 (1997) 985.

\bibitem{BSTH} {C.C. Bradley, C. A. Sackett, J. J. Tollett, R. G. Hulet:} {\it Evidence of Bose-Einstein condensation in an atomic gas with attractive interactions}, Phys. Rev. Lett. 75 (1995) 1687.

\bibitem{B} {H. Brezis:} {\it Functional Analysis, Sobolev Spaces and Partial Differential Equations}, Springer, (2010).

\bibitem{CC} {L.D. Carr, C.W. Clark:} {\it Vortices in attractive Bose-Einstein condensates in two dimensions}, Phys. Rev. Lett. 97 (2006) 010403.

\bibitem{Ca} {T. Cazenave:} {\it Semilinear Sch\"odinger Equations}, Amer. Math. Soc., Providence, RI, (2003).

\bibitem{C} {N.R. Cooper:} {\it Rapidly rotating atomic gases}, Adv. in Physics 57 (2008) 539-616.

\bibitem{CW} {E.A. Cornell, C.E. Wieman:} {\it Bose-Einstein condensation in a dilute gas, the first 70 years
and some recent experiments}, Rev. Mod. Phys. 74 (2002) 875–893.

\bibitem{CD} {M. Correggi, D. Dimonte:} {\it On the third critical speed for rotating Bose-Einstein condensates}, J. Math. Phys. 57 (2016) 071901.

\bibitem{CPRY} {M. Correggi, F. Pinsker, N. Rougerie, J. Yngvason:} {\it Rotating superfluids in anharmonic
traps: From vortex lattices to giant vortices}, Phys. Rev. A, 84 (2011) 053614.

\bibitem{CPRY1} {M. Correggi, F. Pinsker, N. Rougerie, J. Yngvason:} {\it Critical rotational speeds for superfluids in homogeneous traps}, J. Math. Phys. 53 (2012) 095203.

\bibitem {CR} {M. Correggi, N. Rougerie:}  {\it Boundary behavior of the Ginzburg-Landau order parameter in the surface superconductivity regime}, Arch. Ration. Mech. Anal. 219 (2016) 553-606.

\bibitem {CRY} {M. Correggi, N. Rougerie, J. Yngvason:} {\it The transition to agiant vortex phase in a fast rotating Bose-Einstein condensate}, Comm. Math. Phys. 303 (2011) 451-508.

\bibitem {DGPS} {F. Dalfovo, S. Giorgini, L.P. Pitaevskii, S. Stringari:} {\it Theory of Bose-Einstein condensation in trapped gases}, Rev. Mod. Phys. 71 (1999) 463-512.

\bibitem{DGJO} {J. Dalibard, F. Gerbier, G. Juzeliūnas, P. \"{O}hberg:} {\it Artificial gauge potentials for neutral atoms}, Rev. Mod. Phys. 83 (2011) 1523-1543.

\bibitem{DM} {K.B. Davis, M.O. Mewes, M.R. Andrews, N.J. van Druten, D.S. Durfee, D.M. Kurn, W. Ketterle:} {\it  Bose-Einstein condensation in a gas of sodium atoms}, Phys. Rev. Lett. 75 (1995) 3369.

\bibitem{D} {V.D. Dinh:} {\it Existence and stability of standing waves for nonlinear Schr\"odinger equations with a critical rotational speed}, Lett. Math. Phys. 112 (2022) Paper No. 53, 36 pp.

\bibitem{DNR} {V.D. Dinh, D.-T. Nguyen, N. Rougerie:} {\it Blowup of two-dimensional attractive Bose–Einstein condensates at the critical rotational speed}, Ann. Inst. H. Poincar\'e Anal. Non Lin\'eaire 41 (2024) 1055-1081.

\bibitem{EL} {M.J. Esteban, P.-L. Lions:} {\it Stationary solutions of nonlinear Schr\"odinger equations with an external magnetic field. In: Partial Differential Equations and the Calculus of Variations}, vol. I, Progr. Nonlinear
Differential Equations Appl., vol. 1, pp. 401-449, Birkh\"auser Boston, Boston (1989).

\bibitem{F} {A.L. Fetter:} {\it Rotating trapped Bose-Einstein condensates}, Rev. Mod. Phys. 81 (2009) 647-691.

\bibitem{G} {E. Gagliardo:} {\it Ulteriori proprieta di alcune classi di funzioni in piu variabili}, Ricerche Mat. 8
(1959) 24-51.

\bibitem{GT} {D. Gilbarg, N.S. Trudinger:} {\it Elliptic Partial Differential Equations of Second Order}, Springer, New York, 1997.

\bibitem{GS} {T. Gou, X. Shen:} {\it Nonlinear bound states with prescribed angular momentum in the mass supercritical regime},  J. Differential Equations 453 (2026) 113796, 24 pp.

\bibitem{GLY} {Y. Guo, Y. Luo, W. Yang:} {\it The nonexistence of vortices for rotating Bose–Einstein Condensates with attractive interactions}, Arch. Rational Mech. Anal. 238 (2020) 1231-1281.
 
\bibitem{GS} {Y. Guo, R. Seiringer:} {\it On the mass concentration for Bose-Einstein condensates
with attractive interactions}, Lett. Math. Phys. 104 (2014) 141-156.

\bibitem{HL} {Q. Han, F. Lin:} {\it Elliptic Partial Differential Equations}, Courant Lecture Note in
Math. 1, Courant Institute of Mathematical Science/AMS, New York, (2011).

\bibitem{HHL} {C. Hao, L. Hsiao, H. Li:} {\it Global well posedness for the Gross-Pitaevskii equation with an angular momentum rotational term}, Math. Methods Appl. Sci. 31 (2008) 655-664.

\bibitem{HK} {T. Hmidi, S. Keraani:} {\it Blowup theory for the critical nonlinear Schr\"odinger equations revisited}, Int. Math. Res. Not., 46 (2005) 2815-2828.

\bibitem{HMDBB} {C. Huepe, S. Metens, G. Dewel, P. Borckmans, M.E. Brachet:} {\it Decay rates
in attractive Bose–Einstein condensates}, Phys. Rev. Lett. 82 (1999) 1616-1619.

\bibitem {IM} {R. Ignat, V. Millot:} {\it The critical velocity for vortex existence in a two-dimensional rotating Bose-Einstein condensate}, J. Funct. Anal. 233 (2006) 260-306.

\bibitem{KMS} {Y. Kagan, A.E. Muryshev, G.V. Shlyapnikov:} {\it Collapse and Bose-Einstein condensation in a trapped Bose gas with nagative scattering length}, Phys. Rev. Lett. 81 (1998) 933-937.

\bibitem{K} {W. Ketterle:} {\it When atoms behave as waves: Bose-Einstein condensation and the atom laser}, Rev. Mod. Phys. 74 (2002) 1131-1151.

\bibitem{K} {M.K. Kwong:} {\it Uniqueness of positive solutions of $\Delta u-u+u^p=0$ in $\R^N$}, Arch. Ration. Mech. Anal. 105 (1989) 243-266.

\bibitem {LNR} {M. Lewin, P.T. Nam, N. Rougerie:} {\it Blow-up profile of rotating 2D focusing Bose gases}. In: Cadamuro, D., Duell, M., Dybalski, W., Simonella, S. (eds.) Macroscopic Limits of Quantum Systems, Springer Proceedings in Mathematics $\&$ Statistics, vol. 270, (2018).

\bibitem{LW} {D. Li, Q. Wang:} :{\it Perturbation limiting behaviors of normalized ground states to focusing mass-critical Hartree equations with local repulsion}, Calc. Var. Partial Differential Equations 63 (2024), Paper No. 161, 42 pp.

\bibitem{LL} {E.H. Lieb,  M. Loss:} {\it Analysis, Graduate Studies in Mathematics}, vol. 14, 2nd edn. Amer. Math. Soc, Providence, RI 2001.

\bibitem{Li1} {P.-L. Lions:} {\it The concentration compactness principle in the calculus of variations. The locally compactcase, part I}, Ann. Inst. H. Poincar\'e Anal. Non Lin\'eaire 1 (1984) 109-145.

\bibitem{LP} {K. Lu, X.B. Pan:} {\it Eigenvalue problem of Ginzburg-Landau operator in bounded domains}, J. Math. Phys. 40 (1999) 2647-2670.

\bibitem{LCS} {E. Lundh, A. Collin, K.-A. Suominen:} {\it Rotational states of Bose gases with attractive interactions in anharmonic traps}, Phys. Rev. Lett. 92 (2004) 070401.

\bibitem{LY} {X. Luo, T. Yang:} {\it Multiplicity, asymptotics and stability of standing waves for nonlinear Schr\"odinger equation with rotation}, J. Differential Equations 304 (2021) 326-347.

\bibitem{NSC} {I. Nenciu, X. Shen, C. Sparber:} {\it Nonlinear bound states with prescribed angular momentum}, Calc. Var. Partial Differential Equations 63 (2024) Paper No. 1, 17 pp.

\bibitem{NG} {D.-T. Nguyen, N. Rougerie} {\it Erratum-addendum to Thomas-Fermi profile of a fast rotating Bose-Einstein condensate}, Pure Appl. Anal. 7 (2025) 243-249.

\bibitem{NG1} {D.-T. Nguyen, N. Rougerie} {\it Thomas-Fermi profile of a fast rotating Bose-Einstein condensate}, Pure Appl. Anal. 4 (2022) 535-569.

\bibitem{N} {L. Nirenberg:} {\it On elliptic partial differential equations}, Ann. Scuola Norm. Sup. Pisa Cl. Sci. 13 (1959) 115-162.

\bibitem{PS} {C. Pethick, H. Smith:} {\it Bose–Einstein condensation in dilute gases}, Cambridge University Press, (2001).

\bibitem{PS1} {L. Pitaevskii S. Stringari:} {\it Bose-Einstein condensation}. International Series of Monographs on Physics 116, The Clarendon Press, Oxford University Press, Oxford, (2003).


\bibitem{SS} {S. Shirai:} {\it  Existence and decay of solutions to a semilinear Schr\"odinger equation with magnetic field}, Hokkaido Math. J. 37 (2008) 241-273.

\bibitem{W} {M.I. Weinstein:} {\it Nonlinear Schr\"odinger equations and sharp interpolations estimates}, Comm. Math. Phys. 87 (1983) 567-576.

\bibitem{WGS} {N.K. Wilkin, J.M.F. Gunn, R.A. Smith:} {\it Do attractive Bosons condense?}, Phys. Rev. Lett. 80 (1998) 2265.

\bibitem{Wi} {M. Willem:} {\it Minimax Theorems, Progress in Nonlinear Differential Equations and Their Applications}, Birkh\"auser Boston, Inc., Boston, MA, 1996.

\bibitem{Z} {J. Zhang:} {\it Stability of standing waves for nonlinear Schr\"odinger equations with unbounded potentials}, Z. Angew. Math. Phys. 51 (2000) 498-503.

\bibitem{Z1} {J. Zhang:} {\it Stability of attractive Bose-Einstein condensates}, J. Statist. Phys. 101 (2000) 731-746.
		
\end{thebibliography}
\end{document}